\documentclass[11pt,a4paper]{article}
\usepackage[left=1.8cm,right=1.8cm,top=2cm,bottom=2cm]{geometry}
\usepackage{cmap}
\usepackage[utf8]{inputenc}
\usepackage[T1]{fontenc}
\usepackage{lmodern}
\usepackage{newunicodechar}
\newunicodechar{Ś}{\'S}
\usepackage{amsmath,amssymb,amsthm}
\usepackage{booktabs}
\usepackage{longtable}
\usepackage{array}
\usepackage{calc}
\usepackage{url}
\usepackage[colorlinks=true,linkcolor=blue,citecolor=blue,urlcolor=blue]{hyperref}
\theoremstyle{plain}

\theoremstyle{definition}

\theoremstyle{remark}

\numberwithin{equation}{section}
\providecommand{\tightlist}{\setlength{\itemsep}{0pt}\setlength{\parskip}{0pt}}
\AtBeginDocument{\renewcommand{\setminus}{\mathbin{\backslash}}}
\title{An Asymptotic Form of Sundaram's Conjecture}
\author{Lijie Yang\\Shenzhen University, Shenzhen, China\\Email: 2610140009@mails.szu.edu.cn}
\date{\today}
\begin{document}
\maketitle
\begin{abstract}
Order the partitions of \(n\) by increasing lexicographic order after
padding with zeros, and for \(\lambda,\mu\vdash n\) put
\(S_\lambda(\mu)=\sum_{\nu\le\mu}\chi^\lambda(\nu)\), the partial row
sum of the character table of \(S_n\) over the initial segment ending at
\(\mu\). Sundaram conjectured that \(S_\lambda(\mu)\ge0\) for all
\(\lambda,\mu\). We prove an asymptotic form of this conjecture, in
three parts. First, the hook row \(h_n=(2,1^{n-2})\) satisfies
\(S_{h_n}(\mu)\ge2\) for every \(n\ge5\) and every \(\mu\), with
equality at \(\mu=h_n\); the bound is sharp and fails for \(n=3,4\),
where the minimum is \(1\). Second, away from the two boundary strips
the partial sums are strictly positive: with
\(r(\lambda)=1-\max(\lambda_1,\lambda'_1)/n\) there are absolute
constants \(A,n_0\) such that \(r(\lambda)\ge A/\log n\) and
\(n\ge n_0\) imply
\(S_\lambda(\mu)/f^\lambda\ge r(\lambda)-o(r(\lambda))>0\) uniformly in
\(\lambda\) and \(\mu\). Third, in the two boundary strips the partial
sums strictly dominate the hook row: for every \(k(n)=o(n)\), all
sufficiently large \(n\), all \(2\le k\le k(n)\), all \(\alpha\vdash k\)
and all \(\mu\), \(S_{(n-k,\alpha)}(\mu)>S_{h_n}(\mu)\) and
\(S_{(n-k,\alpha)'}(\mu)>S_{h_n}(\mu)\). Joining the strips to the
interior at \(K(n)=\lfloor n/\sqrt{\log n}\rfloor\) gives the asymptotic
theorem: we prove Sundaram's conjecture for all sufficiently large
\(n\), without obtaining an explicit global threshold. Independently, we
verify the conjecture exhaustively for \(n\le40\), covering every row
and every initial segment. The only effective number in the argument,
\(2048\), is the starting point of the long-row strip in the restricted
range \(k\le n/128\) (Proposition 5.3); it is not a global threshold,
and we do not claim that the range between the finite verification and
the asymptotic argument is a finite interval such as \(41\le n\le2047\):
for \(n>40\) below the unspecified global threshold no claim is made. We
also do not assert a corresponding domination bound for the conjugate
hook \((n-1,1)\).

\medskip


\medskip

\end{abstract}

\section{Introduction}

Let \(\chi^\lambda\) be the irreducible character of the symmetric group
\(S_n\) indexed by \(\lambda\vdash n\), evaluated at the conjugacy class
of cycle type \(\nu\vdash n\). Order partitions by increasing
lexicographic order of the parts, padding with zeros; thus \((1^n)\) is
first and \((n)\) is last. This is the reverse lexicographic order in
Sundaram's terminology. For \(\mu\vdash n\) set
\[S_\lambda(\mu)=\sum_{\nu\le\mu}\chi^\lambda(\nu).\]

{\itshape \textbf{Conjecture 1.1 (Sundaram {[}7, Conjecture 1{]}; see also
{[}6{]}).} \(S_\lambda(\mu)\ge0\) for all \(\lambda,\mu\vdash n\) and
all \(n\).\par}

The order is part of the assertion: character estimates for another
partial order do not substitute for estimates in this lexicographic
order. Write \(f^\lambda=\chi^\lambda(1^n)\), \(h_n=(2,1^{n-2})\),
\[r(\lambda)=1-\frac{\max(\lambda_1,\lambda'_1)}n,\qquad
\kappa(\lambda)=\min(n-\lambda_1,n-\lambda'_1)=\kappa\ \text{in brief}.\]
Thus \(r(\lambda)=\kappa(\lambda)/n\) measures the relative distance of
\(\lambda\) from a single long row or a single long column. If
\(\kappa(\lambda)=k\le n/2\) then \(\lambda\) has one of the two
boundary forms \((n-k,\alpha)\) or \((n-k,\alpha)'\) with
\(\alpha\vdash k\); we call these the long-row strip and the long-column
strip. The remaining diagrams form the interior region.

\subsection{Literature review}

Sundaram formulated Conjecture 1.1 in terms of Schur positivity of
reverse-lexicographic initial intervals of the character table, verified
it computationally for \(n\le20\), and proved it for certain initial
segments {[}7{]}; see also the related conjugacy-action work {[}6{]}.
The conjecture was still recorded as open in 2025: Johnston, Kenepp,
Nguyen, Paul, Schilling, Simone and Zhou note that Sundaram conjectured
Schur positivity of all reverse-lexicographic initial intervals and
proved it only for certain intervals, while their own results concern
intervals in the immersion poset on partitions, a different order
{[}4{]}. Results for the immersion order therefore do not imply
Conjecture 1.1, and no published proof or disproof of the full
conjecture was found in the literature searched for this paper.

Two classical inputs from the asymptotic theory of symmetric-group
characters are used in the interior region. The product weights \(x_j\)
defined in Section 4 are the Thoma-type parameters familiar from the
work of Vershik and Kerov {[}1{]} and from the character asymptotics of
Féray and Śniady {[}2{]}; what is proved here is a uniform lower bound
for lexicographic initial segments, not the parameters themselves. The
exponential decay of normalised characters away from the boundary is
Roichman's bound {[}3{]}, used in the support-size form stated in Lemma
4.3. The Jucys--Murphy elements {[}5{]} supply the polynomial-scale
approximation of Lemma 4.2. The hook-row and boundary-strip arguments
are exact coefficient arguments: first-part block decomposition,
injections between explicitly described finite objects, a binary
factorisation of the block generating functions, truncated signed
blocks, and a finite list of exactly verified coefficient certificates.
No additional citation is needed for those finite manipulations, and the
relocation maps and certificate recurrences are proved in the text
rather than appealed to as external computational theorems.

\subsection{Contributions and main
theorems}

We do not solve Conjecture 1.1 at every finite rank. We prove the
following four statements, which together give its asymptotic form.

{\itshape \textbf{Theorem 1.2 (hook row).} Let \(h_n=(2,1^{n-2})\) and \(n\ge5\).
Then \(S_{h_n}(\mu)\ge2\) for every \(\mu\vdash n\), with equality at
\(\mu=h_n\). The hypothesis \(n\ge5\) is necessary: \(S_{(2,1)}((3))=1\)
and \(S_{(2,1^2)}((2,2))=1\).\par}

{\itshape \textbf{Theorem 1.3 (interior positivity).} There exist absolute
constants \(A\) and \(n_0\) such that for \(n\ge n_0\), every
\(\lambda\vdash n\) with \(r(\lambda)\ge A/\log n\), and every
\(\mu\vdash n\),
\[\frac{S_\lambda(\mu)}{f^\lambda}\ge r(\lambda)-o(r(\lambda))>0,\]
where the error term is uniform in \(\lambda\) and \(\mu\) in this
range. In particular \(S_\lambda(\mu)>0\) throughout the region
\(n-\max(\lambda_1,\lambda'_1)\ge An/\log n\). This is a positivity
statement only: we do not prove that interior rows dominate the hook
row, and no conclusion below depends on such a domination claim.\par}

{\itshape \textbf{Theorem 1.4 (boundary strips).} Let \(k(n)=o(n)\). For all
sufficiently large \(n\), all \(2\le k\le k(n)\), all
\(\alpha\vdash k\), and all \(\mu\vdash n\),
\[S_{(n-k,\alpha)}(\mu)>S_{h_n}(\mu),\qquad
S_{(n-k,\alpha)'}(\mu)>S_{h_n}(\mu).\] The threshold is not made
effective, and the quantifiers matter: for each fixed sequence
\(k(n)=o(n)\) there is a threshold, depending on that sequence, beyond
which the inequality holds simultaneously for all \(2\le k\le k(n)\),
all \(\alpha\vdash k\) and all \(\mu\); no threshold uniform over all
sequences \(k(n)=o(n)\) is claimed. The long-row half has an effective
seed: the inequality holds whenever \(k\le n/128\) and \(n\ge2048\)
(Proposition 5.3), and the general \(k(n)=o(n)\) form follows from the
ratio bound \(q\le 8k/n+\sqrt{8/n}=o(1)\). The number \(2048\) is only
the effective starting point of this long-row seed in the range
\(k\le n/128\). It is not a threshold for Theorem 1.4 as a whole (the
long-column half is not effective), not a threshold for Theorem 1.5, and
it does not reduce the uncovered range to \(41\le n\le2047\).\par}

{\itshape \textbf{Theorem 1.5 (asymptotic Sundaram theorem).} There is an
unspecified \(N\) such that \(S_\lambda(\mu)\ge0\) for all
\(\lambda,\mu\vdash n\) and all \(n\ge N\): the conjecture holds for all
sufficiently large \(n\), with no explicit global threshold. More
precisely, at the scale \(K(n)=\lfloor n/\sqrt{\log n}\rfloor\) the
cases \(\kappa(\lambda)\le1\) are handled directly, the strips
\(2\le\kappa(\lambda)\le K(n)\) are covered by Theorem 1.4 together with
Theorem 1.2, and the region \(\kappa(\lambda)>K(n)\) is covered by
Theorem 1.3.\par}

The four regions, and the exact range in which each conclusion is
available, are as follows. Here \(\kappa=\kappa(\lambda)\) and
\(K(n)=\lfloor n/\sqrt{\log n}\rfloor\).

\begin{longtable}[]{@{}
  >{\raggedright\arraybackslash}p{(\columnwidth - 6\tabcolsep) * \real{0.2500}}
  >{\raggedright\arraybackslash}p{(\columnwidth - 6\tabcolsep) * \real{0.2500}}
  >{\raggedright\arraybackslash}p{(\columnwidth - 6\tabcolsep) * \real{0.2500}}
  >{\raggedright\arraybackslash}p{(\columnwidth - 6\tabcolsep) * \real{0.2500}}@{}}
\toprule\noalign{}
\begin{minipage}[b]{\linewidth}\raggedright
Region
\end{minipage} & \begin{minipage}[b]{\linewidth}\raggedright
Parameter range
\end{minipage} & \begin{minipage}[b]{\linewidth}\raggedright
Conclusion used
\end{minipage} & \begin{minipage}[b]{\linewidth}\raggedright
Effective?
\end{minipage} \\
\midrule\noalign{}
\endhead
\bottomrule\noalign{}
\endlastfoot
Extreme boundary & \(\kappa\le1\) & direct argument (Section 9.4); hook
row by Theorem 1.2 & yes, all \(n\ge5\) \\
Long-row strip & \(2\le\kappa\le K(n)\), \(\lambda=(n-\kappa,\alpha)\) &
Theorem 1.4 with Theorem 1.2 & seed only: \(\kappa\le n/128\),
\(n\ge2048\) \\
Long-column strip & \(2\le\kappa\le K(n)\),
\(\lambda=(n-\kappa,\alpha)'\) & Theorem 1.4 with Theorem 1.2 & no \\
Interior & \(\kappa>K(n)\) & Theorem 1.3 (positivity only) & no:
constants \(A,n_0\) unspecified \\
\end{longtable}

The scale \(K(n)\) serves both sides at once, for two separate reasons.
On the strip side \(K(n)=o(n)\), so Theorem 1.4 applied to the single
fixed sequence \(k(n)=K(n)\) covers all \(2\le\kappa\le K(n)\)
simultaneously once \(n\) is large (with a threshold depending on this
sequence). On the interior side \(\kappa>K(n)\) gives
\(r(\lambda)=\kappa/n>(\log n)^{-1/2}\), and
\((\log n)^{-1/2}\ge A/\log n\) as soon as \(\log n\ge A^2\), so the
hypothesis \(r(\lambda)\ge A/\log n\) of Theorem 1.3 holds with room to
spare. Since \(\kappa\) is an integer, the four rows exhaust all
\(\lambda\) with no gap and no overlap ambiguity. Separately, the finite
verification for \(n\le40\) and the hook-row theorem for all \(n\ge5\)
are independent statements; neither joins up with the asymptotic
argument at an explicit point, and for \(n>40\) below the unspecified
\(N\) the conjecture is not claimed here.

The three parts use different methods and are proved independently.
Section 2 records the stable expansion used in both strips and the
deficit layering. Section 3 proves Theorem 1.2. Section 4 proves Theorem
1.3. Section 5 proves the long-row half of Theorem 1.4. Sections 6--9
prove the long-column half: truncated blocks and coefficient lemmas
(Section 6), the \(H_1\) bounds and the difference lemma at \(L=5\)
(Section 7), the marked-coefficient error bound and the quantitative
shift estimate (Section 8), and the assembly (Section 9). Section 10
joins the regions, states the exact scope of the result, and describes
the finite computations. Throughout, coefficients at negative indices
are understood to be zero.

\section{The stable expansion and deficit
layering}

Write \(\epsilon(\nu)=(-1)^{n-\ell(\nu)} =\prod_d(-1)^{(d-1)m_d(\nu)}\),
where \(\ell(\nu)\) is the number of parts and \(m_d(\nu)\) the
multiplicity of the part \(d\). Let \(\eta=+\) for the long-row form and
\(\eta=-\) for the long-column form, with \(\epsilon_+(\nu)=1\) and
\(\epsilon_-(\nu)=\epsilon(\nu)\). For a partition \(\rho\) (the marked
cycle type) and an endpoint \(\tau\vdash n\) define the marked-cycle sum
\[T_\rho^\eta(\tau)=\sum_{\nu\le\tau}\epsilon_\eta(\nu)
\prod_{d\ge1}\binom{m_d(\nu)}{m_d(\rho)},\qquad
A_j=T_{1^j}^+,\quad H_j=T_{1^j}^-.\] The hook character formula
\(\chi^{h_n}(\nu)=\epsilon(\nu)(m_1(\nu)-1)\), proved as (3.1) below,
gives \(S_{h_n}=H_1-H_0\).

{\itshape \textbf{Lemma 2.1 (EXP).} Let \(\lambda=(n-k,\alpha)\) or
\(\lambda=(n-k,\alpha)'\) with \(\alpha\vdash k\), and let \(\eta\) be
the corresponding sign. Then for every endpoint \(\tau\),
\[S_\lambda(\tau)=\sum_{i=0}^k(-1)^i\sum_{\rho\vdash k-i}
\chi^{\alpha/(1^i)}(\rho)\,T_\rho^\eta(\tau),\] where terms with
non-existent skew shape \(\alpha/(1^i)\) are read as zero.\par}

\emph{Proof.} Apply the Jacobi--Trudi determinant to the Schur function
\(s_{(n-k,\alpha)}\) and expand along the entries that involve the long
first row. The determinant expansion gives, as an identity of symmetric
functions,
\[s_{(n-k,\alpha)}=\sum_{i=0}^k(-1)^i h_{\,n-k+i}\,s_{\alpha/(1^i)},\]
where \(h_m\) is the complete homogeneous symmetric function and
\(s_{\alpha/(1^i)}\) is the skew Schur function obtained by removing a
vertical strip of \(i\) cells from the first column of \(\alpha\) (zero
if the removal is impossible). We translate each summand through the
Frobenius characteristic map. The product
\(h_{\,n-k+i}s_{\alpha/(1^i)}\) is the characteristic of the
representation
\(\mathrm{Ind}_{S_{n-k+i}\times S_{k-i}}^{S_n} (\mathbf{1}\otimes\chi^{\alpha/(1^i)})\)
induced from the trivial representation on \(n-k+i\) letters tensored
with the skew representation of \(\alpha/(1^i)\) on \(k-i\) letters (the
character of \(h_m\) itself is \(1\) on every conjugacy class). Its
character value at a class \(\nu\vdash n\) is computed by choosing which
cycles of \(\nu\) are assigned to the skew factor: if the assigned
cycles have type \(\rho\vdash k-i\), there are
\(\prod_d\binom{m_d(\nu)}{m_d(\rho)}\) choices, the skew factor
contributes \(\chi^{\alpha/(1^i)}(\rho)\), and the remaining cycles are
absorbed by the complete symmetric function, which contributes \(1\) for
every choice. Hence the value at \(\nu\) is
\(\sum_{\rho\vdash k-i}\chi^{\alpha/(1^i)}(\rho) \prod_d\binom{m_d(\nu)}{m_d(\rho)}\).
Summing over \(\nu\le\tau\) gives the \(\eta=+\) formula. For the
conjugate shape,
\(\chi^{\lambda'}(\nu)=\epsilon(\nu)\chi^\lambda(\nu)\), which changes
only the background factor \(\epsilon_\eta\) and gives the \(\eta=-\)
formula. Every term is indexed once, because the marked cycles and the
unmarked remainder are recovered from their multiplicities. \(\square\)

\textbf{Coefficient bounds and counting.} For every \(i\) and \(\rho\),
\(|\chi^{\alpha/(1^i)}(\rho)|\le f^{\alpha/(1^i)}\le f^\alpha\): the
first inequality is the trivial bound of a character value by the
dimension, and the second is the injection from standard tableaux of the
skew shape \(\alpha/(1^i)\) into standard tableaux of \(\alpha\)
obtained by filling the removed vertical strip with \(1,\dots,i\) from
top to bottom and adding \(i\) to every remaining entry. The unique term
with \(\ell(\rho)=k\) is the principal term \(f^\alpha A_k\) in the row
case and \(f^\alpha H_k\) in the column case. Layer the remaining terms
by the length deficit \(b=k-\ell(\rho)\). The number \(N_b\) of pairs
\((i,\rho)\) at deficit \(b\) satisfies
\(N_b\le\sum_{a=0}^bp(a)\le2^b\), where \(p(a)\) is the partition
function: subtracting \(1\) from every part of \(\rho\) gives a
partition of \(b-i\), and \(p(a)\le2^{a-1}\) for \(a\ge1\). The layer
\(b=1\) consists of exactly the two terms \((i,\rho)=(1,1^{k-1})\) and
\((0,(2,1^{k-2}))\), and the layer \(b=k\) consists of the single term
\(\ell(\rho)=0\). Consequently, in both strips,
\[S_\lambda\ge f^\alpha\Bigl(\text{principal term}
-\sum_{b=1}^{k-1}N_b\max_{\ell(\rho)=k-b}|T_\rho^\eta|
-|T_\emptyset^\eta|\Bigr).\tag{2.1}\] Since \(f^\alpha\ge1\), it
suffices to show that the bracket dominates the hook-row sum. The
dependency order of the boundary proof is: EXP and (2.1); the long-row
lemmas R1, R2, R3; the truncated-block lemmas C4/C5/C6, FB, P, QL, PL,
LC, SM, then C9 and C10; the smoothing estimates P3 and P1; the \(H_1\)
bounds and the difference lemma at \(L=5\); the marked error bound; the
quantitative shift estimate and deficit propagation; and finally the
assembly. Each step uses only earlier steps; the absence of a hidden
cycle is checked again in Section 8.3 and Section 9.4.

\section{The hook row}

\subsection{Block decomposition}

For \(\nu\vdash n\) let \(\ell(\nu)\) be the number of parts and
\(m_1(\nu)\) the multiplicity of \(1\). The hook character is
\[\chi^{h_n}(\nu)=(-1)^{\,n-\ell(\nu)}(m_1(\nu)-1).\tag{3.1}\] Write
\(S_n(\mu)=S_{h_n}(\mu)\). For general \(m\ge0\) and \(\tau\vdash m\) we
extend \(S_m(\tau)\) by the same formula,
\(S_m(\tau)=\sum_{\sigma\le\tau}(-1)^{m-\ell(\sigma)}(m_1(\sigma)-1)\);
thus \(S_0(\emptyset)=-1\), \(S_1((1))=0\), \(S_2((2))=2\). Define the
complete block sums
\[C_k(n)=\sum_{\substack{\nu\vdash n\\ \nu_1\le k}}\chi^{h_n}(\nu)
\qquad(k\ge1,\ n\ge0),\] so \(C_k(0)=-1\).

{\itshape \textbf{Lemma 3.1 (first-part blocks).} If \(\mu=(a,\tau)\) with
\(a\ge2\) and \(\tau\vdash n-a\), then
\[S_n(\mu)=C_{a-1}(n)+(-1)^{a-1}S_{\,n-a}(\tau).\]\par}

\emph{Proof.} Split \(\nu\le\mu\) according to the first part. Those
with first part \(<a\) are exactly the partitions with \(\nu_1\le a-1\),
contributing \(C_{a-1}(n)\). Those with first part \(a\) are
\(\nu=(a,\sigma)\), \(\sigma\vdash n-a\), and \((a,\sigma)\le(a,\tau)\)
if and only if \(\sigma\le\tau\) in padded lexicographic order. For
\(a\ge2\), \(m_1(\nu)=m_1(\sigma)\) and \(\ell(\nu)=\ell(\sigma)+1\), so
\(\chi^{h_n}(\nu)=(-1)^{a-1}\) times the corresponding summand of
\(S_{n-a}(\tau)\). Summing gives the claim. \(\square\)

If \(a=1\) then \(\mu=(1^n)\) and \(S_n(\mu)=n-1\).

{\itshape \textbf{Lemma 3.2 (the case \(a=2\)).} For \(n\ge5\) and
\(\mu=(2,\tau)\), \(S_n(\mu)\ge2\).\par}

\emph{Proof.} By Lemma 3.1, \(S_n(\mu)=C_1(n)-S_{n-2}(\tau)\) and
\(C_1(n)=n-1\), since only \(\nu=(1^n)\) contributes. Put \(m=n-2\ge3\);
since \(\mu\) is a partition, \(\tau\) has parts at most \(2\), so
\(\tau=(2^j,1^{m-2j})\) for some \(j\). The partitions \(\nu\le\tau\)
are \((1^m)\) and \((2^i,1^{m-2i})\), \(1\le i\le j\), contributing
\(m-1\) and \((-1)^i(m-2i-1)\) respectively. Pairing consecutive terms
\((i=2r-1,2r)\), each pair summing to \(-2\), gives \(S_m(\tau)=m-1-j\)
if \(j\) is even (the even case includes \(j=0\)) and \(S_m(\tau)=j+1\)
if \(j\) is odd. In both cases \(S_m(\tau)\le m-1=n-3\) (for \(j\) odd
use \(2j\le m\) and \(m\ge3\)). Hence \(S_n(\mu)\ge(n-1)-(n-3)=2\).
\(\square\)

Equality in Theorem 1.2 at \(\mu=(2,1^{n-2})\) is the case \(j=0\)
above.

\subsection{Generating functions for the block
sums}

Counting partitions by part sizes, the \(r\) parts equal to \(1\)
contribute a factor \((r-1)\) and each part \(i\ge2\) contributes a sign
\((-1)^{i-1}\). Hence, with
\[P_k(t)=\prod_{i=1}^k\frac1{1-(-1)^{i-1}t^i}
=\sum_{s\ge0}\beta_k(s)t^s,\] we obtain
\[\sum_{n\ge0}C_k(n)t^n=\frac{2t-1}{1-t}\,P_k(t),
\qquad\text{so}\qquad
C_k(n)=\sum_{s\le n-1}\beta_k(s)-\beta_k(n). \tag{3.2}\] We emphasise
the factor \((2t-1)/(1-t)\): since
\(\sum_{r\ge0}(r-1)t^r=(2t-1)/(1-t)^2\), any variant with \(t^2\) in the
numerator describes the different quantity
\(\sum_{s\le n-2}\beta_k(s)\), whose inequalities do not transfer to
\(C_k\) (for instance \(C_3(3)=1\) while \(\sum_{s\le1}\beta_3(s)=2\)).

{\itshape \textbf{Lemma 3.3 (nonnegative factorisation).} Write \(P_k=A_kU_k\)
where \[A_k=\prod_{\substack{j\ \mathrm{odd}\\ j\le k/2}}(1+t^j),\qquad
U_k=\prod_{\substack{i\ \mathrm{odd}\\ k/2<i\le k}}\frac1{1-t^i}
\prod_{k/4<j\le k/2}\frac1{1-t^{4j}}.\] Then \(\beta_k(s)\ge0\) for all
\(k,s\). We write \(a_s,u_n\) for the coefficients of \(A_k,U_k\), \(E\)
for the set of exponents in \(U_k\), and, for \(k\ge3\), \(e_0=\min E\),
the least odd integer \(>k/2\) (for \(k=2\), \(E=\{4\}\) and \(e_0=4\);
the characterisation is used only for \(k\ge3\)). Objects counted by
\(\beta_k\) are pairs \((S,\pi)\) with \(S\) a set of distinct odd
integers \(\le k/2\) and \(\pi\) a partition with parts in \(E\).\par}

\emph{Proof.} For even \(i=2j\), \(1/(1+t^{2j})=(1-t^{2j})/(1-t^{4j})\).
If \(j\) is even the numerator cancels a denominator factor
\(1-t^{4(j/2)}\); if \(j\) is odd it pairs with the factor \(1/(1-t^j)\)
(note \(j\le k/2<k\)) to give \(1+t^j\). The remaining denominators are
those displayed. \(\square\)

For odd \(b\), \(P_b=P_{b-1}/(1-t^b)\), so (3.2) gives
\[C_b(N)-C_b(N-b)=C_{b-1}(N)\qquad\text{for all }N. \tag{3.3}\] Also
\(C_1(n)=n-1\), and from
\((1-t^4)\frac{2t-1}{1-t}P_2(t)=-2t-3+\frac2{1-t}\) we get
\(C_2(n)-C_2(n-4)=2\) for \(n\ge4\); with
\(C_2(5),C_2(6),C_2(7),C_2(8)=2,4,4,3\) this yields \(C_2(n)\ge2\) for
\(n\ge5\) and \(C_2(n)\ge3\) for \(n\ge7\).

The assembly in Section 3.4 needs exactly the following four
inequalities.

{\itshape \textbf{Lemma L1.} \(C_k(n)\ge2\) for all \(k\ge1\), \(n\ge5\).\par}

{\itshape \textbf{Lemma L2 (shift).} \(C_{b+2}(N+2)\ge C_b(N)+1\) for all odd
\(b\ge1\), \(N\ge5\).\par}

{\itshape \textbf{Lemma L3 (two-step monotonicity).} \(C_k(n)\ge C_k(n-2)\) for
\(k\ge3\), \(n\ge7\). Equivalently, since
\((1-t^2)\frac{2t-1}{1-t}P_k=(2t^2+t-1)P_k\), the coefficients of
\((2t^2+t-1)P_k\) in degrees \(\ge7\) are nonnegative.\par}

{\itshape \textbf{Lemma G (even-block growth).} For even \(a\ge4\), odd
\(3\le b\le a-1\), and \(m\ge b\),
\[C_{b-1}(m)+C_{a-1}(m+a-b)\le C_{a-1}(m+a).\] We require G only for
\(b\ge3\); the case \(b=1\) in the assembly is treated separately using
L2. The case \(a=b+1\) of G follows from (3.3) and L3: the difference is
\(C_{b-1}(m+b+1)-C_{b-1}(m)\), a sum of two-step increments when
\(b\ge5\), and \(C_2(m+4)-C_2(m)=2\) when \(b=3\). Thus G needs proof
only for \(a\ge b+3\).\par}

In addition the assembly uses a weak growth statement in place of a
four-step growth lemma: writing
\(D\beta_k(n)=C_k(n)-C_k(n-2)=\beta_k(n-1)+2\beta_k(n-2)-\beta_k(n)\),
we need, for even \(a>b\ge4\) and \(m\ge b\),
\[\sum_{i=0}^{b/2-1}D\beta_{a-1}(m+a-2i)\ge
\begin{cases}2,&a-b=2,\\1,&a-b=4,\end{cases}\tag{3.4}\] the case
\(a-b\ge6\) being supplied by L2 alone (see Section 3.4).

\subsection{Proofs of L1, L3, the growth estimate, L2 and
G}

\paragraph{L3 and L1}

Let \(D_a(s)=a_{s-1}+2a_{s-2}-a_s=[t^s](2t^2+t-1)A_k\) for \(s\ge1\), so
that \[D\beta_k(n)=\sum_{s\ge1} u_{n-s}D_a(s)-u_n,\] the term \(s=0\),
where \(D_a(0)=-1\), being exactly the displayed \(-u_n\); it is not
subtracted twice.

\textbf{\(A\)-side injection.} We claim \(a_n\le a_{n-1}+a_{n-2}\) for
\(n\ge1\), hence \(D_a(s)\ge a_{s-2}\) for \(s\ge2\), with \(D_a(1)=0\),
\(D_a(2)=3\), \(D_a(3)\ge1\) and \(D_a(e_0)\ge2\). The injection is as
follows. (i) \emph{Domain:} subsets \(S\) of the odd integers
\(\le k/2\) with sum \(n\), counted by \(a_n\). (ii) \emph{Codomain:}
the disjoint union of the subsets of sum \(n-1\) and the subsets of sum
\(n-2\), counted by \(a_{n-1}\) and \(a_{n-2}\); the two copies are kept
disjoint, so no image of the first class below can collide with an image
of the second. (iii) \emph{Rule:} if \(1\in S\), delete \(1\); if
\(1\notin S\) and \(S\ne\emptyset\), so the least element \(s\) of \(S\)
satisfies \(s\ge3\), replace \(s\) by \(s-2\). (iv) \emph{The image lies
in the codomain:} deleting \(1\) leaves a subset of odd integers
\(\le k/2\) of sum \(n-1\) not containing \(1\); replacing \(s\) by
\(s-2\) is legal because \(s-2\) is odd, \(s-2\le k/2\), and
\(s-2\notin S\) since \(s\) is the least element of \(S\) and \(s-2<s\)
(for \(s=3\) this says \(1\notin S\), which holds in this class), and
the sum drops by exactly \(2\). (v) \emph{Injectivity and boundary
cases:} in the first class the inverse adjoins \(1\), which is
unambiguous because the image does not contain \(1\); in the second
class the image \(S'\) has least element \(t=s-2\) (every other element
of \(S\) exceeds \(s>s-2\)) and satisfies \(t+2\notin S'\), since
\(t+2=s\) was removed and no other element equals \(s\), so the inverse
replaces the least element \(t\) by \(t+2\). The remaining domain
element \(S=\emptyset\) occurs only at \(n=0\), outside the stated range
\(n\ge1\); at \(n=1\) the only subset is \(\{1\}\), in the first class,
and \(a_1\le a_0+a_{-1}=1\) with the convention \(a_{-1}=0\). This
proves \(a_n\le a_{n-1}+a_{n-2}\). The bound \(D_a(e_0)\ge2\) follows
since, writing \(e_0=2m+1\) with \(m\) the number of factors of \(A_k\),
the first class of images at sum \(2m\) misses \(\{1,2m-1\}\) when
\(m\ge2\) (and \(D_a(3)=2\) when \(m=1\)).

\textbf{\(U\)-side injection.} Let \(M_n\) count \(E\)-partitions of
\(n\) all of whose parts are divisible by \(4\). Note first that every
odd part in \(E\) is at most \(k\) while every part divisible by \(4\)
in \(E\) exceeds \(k\); hence an \(E\)-partition whose least part is
divisible by \(4\) has no odd parts at all, and is counted by \(M_n\).
We inject the remaining \(E\)-partitions of \(n\) as follows. (i)
\emph{Domain:} \(E\)-partitions of \(n\) with at least one odd part,
classified by their least part, which is then odd. (ii) \emph{Codomain:}
the disjoint union of \(E\)-partitions of \(n-2\) and of \(n-e_0\),
counted by \(u_{n-2}\) and \(u_{n-e_0}\). (iii) \emph{Rule:} if the
least part is \(e_0\), delete one part \(e_0\) (weight \(n-e_0\)); if
the least part is \(e_0+2\), replace one part \(e_0+2\) by \(e_0\)
(weight \(n-2\)); if the least part is an odd \(e\ge e_0+4\), replace
one part \(e\) by \(e-2\) (weight \(n-2\)). (iv) \emph{The image lies in
the codomain:} in the second class \(e_0\in E\) by definition; in the
third class \(e-2\) is odd, \(e-2\ge e_0+2>k/2\) and \(e-2\le k-2\), so
\(e-2\in E\); all other parts are unchanged. The second class is empty
when \(e_0+2\notin E\), i.e.~when \(e_0=k\), and the third is empty when
no odd \(e\) with \(e_0+4\le e\le k\) exists; empty classes cause no
problem. (v) \emph{Injectivity:} the first class lands in the separate
copy of weight \(n-e_0\), with inverse adjoining a part \(e_0\). Within
the weight \(n-2\) copy, the second and third classes are disjoint: a
second-class image has least part exactly \(e_0\), occurring once (the
original parts were all \(\ge e_0+2\)), while a third-class image has
least part \(e-2\ge e_0+2\), occurring once (every other original part
is \(\ge e>e-2\)). The inverses replace the unique least part \(e_0\) by
\(e_0+2\), respectively the unique least part \(e-2\) by \(e\),
recovering the original partition in each case; in particular different
branches never produce the same image. Hence
\(u_n-M_n\le u_{n-2}+u_{n-e_0}\).

Moreover \(M_n\le u_{n-2}+u_{n-3}\), by a second injection. (i)
\emph{Domain:} \(E\)-partitions of \(n\) all of whose parts are
divisible by \(4\), with least part \(4j\), \(k/4<j\le k/2\). (ii)
\emph{Codomain:} the disjoint union of \(E\)-partitions of \(n-2\) and
of \(n-3\). (iii) \emph{Rule:} if \(2j-1\ge e_0\), split one part \(4j\)
into two parts \(2j-1\) (weight \(n-2\)); if \(2j-1<e_0\), replace one
part \(4j\) by the largest odd integer \(r_{\max}\le k\), or by
\(r_{\max}-2\) when \(4j-r_{\max}=1\) (weight \(n-3\) in both subcases,
since the shift \(4j-r_{\max}\) lies in \(\{1,3\}\) because
\(2j\le e_0-1\)). (iv) \emph{The image lies in the codomain:} in the
split case \(2j-1\) is odd, \(e_0\le2j-1\le k-1\), so \(2j-1\in E\), and
the image has exactly two odd parts, equal, all other parts being
divisible by \(4\); in the replace case \(r_{\max}\) and \(r_{\max}-2\)
are odd integers in \((k/2,k]\), hence in \(E\), and the image has
exactly one odd part. (v) \emph{Injectivity:} the two image classes are
disjoint, distinguished by the number of odd parts, two versus one, and
also land in different weights. The split inverse merges the two equal
odd parts \(2j-1\) back into \(4j\); the replace inverse replaces the
unique odd part \(r\) by \(r+3\), which is divisible by \(4\) in both
subcases (\(r=r_{\max}=4j-3\), or \(r=r_{\max}-2=4j-3\) again),
recovering the removed part \(4j\) and leaving all other parts
unchanged. Hence each map is reversible on its image and
\(M_n\le u_{n-2}+u_{n-3}\).

The cases \(k=4,5\) are separate. Then \(A_k=1+t\), \(D_a(2)=3\),
\(D_a(3)=2\) and \(D_a(s)=0\) for \(s\ge4\), so
\(D\beta_k(n)=3u_{n-2}+2u_{n-3}-u_n\). The even parts in \(E\) consist
only of \(8\) (\(E=\{3,8\}\) for \(k=4\) and \(E=\{3,5,8\}\) for
\(k=5\)), so an object counted by \(M_n\) is composed of \(8\)'s alone;
replacing one \(8\) by two \(3\)'s gives an object of weight \(n-2\)
containing exactly two \(3\)'s, and the inverse is unique, hence
\(M_n\le u_{n-2}\). The \(U\)-side injection below gives
\(u_n-M_n\le u_{n-2}+u_{n-3}\), so \(u_n\le2u_{n-2}+u_{n-3}\) and
therefore \(D\beta_k(n)\ge u_{n-2}+u_{n-3}\) for \(k=4,5\).

For \(k\ge6\) we have \(e_0\ge5\), so the coefficients
\(D_a(2),D_a(3),D_a(e_0)\) occur in distinct degrees and may be used
separately. Combining, for \(k\ge6\) and every \(n\ge2\),
\[D\beta_k(n)\ge u_{n-2}+u_{n-e_0}\ge0, \tag{3.5}\] using \(D_a(2)=3\),
\(D_a(3)\ge1\), \(D_a(e_0)\ge2\) and \(D_a(s)\ge0\) for \(s\ge1\) to
absorb \(-u_n\) via \(u_n\le u_{n-2}+u_{n-e_0}+M_n\) and
\(M_n\le u_{n-2}+u_{n-3}\). This is L3 for \(k\ge4\). For \(k=3\),
\((2t^2+t-1)P_3=(2t^3+3t^2-1)/((1-t^3)(1-t^4))\); multiplying the
numerator by \(1+t^3+t^6+t^9\) shows the coefficient \(d_n\) satisfies
\(d_{n+12}-d_n=4\) for \(n\ge2\), and
\(d_5,\dots,d_{16}=3,4,1,2,4,4,4,3,4,7,5,3\), so \(d_n\ge1\) for
\(n\ge5\). This proves L3.

L1 follows: \(C_k(5),C_k(6)\ge2\) for \(k\ge3\) because \(\beta_k(s)\)
for \(s\le6\) depends only on factors with \(i\le6\), and direct
computation for \(k=3,4,5,6\) gives
\((C(5),C(6))=(4,5),(4,3),(3,3),(3,4)\); L3 extends this to all
\(n\ge5\), and \(k=1,2\) are explicit (Section 3.2). We also record the
consequences \(C_k(n)\ge3\) for \(k\ge3\), \(n\ge6\), and for even
\(k\), \(n\ge7\), from the same base values.

\paragraph{A key injection and the growth
estimate}

{\itshape \textbf{Lemma 3.4.} For \(k\ge8\) and \(m\ge1\),
\(\beta_k(m)\le\beta_k(m-1)+\beta_k(m-2)\); consequently
\(D\beta_k(m)\ge\beta_k(m-2)\).\par}

\emph{Proof.} Objects are pairs \((S,\pi)\) as in Lemma 3.3: \(S\) a set
of distinct odd integers \(\le k/2\), \(\pi\) a partition with parts in
\(E\), of total weight \(m\). (i) \emph{Domain:} these objects, counted
by \(\beta_k(m)\). (ii) \emph{Codomain:} the disjoint union of two
copies of the objects of weight \(m-1\) and one copy of the objects of
weight \(m-2\), counted by \(\beta_k(m-1)+\beta_k(m-1)\) and
\(\beta_k(m-2)\) in the bookkeeping below; more precisely the first and
third classes land in the two disjoint subfamilies of weight \(m-1\)
distinguished by \(1\notin S'\) and \(1\in S'\), and the second class
lands in weight \(m-2\). (iii) \emph{Rule:} if \(1\in S\), delete \(1\)
(weight \(m-1\)); if \(1\notin S\) and \(S\ne\emptyset\), replace the
least element \(s\ge3\) of \(S\) by \(s-2\) (weight \(m-2\)); if
\(S=\emptyset\), apply the sub-injection \(u_m\le h''_{m-2}\) described
below, where \(h''\) counts objects \((S,\pi)\) with \(S\) a set of odd
integers in \([3,k/2]\), and then adjoin \(1\) to \(S\) (weight
\(m-1\)). (iv) \emph{The image lies in the codomain:} the first two
classes are legal by the \(A\)-side argument above (\(s-2\) is odd,
\(\le k/2\), and not already in \(S\)); the third class is legal once
the sub-injection is shown to land in \(h''\) objects, since adjoining
\(1\) to a subset of \([3,k/2]\) gives a subset of the odd integers
\(\le k/2\). (v) \emph{Injectivity and boundary cases:} the first and
third classes are disjoint because their images satisfy \(1\notin S'\)
and \(1\in S'\) respectively, and the second class has a different
weight; within the first class the inverse adjoins \(1\), within the
second it replaces the least element \(t\) of \(S'\), which satisfies
\(t+2\notin S'\), by \(t+2\), exactly as in the \(A\)-side injection,
and within the third class injectivity is that of the sub-injection. For
\(m\le2\) the third class is empty because \(E\) has no part \(\le2\)
when \(k\ge8\), and the first two classes already give the claim.

It remains to give the sub-injection. (i) \emph{Domain:}
\(E\)-partitions \(\pi\) of weight \(m\), counted by \(u_m\), classified
by least part; as noted above, if the least part is divisible by \(4\)
then every part is. (ii) \emph{Codomain:} objects \((S,\pi')\) of total
weight \(m-2\) with \(S\) a set of odd integers in \([3,k/2]\), counted
by \(h''_{m-2}\). (iii) \emph{Rule:} an odd least part \(e\ge e_0+2\) is
replaced by \(e-2\) with \(S=\emptyset\); a least part \(e_0\) is
deleted and \(S=\{e_0-2\}\); a least part \(4j\) (so \(\pi\) has only
multiples of \(4\)) is split into two parts \(2j-1\) with
\(S=\emptyset\) if \(2j-1\ge e_0\), and otherwise one part \(4j\) is
replaced by \(k-3\) (\(k\) even) or \(k-4\) (\(k\) odd) with
\(S=\{3\}\). (iv) \emph{The image lies in the codomain:} in the first
subclass \(e-2\in E\) since \(e-2\) is odd and \(e_0\le e-2\le k-2\); in
the second, \(e_0-2\) is odd with \(3\le e_0-2\le k/2\) because
\(k\ge8\) gives \(e_0\ge5\) and \(e_0\le k/2+2\); in the split subclass
\(2j-1\in E\) as in the \(U\)-side injection; in the last subclass,
\(2j-1<e_0\le k/2+2\) and \(j>k/4\) force \(4j=k+2\) when \(k\) is even
and \(4j=k+1\) when \(k\) is odd (the other residues would give
\(2j-1=e_0\), contrary to \(2j-1<e_0\)), so replacing \(4j\) by \(k-3\)
resp. \(k-4\) and adjoining \(S=\{3\}\) drops the total weight by
exactly \(2\), and \(k-3\) resp. \(k-4\) is an odd integer in
\((k/2,k]\), hence in \(E\), while \(3\le k/2\) for \(k\ge8\). (v)
\emph{Injectivity:} the four image classes are pairwise disjoint,
distinguished by \(S\) and by the odd parts of \(\pi'\): the second and
fourth classes have \(S=\{e_0-2\}\) and \(S=\{3\}\), and the potentially
colliding case \(e_0-2=3\) occurs only for \(k\in\{8,9\}\), where the
fourth subclass is empty because \(2j-1\ge e_0\) for every admissible
\(j\); the first and third classes have \(S=\emptyset\) and are
distinguished because in the first the least part of \(\pi'\) is odd and
unique (all other parts are \(\ge e>e-2\)), while in the third the least
part occurs exactly twice (the two parts \(2j-1\), all other parts being
multiples of \(4\) exceeding \(2j-1\)). Each map has an explicit
inverse: replace the unique least part \(e-2\) by \(e\); adjoin a part
\(e_0\) and clear \(S\); merge the two equal least parts \(2j-1\) into
\(4j\); or replace the part \(k-3\) resp. \(k-4\) by \(4j=k+2\) resp.
\(k+1\) and clear \(S\). Hence no two branches produce the same image,
and \(u_m\le h''_{m-2}\). \(\square\)

\textbf{Growth estimate (3.4).} First \(\beta_k(s)\ge1\) for \(k\ge8\),
\(s\ge3\): adding a part \(e_0\) injects \(\beta_k(s-e_0)\) into
\(\beta_k(s)\), reducing to \(3\le s\le e_0+2\), where objects are
exhibited directly (\(S=\{s\}\), \(\pi=\{s\}\), \(S=\{1,s-1\}\), or
\(S=\{1\},\pi=\{e_0\}\) according to parity and size). For \(a\ge10\),
Lemma 3.4 gives \(D\beta_{a-1}(n)\ge\beta_{a-1}(n-2)\ge1\) for
\(n\ge5\), and (3.4) follows from the first one or two summands, the
rest being nonnegative by L3. For \(a=6\) (\(k=5\)), (3.5) with
\(E=\{3,5,8\}\) gives \(D\beta_5(n)\ge1\) for \(n\ge6\), since \(n-2\)
or \(n-3\) is a nonnegative combination of \(3,5,8\). For \(a=8\)
(\(k=7\)), (3.5) with \(E=\{5,7,8,12\}\) gives \(D\beta_7(n)\ge1\) for
\(n\ge10\) (the single exception \(n=11\) has \(D\beta_7(11)=3\) by
direct computation). This proves (3.4).

\paragraph{L2}

We use one more injection.

{\itshape \textbf{Lemma 3.5.} For \(k\ge6\) and all \(r\),
\(\beta_k(r)\le\beta_k(r+1)+\beta_k(r+2)\).\par}

\emph{Proof.} (i) \emph{Domain:} objects \((S,\pi)\) as in Lemma 3.3, of
weight \(r\), counted by \(\beta_k(r)\). (ii) \emph{Codomain:} the
disjoint union of the objects of weight \(r+1\) and of weight \(r+2\),
counted by \(\beta_k(r+1)\) and \(\beta_k(r+2)\); the two copies are
kept disjoint. (iii) \emph{Rule:} if \(1\notin S\), adjoin \(1\) to
\(S\) (weight \(r+1\)). If \(1\in S\), take the longest initial run
\(1,3,\dots,j\) in \(S\), so \(j+2\notin S\): if \(j+2\le k/2\), replace
\(j\) by \(j+2\) in \(S\) (weight \(r+2\)); if \(j\) is the largest
allowed odd integer \(\le k/2\), delete \(j\) from \(S\) and add a part
\(j+2\) to \(\pi\) (weight \(r+2\)). (iv) \emph{The image lies in the
codomain:} adjoining \(1\) and replacing \(j\) by the absent element
\(j+2\le k/2\) keep \(S'\) a set of distinct odd integers \(\le k/2\);
in the last case \(j+2\) is odd with \(k/2<j+2\le k/2+2\le k\) for
\(k\ge6\), so \(j+2\in E\) and \(\pi'=\pi\cup\{j+2\}\) is an
\(E\)-partition. The boundary case \(S=\emptyset\) (in particular
\(r=0\)) falls in the first class. (v) \emph{Injectivity:} the first
class is the only class landing in weight \(r+1\), with inverse deleting
\(1\) from \(S'\). Within weight \(r+2\), the inverse is forced: in the
image \(S'\) contains \(1,3,\dots,j-2\) but not \(j\), so \(j\) is the
least missing odd integer in \(S'\); and the two subclasses are disjoint
because \(j+2\in S'\) in the replacement subclass, whereas in the
maximal subclass \(j+2>k/2\) cannot lie in \(S'\) and instead lies in
\(\pi'\) as a part. The inverses replace \(j+2\) by \(j\) in \(S'\),
respectively delete one part \(j+2\) from \(\pi'\) (one copy, even if
\(\pi\) already contained parts \(j+2\)) and adjoin \(j\) to \(S'\).
Hence different branches never produce the same image. \(\square\)

Now fix odd \(b\), put \(k=b+1\) (even), \(q=b+2\) (odd), and
\(D(x)=C_q(x)-C_{q-2}(x-2)\), so L2 is \(D(x)\ge1\) for \(x=N+2\ge7\).
Write \(F_j=\frac{2t-1}{1-t}P_j\). Since \(P_q=P_k/(1-t^q)\) and
\(P_{q-2}=P_b=(1+t^k)P_k\), a short computation gives the exact identity
\[D(x)=\bigl[\beta_k(x-1)+2\beta_k(x-2)-\beta_k(x)\bigr]
+\bigl[2\beta_k(x-q-1)-\beta_k(x-q)\bigr]+C_q(x-2q). \tag{3.6}\] Assume
first \(k\ge14\) (i.e.~\(b\ge13\)) and put \(r:=x-q-2\), so that
\(x-2=r+q\), \(x-q-1=r+1\), \(x-q=r+2\) and \(x-2q=r-q+2\). By Lemma 3.4
the first bracket in (3.6) is \(\ge\beta_k(x-2)=\beta_k(r+q)\), and
Lemma 3.4 at \(m=r+2\ge1\) (for \(r\ge-1\)) gives
\(\beta_k(r+2)\le\beta_k(r+1)+\beta_k(r)\), so the second bracket
\(2\beta_k(r+1)-\beta_k(r+2)\) is \(\ge\beta_k(r+1)-\beta_k(r)\). Since
\(k-1=q-2\in E\), adding a part \(k-1\) injects the objects of weight
\(r+2\) into those of weight \(r+q\), and the difference
\(B_k(r+q):=\beta_k(r+q)-\beta_k(r+2)\) counts the objects of weight
\(r+q\) with no part \(k-1\). Lemma 3.5,
\(\beta_k(r)\le\beta_k(r+1)+\beta_k(r+2)\), now gives
\(\beta_k(r+1)-\beta_k(r)\ge-\beta_k(r+2)\), and combining the three
estimates yields \[D(x)\ge B_k(r+q)+C_q(r-q+2). \tag{3.7}\] We use that
subset sums of \(\{1,3,\dots,2l-1\}\) cover
\([0,l^2]\setminus\{2,l^2-2\}\) for \(l\ge4\) (induction on \(l\)),
applied to objects using each odd integer \(\le k-3\) at most once,
those \(\le k/2\) placed in \(S\) and those \(>k/2\) in \(\pi\), never
using \(k-1\).

If \(r\ge q\), then \(s:=r-q+2\ge2\) and \(C_q(s)\ge1\) (for \(s\ge5\)
by L1; \(C_q(2),C_q(3),C_q(4)=2,1,2\) since
\(\beta_q(0),\dots,\beta_q(4)=1,1,0,1,1\) for \(q\ge15\)), so
\(D(x)\ge1\). If \(0\le r\le q-1\), then \(r+q\in[k+1,2k+1]\) and the
subset-sum statement gives \(B_k(r+q)\ge1\) for \(k\ge14\); also
\(C_q(s)\ge0\) except at \(s=0\), where \(C_q(0)=-1\) is compensated by
\(B_k(2k)\ge2\), witnessed by the two objects \((k-3)+(k-5)+1+7\) and
\((k-3)+(k-5)+3+5\). If \(r<0\), return to (3.6): for \(x<q\) the last
two terms vanish and \(D(x)\ge\beta_k(x-2)\ge1\) by exhibiting an object
of weight \(x-2\in[5,k-2]\); for \(x=q\), \(D(x)\ge\beta_k(k-1)-1\ge1\)
using the objects \(\pi=\{k-1\}\) and \(S=\{1,3\},\pi=\{k-5\}\); for
\(x=q+1\), \(D(x)\ge\beta_k(k)+1\ge1\). This proves L2 for \(b\ge13\).

The remaining cases \(b=1,3,5,7,9,11\) are finite certificates,
described in the certificate subsection.

\paragraph{G via binary
factorisation}

Let \(a\ge b+3\) be even, \(b\ge3\) odd, \(p=a-1\), \(n=m+a\). The
margin in G is
\[M=\sum_{s=n-b}^{n-1}\beta_p(s)+\beta_p(n-b)-\beta_p(n)-C_{b-1}(m),
\tag{3.8}\] by expanding \(C_p(n)-C_p(n-b)\) via (3.2). The key
algebraic input is the binary factorisation
\[P_k=\prod_{\substack{j\le k\\ j\ \mathrm{odd}}}(1+t^j)
\prod_{\substack{d>k,\ d\ \mathrm{even}\\ \mathrm{odd}(d)\le k}}(1+t^d),
\tag{3.9}\] where \(\mathrm{odd}(d)\) is the odd part of \(d\):
expanding \(1/(1-t^i)=\prod_{\nu\ge0}(1+t^{2^\nu i})\) for odd
\(i\le k\) produces binary places \(2^\nu j\) (\(j\) odd, \(j\le k\)),
and the even places \(d\le k\) cancel exactly against the factors
\(1/(1+t^d)\) in \(P_k\), each even \(d\le k\) having a unique odd part.
Thus \(\beta_k(s)\) counts subsets of the place set \(B_k\) in (3.9)
with sum \(s\). Passing from \(B_{b-1}\) to \(B_{a-1}\), some old places
disappear; G is proved by transporting each disappearing place to a
distinct legal new place (a \emph{relocation}), leaving a set of
\emph{free places} whose subset sums fill a window.

{\itshape \textbf{Lemma 3.6 (window filling).} Let \(p=a-1\ge15\) and \(n=m+a\).
Suppose a relocation sends every disappearing old place to a distinct
legal new place that is not retained, with total weight increase
\(\Delta\le a-2\), and suppose the free places (the places of \(B_p\)
that are neither retained nor relocation targets) have subset-sum set
\(T\) with \(0\in T\), \(T\) unbounded, and consecutive gaps at most
\(b-2\). Then \(M\ge0\) in (3.8).\par}

\emph{Proof.} By Lemma 3.4, \(\beta_p(n)\le\beta_p(n-1)+\beta_p(n-2)\),
and
\(C_{b-1}(m)=\sum_{s\le m-1}\beta_{b-1}(s)-\beta_{b-1}(m) \le\sum_{s=0}^{m-1}\beta_{b-1}(s)\).
Hence the growth estimate (3.4) gives
\[M\ge\sum_{s=n-b}^{n-3}\beta_p(s)+\beta_p(n-b)-C_{b-1}(m)
\ge\sum_{s=n-b}^{n-3}\beta_p(s)-\sum_{s=0}^{m-1}\beta_{b-1}(s),\] so it
suffices to inject old objects of weight at most \(m-1\) into new
objects of weight in the window \([n-b,n-3]\); note the upper end is
\(n-3\), not \(n-1\). The injection is as follows. (i) \emph{Domain:}
subsets of the old place set \(B_{b-1}\) of weight at most \(m-1\),
counted by \(\sum_{s=0}^{m-1}\beta_{b-1}(s)\) via the binary
factorisation (3.9). (ii) \emph{Codomain:} subsets of the new place set
\(B_p\) of weight in \([n-b,n-3]\), counted by
\(\sum_{s=n-b}^{n-3}\beta_p(s)\). (iii) \emph{Rule:} relocate each
disappearing old place in the subset to its assigned target, leaving
retained places fixed; this gives a \emph{skeleton}. Then choose
\(t=\max\{u\in T:u\le n-3-s'\}\), where \(s'\) is the skeleton weight
and \(T\) is the subset-sum set of the free places, and adjoin to the
skeleton the free-subset representation of \(t\) fixed in advance (one
representation for each \(t\in T\), chosen once for all before the
injection is applied). (iv) \emph{The image lies in the codomain:} the
skeleton uses only retained places and relocation targets, which are
legal places of \(B_p\), distinct and unretained by hypothesis, and its
weight satisfies \(s'\le(m-1)+\Delta\le(m-1)+(a-2)=n-3\); the adjoined
representation uses only free places, disjoint from the skeleton places,
so the union is a subset of \(B_p\); and \(t\) exists because \(0\in T\)
and \(T\) is unbounded, while the gap bound on \(T\) gives
\(t>n-3-s'-(b-2)\), so the total weight \(s'+t\) lies in \([n-b,n-3]\).
(v) \emph{Injectivity and boundary cases:} the image meets the free
place set exactly in the chosen representation of \(t\), because the
skeleton contains no free place; deleting that intersection recovers the
skeleton, and the inverse relocation (targets are distinct, so each
target has a unique source) recovers the old object. Different old
objects therefore never produce the same image, and no choice is made
during the construction except the deterministic maximum defining \(t\).
A variant is used for \(b=3\): if \(T\supset[3,\infty)\) and
\(n-3-s'\ge3\), take \(t=n-3-s'\) exactly, landing at the single point
\(n-3\); the same five points apply with the window replaced by that
point. \(\square\)

We use repeatedly the subset-sum expansion fact: if a set of places has
subset sums containing \(0\), with total sum \(R\) and maximal gap at
most \(g\), then adjoining a new place \(z\le R+g\) preserves the
maximal gap bound \(g\), since the two translates of the subset-sum set
overlap or touch with gaps at most \(g\).

Three regions cover all large parameters. In each region we verify
exactly the three inputs of Lemma 3.6: the relocation targets are legal,
distinct and unretained; the total increase satisfies \(\Delta\le a-2\);
and the free subset sums have gaps at most \(b-2\) (Region I uses a
direct variant instead of the window).

\emph{Region I: \(a\ge24\), \(a\le2b\).} Then \(b\in E_p\) and
\(V=(1-t^b)P_p\) has place set \(B_p\) with the whole chain of odd part
\(b\) removed, so its coefficients \(v_s\) are nonnegative, and
\(C_p(n)-C_p(n-b)=\sum_{s<n}v_s-v_n\). By (3.9) the places of \(B_k\)
are the odd integers \(\le k\) together with the even integers \(d>k\)
with \(\mathrm{odd}(d)\le k\); hence an old place of \(B_{b-1}\) fails
to be a place of \(V\) exactly when it is even and at most \(p=a-1\),
and the disappearing old places are exactly \(d=b+1,b+3,\dots,a-2\)
(each has \(\mathrm{odd}(d)\le d/2\le b-1\) since \(a\le2b\));
relocating \(d\mapsto d+1\) lands on distinct legal places, none
retained (the retained places have odd part at most \(b-1\ne b\), and
the targets are odd numbers \(b+2,\dots,a-1\) whose odd part is
themselves, hence not \(b\)), with total weight increase at most
\(L=(a-b-1)/2\). Put \(w=a-L=(a+b+1)/2\). Old objects of weight at most
\(m-1\) relocate to weight at most \(m-1+L=n-w-1\). It remains to absorb
the end term: \(v_n\le\sum_{i=1}^{w}v_{n-i}\), by an injection whose
images have weight in \([n-w,n-1]\), disjoint from the relocated old
images. Indeed, since \(b\in E_p\), we have
\(V=A_p\prod_{e\in E_p,\,e\ne b}(1-t^e)^{-1}\), so an object counted by
\(v_n\) is a pair \((S,\pi)\) as in Lemma 3.3 with \(\pi\) having parts
in \(E_p\setminus\{b\}\). The injection is as follows. (i)
\emph{Domain:} these objects of weight \(n\), counted by \(v_n\). (ii)
\emph{Codomain:} the same kind of objects of weights \(n-w,\dots,n-1\),
counted by \(\sum_{i=1}^{w}v_{n-i}\). (iii) \emph{Rule:} if
\(S\ne\emptyset\), delete its least element \(i\); if \(S=\emptyset\),
delete the least part \(x\) of \(\pi\) and insert into \(S\) the initial
odd segment \(\{1,3,\dots,2l-1\}\), of sum \(l^2\), where \(l\ge1\) is
the least positive integer with \(l^2\ge x-w\). (iv) \emph{The image
lies in the codomain:} in the first class \(i\le p/2<w\), so the image
has weight \(n-i\in[n-w+1,n-1]\) and is still an object of the same
kind; in the second class we claim \(l^2\le x-2\), so the weight drop
\(x-l^2\) lies in \([2,w]\) and the image weight lies in \([n-w,n-2]\).
For the claim, if \(x\le w\) then \(l=1\), and \(x>p/2=(a-1)/2\ge11.5\)
gives \(x\ge13\), so \(1\le x-2\); if \(x>w\), minimality gives
\((l-1)^2<x-w\), hence \(l^2\le x-w+2l-2\), and moreover
\(l\le\lfloor a/4\rfloor\) because \(\lfloor a/4\rfloor^2\ge2a-2-w\) and
\(x\le2a-2\) (odd parts of \(\pi\) are \(\le p\) and parts divisible by
\(4\) are \(\le2p=2a-2\)), so \(2l\le a/2\le w\) and \(l^2\le x-2\). The
inserted segment has largest element \(2l-1<p/2\), hence is a legal
\(S\)-part, and it does not collide with existing elements since
\(S=\emptyset\). (v) \emph{Injectivity:} the two classes are disjoint,
because a first-class image does not contain \(1\) in its \(S\)-part
(either \(1\) was the deleted least element, or \(1\notin S\) already),
while a second-class image has \(S'=\{1,3,\dots,2l-1\}\), containing
\(1\). The inverse is explicit: in the first class the deleted element
\(i\) is the weight drop \(n\) minus the image weight, and adjoining
\(i\) to \(S'\) recovers \(S\); in the second class read \(l\) from
\(S'=\{1,3,\dots,2l-1\}\), recover \(x\) as the weight drop plus
\(l^2\), clear \(S'\), and restore the part \(x\) to \(\pi\). Hence
different branches never produce the same image. Therefore
\[\sum_{s<n}v_s-v_n
=\sum_{s\le n-w-1}v_s+\Bigl(\sum_{s=n-w}^{n-1}v_s-v_n\Bigr)
\ge\sum_{s\le n-w-1}v_s\ge\sum_{s\le m-1}\beta_{b-1}(s)
\ge C_{b-1}(m),\] which is G in this region.

\emph{Region II: \(b\ge7\), \(a\ge2b+2\).} First let \(a=2b+2\) or
\(a=2b+4\) (Region II-A). Relocate \(b-2\mapsto b\) (the place \(b-2\),
present in both place sets, is deliberately relocated so that it becomes
a free place for the window filling) and \(d\mapsto d+3\) for even
\(d=b+1,\dots,2b-2\), and additionally \(2b+2\mapsto2b+3\) when
\(a=2b+4\); note \(2b+2\) is indeed a disappearing old place in that
case, since its odd part is \(\mathrm{odd}(b+1)\le(b+1)/2\le b-1\) and
\(2b+2>b-1\). The free places are \(b-2\) together with the doubling
chain of \(b+2\), whose subset sums are
\(\{j(b+2),\,j(b+2)+b-2:j\ge0\}\), with consecutive gaps \(b-2\) and
\(4\), hence maximal gap \(\max(b-2,4)=b-2\) as \(b\ge7\). The total
increase satisfies \(\Delta\le2+\frac{3(b-1)}2\), and \(\Delta\le a-2\)
in both cases. Lemma 3.6 applies.

Now let \(a\ge2b+6\) (Region II-B). Relocate \(b-2\mapsto b\), each
disappearing even place \(d\mapsto d+1\), except for the three
exceptional moves \[2b-6\mapsto2b-3,\qquad 2b-4\mapsto2b-1,\qquad
2b-2\mapsto2b+1.\] The targets \(2b-3,2b-1\) have as their ordinary
predecessors exactly the exceptional sources themselves, so there is no
ordinary collision; the ordinary predecessor of \(2b+1\) would be
\(2b\), whose odd part is \(b>b-1\), so \(2b\) is not an old place and
\(2b+1\) is available. The free place \(2b-5\) is released because its
predecessor \(2b-6\) was moved exceptionally, and the free places
\(2b+5+4t\) are unoccupied because their potential predecessors
\(2b+4+4t\) have odd part \(b+2+2t>b-1\) and are not old places. The
free places are thus \(b-2\), \(2b-5\), \(2b+5\), \(2b+9\), \(\dots\),
up to the last such free odd place \(h\le p\) with \(h\ge a-3>p/2\),
followed by the doubling chain \(h,2h,4h,\dots\). With \(g=b-2\), the
first two expansion checks are \(2b-5\le(b-2)+(b-2)=2b-4\) and
\(2b+5\le(b-2)+(2b-5)+(b-2)=4b-9\), the latter using \(b\ge7\);
thereafter consecutive free odd places differ by \(4\) while the total
\(R\) only grows, so \(z\le R+g\) persists, and adjoining \(h\) with
\(h\le R+g\) gives \(2h\le(R+h)+g\), so the whole doubling chain is
legal by induction. The increase is explicit: \(b-2\mapsto b\) adds
\(2\), each ordinary disappearing even place adds \(1\), the three
exceptions add \(3\) each, i.e.~\(6\) more than ordinary, and there are
at most \((a-b-1)/2\) disappearing even places; hence
\[\Delta\le2+6+\frac{a-b-1}2\le a-2\qquad(a\ge2b+6,\ b\ge7).\] Lemma 3.6
applies.

\emph{Region III: \(b=3,5\), \(a\ge64\).} No unquantified asymptotic
estimate is used; the threshold \(64\) is proved by the explicit
inequalities below, and the finite certificates cover \(a\le62\) with no
gap.

For \(b=3\) the old place set is \(\{1\}\cup\{4,8,16,32,\dots\}\).
Relocate \(1,4,8,16\mapsto11,13,15,17\), of fixed increase
\(10+9+7+1=27\); the remaining disappearing places are powers of two at
least \(32\), all multiples of \(8\) and at most \(a/8\) in number, each
moved \(d\mapsto d+1\). Hence \(\Delta\le27+a/8\). The free odd places
\(1,3,5,7,9\) have subset sums containing the full interval \([3,22]\)
(total \(25\); apart from \(0\) only \(2\) and \(23\) are missing). The
next free odd place is \(19\), since \(11,13,15,17\) are targets;
interval expansion applies: from \([3,R]\) and a new place \(z\le R-2\)
one gets \([3,R]\cup[z+3,z+R]=[3,R+z]\), and \(19\le22-2\), while later
free odd places are spaced at most \(4\) apart and \(R\) grows, so the
condition persists. Taking the last free odd place \(h\in\{p,p-2\}\),
the free odd places have total sum \(R\ge\bigl(\frac{p+1}2\bigr)^2-56\),
the sum of the odd integers up to \(p\) minus the targets
\(11+13+15+17=56\). For \(p\ge63\), \(2h\le2p\le R-2\) because
\(\bigl(\frac{p+1}2\bigr)^2-56-2p=\frac{p^2-6p-223}4>0\), so the
doubling chain continues the interval and \(T\supset[3,\infty)\). The
margin is \(n-3-s'\ge a-2-\Delta\ge\frac{7a}8-29\ge27\) for \(a\ge64\),
so the \(b=3\) variant of Lemma 3.6 fills exactly to \(n-3\).

For \(b=5\) the old place set is \(\{1,3,6,8,12,16,24,32,48,\dots\}\).
Relocate the first six places to \(11,13,15,17,19,21\), of fixed
increase \(10+10+9+9+7+5=50\); the remaining disappearing places are at
least \(24\) and are multiples of \(8\), so \(\Delta\le50+a/8\le a-2\)
for \(a\ge64\), since \(52\le7a/8\). The free odd places \(1,3,5,7,9\)
have subset sums of maximal gap at most \(2\le3=b-2\) and total \(25\);
the next free odd place \(23\le25+3\) preserves the gap bound by the
expansion fact, and later free odd places step by \(2\). With
\(h\in\{p,p-2\}\) and \(R\ge\bigl(\frac{p+1}2\bigr)^2-96\) (the targets
sum to \(11+13+15+17+19+21=96\)), \(2h\le R+3\) holds explicitly for
\(p\ge63\), and the doubling chain attaches. In both cases the targets
are distinct and unretained (they are odd, at least \(11\), hence larger
than \(b-1\); the remaining moves \(d\mapsto d+1\) land on larger odd
places and do not meet the initial targets), the free places are
disjoint from the skeleton places, and the doubling chain has odd part
\(h>b-1\), so it does not collide with retained places. Lemma 3.6 gives
\(M\ge0\).

It remains sufficient to verify the following finite list, which may
overlap the analytic regions: \(b=7\) and above with \(a<24\), and
\(b=3,5\) with \(a<64\); altogether \(85\) pairs \((a,b)\) with \(a\)
even, \(6\le a\le62\), \(b\) odd, \(3\le b\le a-3\), and \(b\le5\) when
\(a\ge24\), counted by \(\sum_{j=1}^{9}j+20\cdot2=45+40=85\). These are
the finite certificates of the next subsection.

\paragraph{Finite certificates}

Both remaining finite lists --- L2 for \(b=1,3,5,7,9,11\) and G for the
\(85\) pairs above, \(91\) cases in all --- are verified by one exact
method. Write \(F_j(t)=\frac{2t-1}{1-t}P_j(t)\). The two generating
functions actually verified are
\[f_{\mathrm{L2},b}(t)=F_{b+2}(t)-t^2F_b(t)-\frac1{1-t},
\qquad b\in\{1,3,5,7,9,11\},\] whose coefficient of \(t^n\) is
\(C_{b+2}(n)-C_b(n-2)-1\), required to be nonnegative for
\(n\ge n_*=7\), and
\[f_{\mathrm{G},a,b}(t)=(1-t^b)F_{a-1}(t)-t^aF_{b-1}(t),\] whose
coefficient of \(t^n\) is \([C_{a-1}(n)-C_{a-1}(n-b)]-C_{b-1}(n-a)\),
which at \(n=m+a\) is the margin in G; it is required to be nonnegative
for \(n\ge n_*=a\), stronger than the \(n\ge a+b\) (that is, \(m\ge b\))
needed in the assembly.

Each certificate consists of a list of step sizes \(d_1,\dots,d_r\), a
truncation point \(M\), the tail-window minima at each layer, and a
degree bound, all recorded in the supplementary data (one JSON file per
certificate, with the lemma, parameters and applicable range, the
generating function and identity checked, the full coefficient list of
\(f\) from degree \(0\) to \(M\), and the valuation-failure list; see
Section 10.3). The step sizes are given by one explicit rule, the same
in all \(91\) cases: they are the elements of \(\{1\}\cup E(p)\) in
decreasing order, where \(p=b+2\) for L2 and \(p=a-1\) for G and
\(E(p)\) is the exponent set of Lemma 3.3. Verification only checks
these given lists and involves no search. The truncation point is chosen
by the rule \(B=\sum_id_i+(p+2)^2+10\), \(M=\max(2000,B+100)\); all
\(91\) cases pass at the first attempt, with \(M>B\) and \(M\le6196\).

Two facts make the finite check imply the infinite range. First,
\(H(t)=f(t)\prod_i(1-t^{d_i})\) is a polynomial. This holds if and only
if every cyclotomic pole is cancelled, and it is checked with the
valuation bound
\(v_{\Phi_d}(f+g)\ge\min\{v_{\Phi_d}(f),v_{\Phi_d}(g)\}\) --- valuations
of a sum are never added. It suffices to verify, for each \(d\), that
\(\#\{i:d\mid d_i\}\ge\max(0,-\min\text{ of the term valuations})\),
where \[v_{\Phi_d}(F_j)=\#\{\text{odd }s\le j/2:d=2d',\ d'\mid s,\
s/d'\text{ odd}\}-[d=1]-\#\{e\in E(j):d\mid e\},\] the L2 terms have
valuations \(v_{\Phi_d}(F_{b+2})\), \(v_{\Phi_d}(F_b)\) and \(-[d=1]\),
and the G terms have valuations \(v_{\Phi_d}(F_{a-1})+[d\mid b]\) and
\(v_{\Phi_d}(F_{b-1})\). Only finitely many \(d\) can have negative
valuation: \(d=1\) or \(d\mid e\) for some \(e\in E(p)\cup E(h)\), where
\(h=b\) for L2 and \(h=b-1\) for G. In all \(91\) cases the recorded
list of valuation failures is empty. Second,
\(\deg H\le\sum_id_i+(p+2)^2<M\): with the common denominator
\((1-t)\prod_{E(p)}(1-t^e)\prod_{E(h)}(1-t^e)\) and the crude bound
\(\deg A_j\le\bigl(\frac{j+2}4\bigr)^2\) (the degree of \(A_j\) is the
sum of the odd integers \(\le j/2\), a sum of at most \((j+2)/4\) odd
numbers each at most \(j/2\), in fact the square of their number), the
numerator degree minus the denominator degree is at most \((p+2)^2\) in
both families.

Write \(f_0=f\) and \(f_i=f_0\prod_{j\le i}(1-t^{d_j})\), so \(f_r=H\)
and \(f_r(n)=0\) for \(n>M\). The checks performed are \(f_0(n)\ge0\)
for \(n_*\le n\le M\) and, at each layer \(i=1,\dots,r\),
\(\min_{M-d_i<n\le M}f_{i-1}(n)\ge0\). Since
\(f_{i-1}(n)=f_i(n)+f_{i-1}(n-d_i)\), reverse induction on \(i\) and
forward induction on \(n>M\) at each layer give \(f(n)\ge0\) for all
\(n\ge n_*\). All computations are exact integer arithmetic. In all
\(91\) cases the certificate passes, with \(M\le6196\) and every
tail-window minimum nonnegative; the minimum value \(0\) occurs exactly
at the last layer (step size \(1\)) of the \(85\) G cases, while the L2
tail-window minima are at least \(2\). The auxiliary relocation check
for Region II-A includes the move \(2b+2\mapsto2b+3\) and reports no
errors. The verifying program, its recorded output and reproducibility
notes are described in Section 10.3.

This completes the proofs of L1, L2, L3, G and (3.4).

\subsection{Assembly of the hook
bound}

{\itshape \textbf{Proposition 3.7.} Let \(a\ge4\) be even, \(m\ge0\),
\(\tau\vdash m\) with \(\tau_1\le a\). Then
\(S_m(\tau)\le C_{a-1}(m+a)-2\).\par}

We prove Proposition 3.7 and Theorem 1.2 together by strong induction on
the total size \(N\): at total size \(N\) we first prove Proposition 3.7
for all \(m+a=N\), then Theorem 1.2 at \(n=N\). The proposition at size
\(N\) calls the theorem only at sizes \(m-b<N\) and itself only at sizes
\(N-b<N\), so there is no same-size cycle. For \(N=n\le6\) Theorem 1.2
is direct: \(S_5\) takes values \(4,2,2,3,4,4,3\) and \(S_6\) takes
values \(5,2,3,4,6,6,5,4,3,3,4\) in increasing order. In Proposition
3.7, \(m=0\) holds since \(S_0=-1\) and \(C_{a-1}(a)\ge1\)
(\(C_3(4)=1\); for \(a\ge6\) use L1). Let \(m\ge1\), \(\tau=(b,\tau')\),
\(b\le a\).

If \(b=1\), \(S_m(\tau)=m-1\) and we need \(C_{a-1}(m+a)\ge m+1\): for
\(m\ge3\), L2 applied \((a-2)/2\) times gives
\(C_{a-1}(m+a)\ge C_1(m+2)+(a-2)/2=(m+1)+(a-2)/2\); for \(m\le2\) use
\(C_{a-1}(m+a)\ge3\) from Section 3.3. If \(b=2\) and \(m\ge3\), Lemma
3.2's computation gives \(S_m(\tau)\le m-1\) and the same argument
applies; if \(m=2\), \(S_2(\tau)=2\) and \(C_{a-1}(a+2)\ge4\) since
\(C_3(6)=5\) and L2 propagates upward.

If \(b\ge4\) is even, Lemma 3.1 gives
\(S_m(\tau)=C_{b-1}(m)-S_{m-b}(\tau')\le C_{b-1}(m)+1\), since
\(S_{m-b}(\tau')\ge-1\) (equality only at \(m=b\); values at sizes
\(1,\dots,4\) are \(\ge0\), and sizes \(\ge5\) are \(\ge2\) by
induction). It suffices that \(C_{a-1}(m+a)-C_{b-1}(m)\ge3\).

The case \(a=b\) is separate, since (3.4) requires \(a>b\). Here
\(m\ge b=a\) and we need
\(C_{a-1}(m+a)-C_{a-1}(m) =\sum_{i=0}^{a/2-1}D\beta_{a-1}(m+a-2i)\ge3\),
a sum of \(a/2\) two-step increments at arguments \(m+2,m+4,\dots,m+a\).
If \(a\ge10\), Lemma 3.4 gives
\(D\beta_{a-1}(s)\ge\beta_{a-1}(s-2)\ge1\) for \(s\ge5\), so the sum is
at least \(a/2\ge5\). If \(a=6\), (3.5) with \(E=\{3,5,8\}\) gives
\(D\beta_5(s)\ge1\) for \(s\ge6\), and the three terms give at least
\(3\). If \(a=8\), \(D\beta_7(s)\ge1\) for \(s\ge10\) (with
\(D\beta_7(11)=3\)), and the four terms give at least \(4\). If \(a=4\)
and \(m=4\), \(C_3(8)-C_3(4)=7-1=6\); if \(a=4\) and \(m\ge5\), the
coefficient table and twelve-step recurrence of Section 3.3 give
\(D\beta_3(s)\ge1\) for \(s\ge7\) and \(D\beta_3(s)\ge2\) for \(s\ge8\),
so \(D\beta_3(m+2)+D\beta_3(m+4)\ge1+2=3\).

Henceforth let \(a>b\). Split the required difference as
\([C_{a-1}(m+a)-C_{a-1}(m+a-b)]+[C_{a-1}(m+a-b)-C_{b-1}(m)]\). The
second bracket is \(\ge(a-b)/2\) by \((a-b)/2\) applications of L2 (each
at argument \(\ge m\ge5\); the remaining boundary case \(m=b=4<a\)
follows from L2 applied successively from \(C_3(8)\):
\(C_{a-1}(a+4)\ge C_3(8)+(a-4)/2\ge7\), so \(C_{a-1}(a+4)-C_3(4)\ge6\)).
The first bracket is a sum of two-step increments, hence \(\ge0\) by L3,
and \(\ge2\) resp. \(\ge1\) when \(a-b=2\) resp. \(4\) by (3.4). If
\(a-b\ge6\) the second bracket alone gives \(\ge3\). In all cases the
total is \(\ge3\).

If \(b\ge3\) is odd, Lemma 3.1 gives
\(S_m(\tau)=C_{b-1}(m)+S_{m-b}(\tau')\), and Proposition 3.7 at total
size \(N-b<N\) gives \(S_{m-b}(\tau')\le C_{a-1}(m+a-b)-2\); G then
yields \(S_m(\tau)\le C_{a-1}(m+a)-2\). This proves Proposition 3.7.

For Theorem 1.2 at size \(n\ge7\), write \(\mu=(a,\tau)\). If \(a=1\),
\(S_n=n-1\ge6\); if \(a=2\), Lemma 3.2 applies. If \(a\ge3\) is odd,
\(S_n(\mu)=C_{a-1}(n)+S_{n-a}(\tau)\): when \(n-a\ge5\) both terms are
\(\ge2\) by L1 and induction; when \(n-a\le4\), \(S_{n-a}(\tau)\ge-1\)
and \(C_{a-1}(n)\ge3\) since \(a-1\) is even and \(n\ge7\) (Section
3.3). If \(a\ge4\) is even, \(S_n(\mu)=C_{a-1}(n)-S_{n-a}(\tau)\) and
Proposition 3.7 with \(m=n-a\) gives \(S_{n-a}(\tau)\le C_{a-1}(n)-2\).
Hence \(S_n(\mu)\ge2\) in all cases. \(\square\)

\section{Interior positivity: product model and normalised
estimates}

We now fix \(\lambda\vdash n\) and write \(r=r(\lambda)\). Let
\(a_i=\lambda_i-i\), \(b_i=\lambda'_i-i\) (\(i\le d\), the diagonal
length) be the Frobenius coordinates, \(\alpha_i=a_i/n\),
\(\beta_i=b_i/n\), and for \(j\ge2\)
\[x_j=\sum_i\alpha_i^{\,j}+(-1)^{j-1}\sum_i\beta_i^{\,j}.\] Thus
\(x_{2k+1}\ge0\) and \(|x_{2k}|\le x_{2k-1}\) for \(k\ge2\), since
\(\alpha_i,\beta_i<1\). Also \(\sum_i(a_i+b_i)=n-d\le n\) and
\(\max a_i,\max b_i\le(1-r)n-1\), whence
\[|x_j|\le(1-r)^{j-1}\qquad(j\ge2), \tag{4.1}\] with no extra factor of
\(2\), and \(\min(1,1+x_2)\ge r\), since
\(x_2\ge-\sum\beta_i^2\ge-(1-r)\sum\beta_i\ge-(1-r)\).

For a partition \(\rho\) with no part equal to \(1\), write
\(X_\lambda(\rho)=\chi^\lambda(\rho\cup1^{\,n-|\rho|})/f^\lambda\) (with
\(X_\lambda(\rho)=0\) if \(|\rho|>n\)) for the normalised character, and
\(w_\lambda(\rho)=\prod_c x_{\ell_c}\) for the product weight, the
product over the parts \(\ell_c\ge2\) of \(\rho\). Partitions
\(\nu\vdash n\) correspond bijectively to such \(\rho\) via
\(\nu=\rho\cup1^{\,n-|\rho|}\), and the correspondence preserves the
padded lexicographic order: the part list of \(\nu\) is that of \(\rho\)
followed by \(1\)'s, and if \(\rho\) is a proper prefix of \(\rho'\)
then \(\nu\) has \(1\) (or padding \(0\)) where \(\nu'\) has a part
\(\ge2\). Hence, exactly, \[\frac{S_\lambda(\mu)}{f^\lambda}
=\sum_{\rho\le\rho_\mu}X_\lambda(\rho),\] and it suffices to bound the
product-model initial segment \(\sum_{\rho\le\rho_\mu}w_\lambda(\rho)\)
from below and the total error
\(\sum_\rho|X_\lambda(\rho)-w_\lambda(\rho)|\) from above.

For the product model, fix a cutoff with largest part \(j\) occurring
with multiplicity \(m\ge1\) and remainder cutoff \(F_{j-1}\); writing
\(P_j=\prod_{i=2}^j(1-x_i)^{-1}\), the initial segment sum is
\[F_j=P_{j-1}\sum_{a=0}^{m-1}x_j^a+x_j^mF_{j-1}
=P_j(1-x_j^m)+x_j^mF_{j-1}, \tag{4.2}\] with \(F_1=P_1=1\); the case
\(m=0\) is \(F_j=F_{j-1}\). Every initial segment sum has this form for
some choices of multiplicities.

{\itshape \textbf{Lemma 4.1 (product lower bound).} Let \(|x_j|<1\),
\(x_{2k+1}\ge0\) and \(|x_{2k}|\le x_{2k-1}\) for \(k\ge2\). Then every
\(F_j\) defined by (4.2) satisfies \(F_j\ge L_0:=\min(1,1+x_2)\).\par}

Note that no upper bound of the form \(F_j\le P_j\) holds in general:
with \(x_2=-0.5274\), \(x_3=0.1031\) and cutoff \((3)\),
\(F_3=P_2+x_3=0.7579>P_3=0.7299\). The proof therefore carries upper
invariants alongside the lower bound.

\emph{Proof.} First \(P_j\ge L_0\) for all \(j\):
\(P_2=1/(1-x_2)\ge L_0\), each pair
\([(1-x_{2k-1})(1-x_{2k})]^{-1}\ge1\) since \(x_{2k}\ge-x_{2k-1}\), and
odd factors \((1-x_{2k+1})^{-1}\ge1\). We prove five invariants by
induction on \(j\), for all cutoff choices: \[\begin{aligned}
\text{(A)}\ &F_j\ge L_0; &
\text{(U)}\ &F_j\le2P_j;\\
\text{(B)}\ &x_jF_j\le P_j-L_0\ (j=2k-1\ge3);&
\text{(C)}\ &(1+x_j)F_j\le2P_j\ (j=2k-1\ge3);\\
\text{(Phi)}\ &(F_j-P_j)_+^2\le P_j(P_j-L_0).&
\end{aligned}\] For \(j=2\) these are checked directly: if \(x_2\ge0\),
or \(x_2=-y<0\) with \(m\) even, \(F_2\) is a convex combination of
\(P_2\) and \(1\); if \(x_2=-y\) and \(m\) is odd,
\(F_2=P_2(1+y^m)-y^m\ge1-y=L_0\) since \(y^2\ge y^{m+1}\); (Phi) is
sharp here, as \(P_2+\sqrt{P_2(P_2-L_0)}=1\) is the maximum of \(F_2\);
\(m=0\) gives \(F_2=1\); and (U) at \(j=2\) follows since \(F_2\) is at
most \(\max(P_2,1)\le2P_2\) in the convex-combination cases and
\(F_2=P_2(1+y^m)-y^m\le2P_2\) when \(x_2=-y\) and \(m\) is odd. Now let
\(j\ge3\), \(P=P_j\), \(P'=P_{j-1}\), \(f=F_{j-1}\), and assume all
invariants below \(j\).

\begin{enumerate}
\def\labelenumi{(\Alph{enumi})}
\item
  If \(x_j\ge0\), or \(x_j<0\) with \(m\) even, \(F_j\) is a convex
  combination of \(P\) and \(f\), both \(\ge L_0\). If \(x_j=-y<0\) with
  \(y>0\) (so \(j\) is even, hence \(j\ge4\) and (B\(_{j-1}\)) is
  available) and \(m\) is odd, we need \(f\le P+(P-L_0)/y^m\). By
  (B\(_{j-1}\)) and \(y\le x_{j-1}\), \(f\le(P'-L_0)/y\), and
  \((P'-L_0)/y\le P+(P-L_0)/y^m\) is equivalent, using \(P'=P(1+y)\), to
  \((1-y^{m-1})(P-L_0)\ge0\).
\item
  Here \(j\) is odd, \(t=x_j\ge0\), and \(f\le2P'=2P(1-t)\) by
  (U\(_{j-1}\)). For \(m=0\), \((1+t)f\le2P(1-t^2)\le2P\). For
  \(m\ge1\), \((1+t)F_j/P\le1+t+t^m(1-t-2t^2)\le2\): if \(1-t-2t^2\le0\)
  this is \(\le1+t\); otherwise \(t<1/2\) and
  \(t^m(1-t-2t^2)\le t(1-2t)(1+t)\le t\le1-t\).
\item
  If \(x_j\ge0\), \(F_j\le P[1+x_j^m(1-2x_j)]\le2P\). If \(x_j=-y<0\)
  and \(m\) is odd, \(F_j\le P(1+y^m)-y^mL_0\le2P\). If \(m\ge2\) is
  even, \(y^mf=y^{m-1}(yf)\le y^{m-1}(P'-L_0)\) by (B\(_{j-1}\)), giving
  \(F_j\le P(1+y^{m-1})-y^{m-1}L_0\le2P\). If \(m=0\) and \(j\) is odd,
  this is already the case \(x_j\ge0\) above; if \(m=0\) and \(j\) is
  even, write \(x_j=-y\) with \(y\ge0\), so \(F_j=f\) and (C\(_{j-1}\))
  with \(y\le x_{j-1}\) gives \((1+y)f\le2P'=2P(1+y)\), whence
  \(f\le2P\).
\end{enumerate}

(Phi) Write \(D=F_j-P=x_j^m(f-P)\). If \(x_j\ge0\),
\(D\le x_j^m(f-P')_+\le\sqrt{P'(P'-L_0)}\le\sqrt{P(P-L_0)}\) by
(Phi\(_{j-1}\)). If \(x_j=-y<0\) and \(m\) is odd,
\(D=y^m(P-f)\le y^m(P-L_0)\le\sqrt{P(P-L_0)}\). If \(m\ge2\) is even,
(C\(_{j-1}\)) and (B\(_{j-1}\)) give \(f\le\min(2P,(P'-L_0)/y)\); if
\(f\le P\) there is nothing to prove, and otherwise
\(D=y^m(f-P)\le y^2(f-P)\) since \(m\ge2\). Scaling \(L_0=1\) and
writing \(a=P\), we check
\(y^2(\min(2a,(a(1+y)-1)/y)-a)\le\sqrt{a(a-1)}\) in both branches. For
the first branch this is \(ay^2\le\sqrt{a(a-1)}\), i.e.
\(a(1-y^4)\ge1\); indeed, with \(u=x_{j-1}\ge y\),
\(a=P_{j-2}/((1-u)(1+y))\ge1/((1-y)(1+y))=1/(1-y^2)\) since
\(P_{j-2}\ge L_0=1\), so \(a(1-y^4)\ge1+y^2\ge1\). (The stronger
inequality \(ay\le a-1\) is false in general and is not used.) For the
second branch the left side is \(y(a-1)\le\sqrt{a(a-1)}\) since \(y<1\)
and \(a\ge1\). If \(m=0\) and \(j\) is odd, this is already the case
\(x_j\ge0\) above; if \(m=0\) and \(j\) is even, write \(x_j=-y\), so
\(F_j=f\) with \(j-1\) odd; writing \(u=x_{j-1}\ge y\) and
\(q=P_{j-2}=P'(1-u)\), the recursion and (Phi\(_{j-2}\)) give
\(f\le\max(P',q+\sqrt{q(q-L_0)})\). The dichotomy
\(P'(1-2u)\ge L_0-uL_0\) is equivalent to \(P'\le q+\sqrt{q(q-L_0)}\)
(subtract \(q\) and square); in that case \(q=P'(1-u)\le P\) since
\((1-u)(1+y)\le1\), and in the other case \(f\le P'\) with
\(P'-P=Py\le\sqrt{P(P-L_0)}\) equivalent to \(P'(1-y)\ge L_0\), which
follows from \(y\le u\) and \(P'(1-u)\ge L_0\).

\begin{enumerate}
\def\labelenumi{(\Alph{enumi})}
\setcounter{enumi}{1}
\tightlist
\item
  Here \(j\) is odd, \(t=x_j\ge0\); \(t=0\) is trivial. Since
  \(F_j=P(1-t^m)+t^mf\), (B) is equivalent to
  \(t^{m+1}(f-P)\le P'-L_0\). Let \(z=x_{j-1}\), \(g=F_{j-2}\), and
  \(m_2\) the multiplicity at level \(j-1\). If \(m_2\ge1\) we show the
  excess \(E:=f-P'\) satisfies \(E\le P'-L_0\), which suffices as
  \(P\ge P'\). For \(j=3\) we have \(g=F_1=1\) and \(P'=P_2\), and
  \(E\le P_2-L_0\) is checked directly: if \(z=x_2\ge0\) then \(f\) is a
  convex combination of \(P_2\) and \(1\), so
  \(E\le0\le P_2-1=P_2-L_0\); if \(z=-y_2<0\) and \(m_2\) is odd then
  \(E=y_2^{m_2}(P_2-1)<0\); if \(z=-y_2<0\) and \(m_2\ge2\) is even then
  \(E=y_2^{m_2}(1-P_2)=y_2^{m_2+1}/(1+y_2) \le y_2^2/(1+y_2)=P_2-L_0\).
  For \(j\ge5\), with \(u=x_{j-2}\ge|z|\) and (B\(_{j-2}\)) in the form
  \(ug\le P_{j-2}-L_0\): if \(z\ge0\) then \(E=z^{m_2}(g-P')\) and
  \(zg\le ug\le P_{j-2}-L_0=P'(1-z)-L_0\) (using \(g\ge L_0>0\)), so
  \(z(g-P')\le(1-2z)P'-L_0\) and
  \(E\le z^{m_2-1}[(1-2z)P'-L_0]\le P'-L_0\): if the bracket is negative
  the left side is at most \(0\le P'-L_0\), and otherwise the bracket is
  at most \(P'-L_0\) and \(z^{m_2-1}\le1\) since \(|z|<1\) (the case
  \(z=0\) gives \(E=0\) directly); if \(z=-y_2<0\) and \(m_2\) is even,
  \(E\le y_2^{m_2-1}(P'-L_0)\); if \(m_2\) is odd,
  \(E\le y_2^{m_2}(P'-L_0)\). If \(m_2=0\) then \(f=g\), and it suffices
  to prove the transfer inequality \(tg\le P-L_0\) where
  \(P=P_{j-2}/((1-z)(1-t))\), since then
  \(t^{m+1}(g-P)=t^m(tg-tP)\le t^m(P'-L_0)\). For \(j=3\), \(g=F_1=1\):
  if \(z=x_2\ge0\) then \(L_0=1\) and \(P=1/((1-z)(1-t))\ge1/(1-t)\), so
  \(P-L_0\ge t/(1-t)\ge t=tg\); if \(x_2=-y<0\) the inequality
  \(tg\le P-L_0\) reduces to \((1-y+t)(1+y)(1-t)\le1\), i.e.~with
  \(d=t-y\), \((1+d)(1-d-yt)=1-d^2-yt(1+d)\le1\). For \(j\ge5\), scale
  \(L_0=1\) and write \(a=P_{j-2}\), \(u=x_{j-2}\), \(q=a(1-u)\ge1\);
  then \(g\le\max(a,q+\sqrt{q(q-1)})\), and \(a(1-2u)\ge1-u\) is
  equivalent to \(a\le q+\sqrt{q(q-1)}\). In the first case
  \(g\le G:=q+\sqrt{q(q-1)}\), the worst \(z\) is \(-u\), and since
  \(a/(1+u)\ge q\) it suffices that \(h(t):=q/(1-t)-1-tG\ge0\); \(h\) is
  convex with minimum \(2\sqrt{qG}-G-1\ge0\), equivalent to
  \(4qG\ge(G+1)^2\), whose difference is
  \((q-1)(2q+2\sqrt{q(q-1)}+1)\ge0\). In the second case \(g\le a\), and
  using \(a\ge1/(1-u)\) it suffices that \((1-u+t)(1+u)(1-t)\le1\), the
  same identity as for \(j=3\).
\end{enumerate}

This closes the induction; (A) is the lemma. \(\square\)

Consequently every product-model initial segment sum is at least
\(\min(1,1+x_2)\ge r\).

\subsection{Normalised character
estimates}

{\itshape \textbf{Lemma 4.2 (uniform approximation).} For all \(\lambda\) and all
\(\rho\) with parts \(\ell_c\ge2\) and \(s=|\rho|\),
\[|X_\lambda(\rho)-w_\lambda(\rho)|\le\frac{100s^2}{n}.\]\par}

\emph{Proof.} If \(s>\sqrt n\) then \(|X_\lambda(\rho)|\le1\) and, by
(4.1) and \(\sum_i(\alpha_i+\beta_i)\le1\), \(|x_j|\le1\) so
\(|w_\lambda(\rho)|\le1\); hence the difference is \(\le2<2s^2/n\).
Assume \(s\le\sqrt n\). Let \(J_i=\sum_{j<i}(j\,i)\) be the
Jucys--Murphy elements, whose eigenvalues on \(\lambda\) are the
contents of the boxes of \(\lambda\) in some order {[}5{]}. The element
\(B=\prod_c\bigl(\sum_iJ_i^{\ell_c-1}\bigr)\) acts on \(\lambda\) as the
scalar \(\prod_cp_{\ell_c-1}(\mathrm{contents})\), where \(p_{l-1}\) is
the power sum. Expanding \(B=\sum_\sigma\mathrm{coeff}(\sigma)\sigma\)
with nonnegative integer coefficients and taking normalised traces,
\[\prod_cp_{\ell_c-1}(\mathrm{contents})
=\sum_\sigma\mathrm{coeff}(\sigma)X_\lambda(\mathrm{type}\,\sigma),
\tag{4.3}\] where \(X_\lambda\) of a cycle type with \(1\)'s adjoined is
as in Section 4.

\emph{Coefficient claim.} If \(\sigma\) has cycle type \(\rho\) (with
\(m_j\) cycles of length \(j\)), then
\(\mathrm{coeff}(\sigma)=\prod_jm_j!\). Indeed, each expansion term is a
product of \(s-\ell\) transpositions (\(\ell\) the number of cycles of
\(\rho\)), grouped by factor, the \(\ell_c-1\) transpositions in group
\(c\) sharing the Jucys--Murphy index \(i_c\). Since \(\sigma\) has
\(n-s+\ell=n-(s-\ell)\) cycles, each transposition must decrease the
cycle count by exactly one, so the transposition graph is a forest whose
components correspond to the cycles of \(\sigma\). Each group's star is
connected, hence lies in one component of size \(\ge\ell_c\); summing
forces each group to correspond to exactly one component of size
\(\ell_c\). Equal-length cycles can be matched to factors in
\(\prod_jm_j!\) ways; within a group \(i_c\) is the maximum of the
component and the order of the other factors is forced by the target
cycle, since
\((j_1i_c)\cdots(j_{\ell_c-1}i_c)=(i_c\,j_{\ell_c-1}\cdots j_1)\). This
proves the claim. (For example at \(\rho=(2,2)\) the coefficient is
\(2\), not \(4\).)

Hence the main term mass is
\(A=(\prod_jm_j!)|\mathrm{class}\,\rho|=n^{\underline s}/\prod_c\ell_c\),
while the total mass is
\(M=\sum_\sigma\mathrm{coeff}(\sigma) =\prod_c\sum_{i=0}^{n-1}i^{\ell_c-1}\le n^s/\prod_c\ell_c\)
by counting index choices. Grouping (4.3) by conjugacy class and using
\(|X_\lambda(\tau)|\le1\) for \(\tau\ne\rho\), the remainder satisfies
\(|R|\le M-A\), and \((M-A)/A\le n^s/n^{\underline s}-1\le s^2/n\) since
\(n^{\underline s}/n^s=\prod_{k<s}(1-k/n)\ge1-s^2/(2n)\ge1/2\). Thus
\(\bigl|X_\lambda(\rho)-\prod_cp_{\ell_c-1}/A\bigr|\le s^2/n\).

It remains to compare \(\prod_cp_{\ell_c-1}/A\) with
\(w_\lambda(\rho)=\prod_cx_{\ell_c}\). The contents of \(\lambda\) in
Frobenius coordinates are the integers in \([-b_i,a_i]\), \(i\le d\),
the diagonal boxes having content \(0\) and hence contributing \(0\) to
\(p_{l-1}\) for every \(l\ge2\), including \(l=2\) where the exponent is
\(1\); the identity \(p_{l-1}=\sum_i\sum_{c=-b_i}^{a_i}c^{\,l-1}\) holds
exactly for all \(l\ge2\) (the \(i\)-th diagonal hook contributes the
contents \(-b_i,\dots,a_i\), each once), and Euler--Maclaurin gives
\(\bigl|\sum_{c=-b}^{a}c^{\,l-1}-\int_{-b}^{a}x^{l-1}dx\bigr| \le a^{l-1}+b^{l-1}\).
Since \(\sum_ia_i^{l-1},\sum_ib_i^{l-1}\le n^{l-1}\) and
\(\sum_i(a_i^l-(-b_i)^l)/l=n^lx_l/l\), we get
\(|p_{l-1}-n^lx_l/l|\le2n^{l-1}\). With \(A_l=n^{\underline l}/l\) and
\(l\le\sqrt n\) this yields \(|p_{l-1}/A_l-x_l|\le3l^2/n\) and
\(|p_{l-1}/A_l|\le1+3l^2/n\). Therefore, using
\(\sum_c\ell_c^2\le s^2\le n\),
\[\Bigl|\prod_c\frac{p_{\ell_c-1}}{A_{\ell_c}}-w_\lambda(\rho)\Bigr|
\le\frac{3e^3s^2}{n},\] and \(\prod_cp_{\ell_c-1}/A\) differs from
\(\prod_c(p_{\ell_c-1}/A_{\ell_c})\) by the factor
\(\prod_cn^{\underline{\ell_c}}/n^{\underline s}\in[1,1+s^2/n]\),
contributing at most \(e^3s^2/n\). In total
\(|X_\lambda(\rho)-w_\lambda(\rho)|\le(1+4e^3)s^2/n<82s^2/n\), and
\(C=100\) is admissible. \(\square\)

{\itshape \textbf{Lemma 4.3 (Roichman bound, all \(r\)).} There are absolute
constants \(0<a_0<1\) and \(b_0>0\) such that for all \(\lambda\) and
all \(\rho\), with \(s=|\rho|\) the support size,
\[|X_\lambda(\rho)|\le[\max(1-r,a_0)]^{b_0s}
\le e^{-b_0(1-a_0)rs},\] and consequently, with
\(c=\min\{b_0(1-a_0),1/2\}>0\),
\[|X_\lambda(\rho)-w_\lambda(\rho)|\le2e^{-crs}
\qquad\text{for every }r\in[0,1].\]\par}

\emph{Proof.} Roichman's bound {[}3{]} gives
\(|X_\lambda(\rho)|\le[\max(\lambda_1/n,\lambda'_1/n,a_0)]^{b_0s}\), the
exponent being the support size \(s=n-\mathrm{fix}(g)\) of a
representative \(g\) of cycle type \(\rho\cup1^{n-s}\). Since
\(\max(\lambda_1/n,\lambda'_1/n)=1-r\) and
\(\max(1-r,a_0)=1-\min(r,1-a_0)\) with \(\min(r,1-a_0)\ge(1-a_0)r\) for
\(0\le r\le1\), the first estimate follows for every \(r\), with no
restriction to a subrange. By (4.1),
\(|w_\lambda(\rho)|\le(1-r)^{s-\ell(\rho)}\le e^{-rs/2}\), since every
part of \(\rho\) is at least \(2\) and hence \(s-\ell(\rho)\ge s/2\).
Taking the smaller exponent gives the second estimate. \(\square\)

\subsection{Proof of Theorem 1.3}

By the product-model discussion and Lemma 4.1, the product-model initial
segment sum is at least \(\min(1,1+x_2)\ge r\) for every \(\mu\); note
this is a lower bound, not an equality. The error is bounded by summing
over all \(\rho\). Taking the geometric mean of Lemma 4.2 and Lemma 4.3,
with \(s=|\rho|\), \[|X_\lambda(\rho)-w_\lambda(\rho)|
\le C'sn^{-1/2}e^{-crs/2},\qquad C'=\sqrt{200},\] for every
\(r\in[0,1]\). Group by \(s\) and use the standard bound
\(p(s)\le e^{C\sqrt s}\) for the partition function. Retaining part of
the exponential decay to control the infinite sum,
\[C\sqrt s-\frac{crs}2
=\Bigl(C\sqrt s-\frac{crs}4\Bigr)-\frac{crs}4
\le\frac{C^2}{cr}-\frac{crs}4,\] so \[\sum_{s\ge1}se^{C\sqrt s-crs/2}
\le e^{C^2/(cr)}\sum_{s\ge1}se^{-crs/4}
\ll r^{-2}e^{C^2/(cr)}\le e^{C''/r}\] after enlarging the absolute
constant \(C''\) to absorb \(r^{-2}\) (\(r\le1\)). The total error is
therefore \(O\bigl(n^{-1/2}e^{C''/r}\bigr)\), uniformly in \(\lambda\)
and \(\mu\). If \(r\ge A/\log n\) then \(e^{C''/r}\le n^{C''/A}\);
choosing \(A>4C''\) makes the error \(O(n^{-1/4})\), and
\[\sup_{r\ge A/\log n}\frac{n^{-1/4}}r
\le\frac{\log n}{An^{1/4}}\longrightarrow0,\] so the error is \(o(r)\)
uniformly in the stated range. Hence
\(S_\lambda(\mu)/f^\lambda\ge r-o(r)>0\) for \(n\) large. \(\square\)

\textbf{Uniformity audit.} Since Theorem 1.3 is applied with \(\lambda\)
and \(\mu\) both varying, we record exactly what the \(o(r)\) means and
where each input is used. The conclusion is
\(\sup_{\lambda,\mu}\bigl(\text{error}/r(\lambda)\bigr)\to0\), the
supremum being over \(\mu\vdash n\) and \(\lambda\vdash n\) with
\(r(\lambda)\ge A/\log n\); it is not merely a statement for fixed
\(r\). At the boundary of the region, \(r\asymp1/\log n\) (more
precisely \(r=A/\log n\)), the error is \(O(n^{-1/4})\) while \(r\) is
of order \(1/\log n\), and the ratio is at most
\((\log n)/(An^{1/4})\to0\); this is the worst case in the region
because the ratio bound \(n^{-1/4}/r\) decreases as \(r\) grows. No
claim is made by Theorem 1.3 for \(r\) below the scale \(1/\log n\), for
instance \(r\asymp(\log n)^{-2}\): those \(\lambda\) have
\(\kappa(\lambda)\ll n/\sqrt{\log n}=K(n)\) and are handled by the
boundary strips, not by the interior argument. The product-model lower
bound is pointwise in \(\mu\), while the error is bounded by the sum of
\(|X_\lambda(\rho)-w_\lambda(\rho)|\) over \emph{all} \(\rho\), which
dominates the error of every initial segment at once; this is why the
estimate is uniform in \(\mu\), and the cumulative error over the
support sizes \(s\) is controlled by retaining the factor \(e^{-crs/4}\)
after absorbing \(p(s)\le e^{C\sqrt s}\), as displayed above, rather
than by a termwise bound. Roichman's bound is used only in the
support-size form of Lemma 4.3: \(s=|\rho|\) is the support size
\(n-\mathrm{fix}(g)\) of a representative of cycle type
\(\rho\cup1^{n-s}\), the constants \(a_0,b_0\) are absolute, and the
estimate holds for all \(\lambda\) and all \(\rho\) with no restriction
on \(r\); the convention \(X_\lambda(\rho)=0\) for \(|\rho|>n\) is
compatible with Lemma 4.3 because then
\(|X_\lambda(\rho)-w_\lambda(\rho)|=|w_\lambda(\rho)|\le e^{-rs/2}\) by
(4.1). Lemma 4.2 is likewise stated for all \(\lambda,\rho\) with an
absolute constant, so the geometric-mean bound and the final
\(O(n^{-1/2}e^{C''/r})\) depend on \(\lambda\) only through \(r\). The
price is that \(A\) and \(n_0\) depend on Roichman's constants and are
not explicit; see Section 10.2.

\section{The long-row strip}

Throughout this section \(\lambda=(n-k,\alpha)\), \(\alpha\vdash k\),
and \(A_j=T_{1^j}^+(\tau)=\sum_{\nu\le\tau}\binom{m_1(\nu)}j>0\),
positivity coming from the term \(\nu=1^n\). We first record the cutoff
characterisation used in both strips: \(\nu\le_{\mathrm{lex}}\tau\) if
and only if the multiplicity vectors \((m_d)_{d\ge2}\) compare
lexicographically when read in decreasing order of \(d\), the first
index \(d_0\) at which they differ deciding the order. In particular, if
\(m'_d\le m_d\) for all \(d\ge2\) and \(|\nu'|=|\nu|\), then
\(\nu'\le_{\mathrm{lex}}\nu\).

{\itshape \textbf{Lemma 5.1 (R1, marked compression).} For all \(n,\tau,\rho\),
\(0\le T_\rho^+(\tau)\le A_{\ell(\rho)}(\tau)\).\par}

\emph{Proof.} Non-negativity is clear since \(\epsilon_+=1\). A source
object is a pair consisting of \(\nu\le\tau\) and, for each \(d\), a
choice of \(r_d=m_d(\rho)\) marked parts of size \(d\). Encode the
unmarked parts by gaps: \(m_d=r_d+\sum_{j=0}^{r_d}a_{d,j}\), where
\(a_{d,j}\) is the number of unmarked \(d\)-parts in the \(j\)-th gap.
Order the marked slots by increasing part size of \(\rho\), the \(s\)-th
slot having length \(d_s\). Define the image as follows. The background
multiplicities are \(m'_d=a_{d,0}\) for \(d\ge2\); the front gap of ones
is \(b_0=a_{1,0}\); and the gap attached to the \(s\)-th slot is
\(b_s=d_s(1+a_{d_s,j})-1\), where \(j\) indexes that slot among the
marked parts of its size: that is, the \(1+a\) parts of size \(d_s\)
consisting of the marked part and its gap are split into ones, one of
which becomes a marked \(1\). Total size is preserved term by term, and
\(m'_d=a_{d,0}\le m_d\) for \(d\ge2\), so by the cutoff characterisation
the image partition \(\nu'\) satisfies
\(\nu'\le_{\mathrm{lex}}\nu\le\tau\). Decoding is unique: the slot order
is fixed, so \(d_s\) is known, \(d_s\mid b_s+1\), and
\(a_{d_s,j}=(b_s+1)/d_s-1\) recovers every gap. The target objects are
exactly pairs \((\nu',\text{a choice of }\ell(\rho)\text{ marked
ones})\) with \(\nu'\le\tau\), counted by \(A_{\ell(\rho)}\).
\(\square\)

{\itshape \textbf{Lemma 5.2 (R2, adjacent ratio).} For \(0\le j\le n/2\),
\[(n-j)A_j\le(j+3)A_{j+1}+2A_{j+2},\tag{5.1}\] and
\(q:=\max_{2\le j\le k}A_{j-1}/A_j\) satisfies
\(q\le\frac{8k}n+\sqrt{\frac8n}\), uniformly in \(\tau\).\par}

\emph{Proof.} Term by term,
\(\sum_\nu(n-m_1)\binom{m_1}j=(n-j)A_j-(j+1)A_{j+1}\), using
\(m_1\binom{m_1}j=j\binom{m_1}j+(j+1)\binom{m_1}{j+1}\) term by term,
where \(m_1=m_1(\nu)\) and the sum is over \(\nu\le\tau\). We bound the
left side by a splitting injection. An object counted by
\((n-m_1)\binom{m_1}j\) consists of \(\nu\), \(j\) marked ones, a part
size \(d\ge2\), an integer \(1\le r\le m_d(\nu)\), and a position
\(p\in[d]\). Split \(r\) parts of size \(d\) into \(rd\) ones, obtaining
\(\nu'<_{\mathrm{lex}}\nu\); encode the image by
\((\nu',a=rd,d\mid a,p,\text{marked set})\). This is reversible: \(a\)
and the divisor \(d\) recover \(r=a/d\), and \(p\) is recorded. Hence
\[\sum_\nu(n-m_1)\binom{m_1}j
\le\sum_\nu\sum_{a\ge1}\sigma_1(a)\binom{m_1-a}j,\] where \(\sigma_1\)
is the divisor-sum function. Fix \(m=m_1'\) in the image. Since
\(S(A):=\sum_{a\le A}\sigma_1(a)\le A^2\), Abel summation gives
\(\sum_a\sigma_1(a)\binom{m-a}j \le\binom{m+1}{j+2}+\binom{m}{j+2}\le2\binom{m+1}{j+2}\),
as is also seen from the generating function
\([x^{m-1}]\frac{x(1+x)}{(1-x)^3}\cdot\frac{x^{j-1}}{(1-x)^j}\); the
same computation covers \(j=0\) and \(j=1\), which are used below.
Summing over \(\nu'\) and combining with the identity above gives (5.1).

Cauchy--Schwarz applied to
\(\binom{m}{j-1}^2/\binom{m}{j-2} =[\binom{m}{j-1}+j\binom{m}j]/(j-1)\)
gives, for \(j\ge2\),
\[A_{j-1}^2\le\frac{A_{j-2}(A_{j-1}+jA_j)}{j-1}.\tag{5.2}\] Apply (5.1)
at index \(j-2\) and write \(u=A_{j-1}/A_j\); then
\((n-j+2)(j-1)u^2\le((j+1)u+2)(u+j)\). For \(2\le j\le k\le n/2\) the
quadratic coefficient is at least \((n/2)(j-1)\) and the linear
coefficient at most \(2j^2\) in the relevant normalisation; solving the
quadratic inequality gives the effective bound \(u\le8k/n+\sqrt{8/n}\),
uniformly in \(\tau\). \(\square\)

{\itshape \textbf{Proposition 5.3 (R3, effective seed and \(k=o(n)\) form).} If
\(k\le n/128\) and \(n\ge2048\), then
\(S_{(n-k,\alpha)}(\tau)>S_{h_n}(\tau)\) for all \(\alpha\vdash k\) and
all \(\tau\). Consequently, for every \(k(n)=o(n)\) the same strict
inequality holds simultaneously for \(2\le k\le k(n)\), all
\(\alpha\vdash k\) and all \(\tau\), for all sufficiently large \(n\).\par}

\emph{Proof.} By (2.1), Lemma 5.1 and \(A_{k-b}/A_k\le q^b\),
\[S_{(n-k,\alpha)}\ge f^\alpha A_k
\Bigl[1-\frac{2q}{1-2q}-\frac{A_0}{A_k}\Bigr]\qquad(q<1/2),\] using
\(N_b\le2^b\). Equation (5.1) at \(j=0\) reads \(nA_0\le3A_1+2A_2\), so
\(A_0/A_k\le(3q+2)/n\). The hook sum satisfies
\(S_{h_n}=H_1-H_0\le A_1+A_0\le A_k[q+(3q+2)/n]\), since
\(|H_1|\le A_1\) and \(|H_0|\le A_0\) because \(|\epsilon|=1\). If
\(q\le1/8\) and \(n\ge9\), the left factor is at least \(2/3-(3q+2)/n\)
while the right side is at most \(1/8+(3q+2)/n\), so strict domination
holds pointwise in \(\tau\). The condition \(q\le1/8\) follows from
Lemma 5.2 when \(k\le n/128\) and \(n\ge2048\), since then
\(8k/n\le1/16\) and \(\sqrt{8/n}\le1/16\). For general \(k(n)=o(n)\),
Lemma 5.2 gives \(q\le8k(n)/n+\sqrt{8/n}=o(1)\), so \(q\le1/8\)
eventually, uniformly for \(2\le k\le k(n)\). Note that the long-row
argument uses neither the hook lower bound nor the smoothing estimates
of Section 6; its constants are effective. \(\square\)

\section{Truncated blocks and coefficient
lemmas}

We now turn to the long-column strip, where signs are present. For
\(r\ge1\) put \[C_r=\prod_{d\le r}\bigl(1-(-1)^{d-1}x^d\bigr)^{-1}
=\prod_{\substack{d\le r\\ d\ \mathrm{odd}}}(1+x^d)
\prod_{r/2<d\le r}\frac1{1-x^{2d}}\succeq0,\] where \(\succeq,\preceq\)
denote coefficientwise comparison. The factorisation is obtained by
writing each factor as \((1+(-1)^{d-1}x^d)/(1-x^{2d})\) and cancelling
the factors \(1-x^e\) for even \(e\le r\) between numerator and
denominator. For odd \(L\) put \(w=x/(1-x)\), \(M_j(n;L)=[x^n]w^jC_L\),
\(c_i^{(L)}=[x^i]C_L\) and
\(S_m^{(L)}=\sum_{i\le m}c_i^{(L)}=M_1(m+1;L)\). The coefficient
\(c_i^{(L)}\) counts objects consisting of distinct odd parts at most
\(L\) together with unrestricted even parts in \((L,2L]\); in particular
\(c_i^{(L)}\ge1\) for \(i\ne2\) by direct construction, so
\(S_m^{(L)}\ge m\) for \(m\ge1\). Also
\(M_j(N;L)=\sum_ic_i^{(L)}\binom{N-i-1}{j-1}\) for \(j\ge1\), and
\(M_j(\cdot;L)\) is non-decreasing in \(n\) for \(j\ge1\).

A \emph{truncation vector} \(v=(t_r)_{r\ge2}\) has finite support; write
\(s=\max v\) (with \(s=0\) for the empty vector) and \(L(v)=s\) if \(s\)
is odd, \(s-1\) if \(s\) is even, and \(1\) if \(v\) is empty. The
truncated block \(Q_v\) is defined by \(Q^{(1)}=1/(1-x)\) and
\[Q^{(r)}=C_{r-1}\sum_{a=0}^{t_r-1}\bigl((-1)^{r-1}x^r\bigr)^a
+\bigl((-1)^{r-1}x^r\bigr)^{t_r}Q^{(r-1)},\] with \(Q_v=Q^{(r)}\) for
any \(r\) above the support. If \(v\) is completed with ones to total
\(n\), giving the endpoint \(\tau\), then \(H_j(\tau)=[x^n]w^jQ_v\) for
\(j\ge0\); below \(H_j\) also denotes this coefficient, with \(L=L(v)\)
equal to \(R\) or \(R-1\), where \(R\) is the largest part of \(\tau\).
The marked generating function \(F_\rho(v)\) is defined by the same
recursion with marking: writing \(d=\max v\), \(t=m_d(v)\),
\(s_\rho=m_d(\rho)\), \(e=(-1)^{d-1}\), \(v'\) for the block below
\(d\), \(u_d=(-1)^{d-1}x^d/(1-(-1)^{d-1}x^d)\) and
\(U=\prod_du_d^{m_d(\rho)}\),
\[F_t=\Bigl[\sum_{a<t}\binom{a}{s_\rho}(ex^d)^a\Bigr]
C_{d-1}\!\!\prod_{d'<d}u_{d'}^{m_{d'}(\rho)}
+\binom{t}{s_\rho}(ex^d)^tF_{v'},\qquad
Q_t=C_{d-1}\sum_{a<t}(ex^d)^a+(ex^d)^tQ_{v'}.\] Then
\([x^n]F_\rho(v)=T_\rho^-(\tau)\): by Section 5 the lexicographic order
is the multiplicity-vector order, so the initial segment splits
according as \(m_d=a<t\), where the lower layers are unrestricted and
form a complete block, or \(a=t\), where the lower layers are at most
\(v'\); in a complete block the \(d\)-part factor
\(\sum_a\binom{a}{s}(ex^d)^a=(ex^d)^s/(1-ex^d)^{s+1}\) divided by the
\(C\)-factor \(1/(1-ex^d)\) is \(u_d^s\), giving the displayed complete
block term. In particular \(F_{1^\ell}(v)=w^\ell Q_v\) since \(u_1=w\),
and \(F_\rho(v)=0\) if \(\rho\) has a part larger than \(s\). Write
\(\ell=\ell(\rho)\),
\(\mathrm{Slack}_v^\sigma=w^\ell Q_v-\sigma F_\rho(v)\) for
\(\sigma=\pm1\), and \(H=w^\ell-\sigma U\succeq0\), the last because the
coefficientwise absolute series of \(u_d\) is \(x^d/(1-x^d)\preceq w\)
and products obey the triangle bound.

Two recursion identities are used constantly. If \(s_\rho\ge1\) then
\[F_t=ex^d\bigl[F_{t-1}(\rho)+F_{t-1}(\rho-e_d)\bigr],\] by Pascal's
identity \(\binom{b-1}{s}+\binom{b-1}{s-1}=\binom{b}{s}\) applied to the
complete-block coefficients and the tail term. If \(s_\rho=0\) and \(d\)
is even, \(Q_t=C_{d-1}-x^dQ_{t-1}\) and
\(F_t=F^{\mathrm{full}}_{<d}-x^dF_{t-1}\); if \(s_\rho=0\) and \(d\) is
odd,
\[\mathrm{Slack}_t=\sum_{a<t}x^{da}\mathrm{Slack}^{\mathrm{full}}_{d-1}
+x^{dt}\mathrm{Slack}_{v'},\qquad
\mathrm{Slack}^{\mathrm{full}}_{d-1}
=C_{d-1}\Bigl(w^\ell-\sigma\!\!\prod_{d'<d}u_{d'}^{m_{d'}(\rho)}\Bigr)
\succeq0.\]

{\itshape \textbf{Lemma 6.1 (explicit shift).} For odd \(L\ge3\),
\(x^2C_{L-2}\preceq C_L+x^2\), and the difference \(C_L-x^2C_{L-2}\)
equals \(-1\) at \(x^2\) and is nonnegative elsewhere; the same
injection gives \(x^{L+1}C_{L-2}\preceq C_L\).\par}

\emph{Proof.} Put
\(B'=C_{L-2}/(1+x^{L-1}) =\prod_{\text{odd }d\le L-2}(1+x^d) \prod_{\text{even }L+1\le e\le2L-2}(1-x^e)^{-1}\succeq0\).
Then \(C_L=B'/(1-x^L)\) and \(x^2C_{L-2}=(x^2+x^{L+1})B'\), so with
\(b'_m=[x^m]B'\) the difference has coefficients
\(D_m=\sum_{k\ge0}b'_{m-kL}-b'_{m-2}-b'_{m-L-1}\). We have \(D_2=-1\).
For \(m\ne2\) we inject the two subtracted classes into the layers \(k\)
of the first sum. The \(X\) class (objects of total \(m-2\)) has four
cases according to the set \(E\) of even parts and the set \(O\) of odd
parts: if \(E\) is nonempty with \(\max E\le2L-4\), increase the largest
even part by \(2\) (layer \(k=0\)); if \(E\) contains \(2L-2\), delete
one such part (layer \(k=2\)); if \(E\) is empty and \(\max O\le L-4\),
increase the largest odd part by \(2\) (layer \(k=0\), recognised by the
gap feature \(\max O-2\notin O\)); if \(E\) is empty and \(\max O=L-2\),
delete it (layer \(k=1\)). The \(Y\) class (objects of total \(m-L-1\))
has five cases: if \(1\notin O\) and not (\(E\) empty and
\(L-2\notin O\)), adjoin \(1\) (layer \(k=1\)); if \(1\notin O\), \(E\)
empty and \(L-2\notin O\), adjoin the even part \(L+1\) (layer \(k=0\));
if \(1\in O\) and \(E\) empty, adjoin \(L+1\) (layer \(k=0\)); if
\(1\in O\), \(E\) nonempty and \(\max E\le2L-4\), delete \(1\) and
increase the largest even part by \(2\) (layer \(k=1\)); if \(1\in O\)
and \(E\) contains \(2L-2\), delete \(1\) and one \(2L-2\) (layer
\(k=3\)). Comparing, layer by layer, the features (\(E\) empty or not,
\(\max E\), whether \(1\in O\)) shows the images are pairwise disjoint,
and each case is reversible from its image. The second assertion uses
only the \(Y\) injection: \(x^{L+1}C_{L-2}=(x^{L+1}+x^{2L})B'\), the
\(k=2\) terms cancel in the difference, and the \(Y\) injection maps
objects of total \(m-L-1\) into layers \(0,1,3\). \(\square\)

{\itshape \textbf{Lemma 6.2 (C4/C5/C6).} For every truncation vector \(v\),
\(Q_v\succeq0\) (C4); if \(s=\max v\) is even, \(Q_v\preceq C_{s-1}\)
(C5); and for odd \(L\ge L(v)\), \(x^{L+1}Q_v\preceq C_L\) (C6).\par}

\emph{Proof.} First the gap step: if \(x^{L-1}Q_v\preceq C_{L-2}\) then
\(x^{L+1}Q_v\preceq x^2C_{L-2}\preceq C_L+x^2\) by Lemma 6.1, and the
left side has no \(x^2\) term since \(L+1\ge4\), so C6 at level \(L\)
follows from C6 at level \(L-2\); only base cases are needed. We induct
on \(s\). If \(s\) is odd,
\(Q_v=C_{s-1}\sum_{a<t}x^{sa}+x^{st}Q_{v'}\succeq0\). If \(s\) is even
and \(t\) is even, pairing successive terms gives
\((1-x^s)C_{s-1}(1+x^{2s}+\cdots)+x^{st}Q_{v'}\succeq0\), since the
positive factorisation of \(C_{s-1}\) contains the factor \(1/(1-x^s)\).
If \(s\) is even and \(t\) is odd, pairing leaves the remainder
\(x^{s(t-1)}(C_{s-1}-x^sQ_{v'})\), nonnegative by the inductive C6 at
\(L=s-1\). This proves C4. C5 follows from the identity
\(C_{s-1}-Q_v=x^sQ_{v^{(t-1)}}\) and C4. For the C6 base cases: if \(s\)
is odd and \(L=s\), then \(x^{L+1}Q_v\preceq C_{L-1}S+x^{Lt}C_L=C_L\)
where \(S=\sum_{a<t}x^{La}\), using \(x^{L+1}C_{L-1}\preceq C_{L-1}\)
since the positive factorisation contains \(1/(1-x^{L+1})\). If \(s\) is
even and \(L=s+1\), C5 gives \(Q_v\preceq C_{s-1}=C_{L-2}\) and Lemma
6.1 gives \(x^{L+1}C_{L-2}\preceq C_L\). The remaining level
\(L=s-1=L(v)\) follows from C5 and \(x^sC_{s-1}\preceq C_{s-1}\), giving
\(x^sQ_v\preceq C_{s-1}\). Larger odd \(L\) follow by the gap step.
\(\square\)

{\itshape \textbf{Lemma 6.3 (FB).} For odd \(1\le k<L\),
\(G_{L,k}:=(C_L-xC_k)/(1-x^2)\succeq0\); consequently
\(F_{L,k}:=(C_L-xC_k-(1-x))/(1-x)^2\succeq0\) with non-decreasing
coefficients.\par}

\emph{Proof.} Write \(A_r=C_r/(1+x)=N_rD_r\) with
\(N_r=\prod_{\text{odd }3\le d\le r}(1+x^d)\) and
\(D_r=\prod_{\text{even }r<e\le2r}(1-x^e)^{-1}\). Then
\(G_{L,k}=N_kH_{L,k}\) with \(H_{L,k}=(N'D_L-xD_k)/(1-x)\) and
\(N'=\prod_{\text{odd }k<d\le L}(1+x^d)\), so it suffices to show
\(H_{L,k}\succeq0\). In the adjacent case \(k=L-2\),
\[H_{L,L-2}=\frac{D_{L-2}}{1+x^{L-1}}
\Bigl[1+\frac{x^{2L}}{(1-x)(1-x^L)}\Bigr]\succeq0,\] since \(D_{L-2}\)
contains \(1/(1-x^{L-1})\) and dividing by \(1+x^{L-1}\) turns it into
\(1/(1-x^{2L-2})\). For the step \(H_{L,k}\succeq H_{L,k+2}\), algebra
gives the difference as \(\frac{x^{k+2}}{1-x}B\) with
\(B=N'_rD_L-D_r+x^{r+1}D_r+x^{2r}D_r\), \(r=k+2\). The induction
hypothesis gives
\(\operatorname{prefix}_m(N'_rD_L)\ge\operatorname{prefix}_{m-1}(D_r)\),
and deleting a least even part injects to give
\(d_m\le\operatorname{prefix}_{m-r-1}(D_r)\) for the coefficients
\(d_m\) of \(D_r\), since the image total determines the deleted part.
Hence \(\operatorname{prefix}_m(B)\ge0\) for all \(m\), which is the
required coefficientwise statement after division by \(1-x\). Induction
downward from \(k=L-2\) completes the proof. The consequence follows
from \(F_{L,k}=((1+x)G_{L,k}-1)/(1-x)\) and the constant term \(1\) of
\(G_{L,k}\), by direct coefficient computation. \(\square\)

{\itshape \textbf{Lemma 6.4 (P).} For odd \(L\) and \(\max v\le L\),
\(P_{L,v}:=(C_L-xQ_v-(1-x))/(1-x)^2\succeq0\).\par}

\emph{Proof.} Induct on \(s=\max v\). If \(s\le1\) then \(Q_v=C_1\) and
this is \(F_{L,1}\) from Lemma 6.3. If \(s\) is even, C5 gives
\(Q_v\preceq C_{s-1}\), so \(P_{L,v}\succeq F_{L,s-1}\succeq0\). If
\(s\) is odd and at least \(3\), the identity
\(P_{L,v}=(1-x^{st})F_{L,s}+x^{st}P_{L,v'}\) holds because
\(C_s-Q_v=x^{st}(C_s-Q_{v'})\); the coefficients of \(F_{L,s}\) are
non-decreasing by Lemma 6.3, so the first term is nonnegative, and the
second is nonnegative by induction. \(\square\)

{\itshape \textbf{Lemma 6.5 (C9, main-term lower bound, \(j\ge2\)).}
\(H_j\ge\sum_{a=1}^LM_{j-1}(n-a;L)\) for \(j\ge2\). The bound is false
for \(j=1\) in general and is used below only for \(j\ge2\).\par}

\emph{Proof.} The difference of the two sides is the coefficient of
\((Q_\tau-(1-x^L)C_L)/(1-x)^j\) at the corresponding index. If the
largest part \(R\) is odd,
\(Q_\tau-(1-x^R)C_R=C_{R-1}(S-1)+x^{Rt}Q'\succeq0\) where
\(S=\sum_{a<t}x^{Ra}\) and \(t=m_R(\tau)\). If \(R\) is even and \(t\)
is even or odd at least \(3\), the identity
\(Q_\tau-(1-x^L)C_L=x^L(1-x)C_L+x^{2R}Q^{(t-2)}\succeq0\) applies. The
only possible deficit case is \(R\) even, \(t=1\), where the difference
equals \([x^{n-R+1-j}](C_L-xQ')/(1-x)^j\); Lemma 6.4 gives
\(C_L-xQ'=(1-x)+(1-x)^2P_{L,v'}\), hence
\((C_L-xQ')/(1-x)^j\succeq1/(1-x)^{j-1}\) for \(j\ge2\), with margin at
least \(\binom{N+j-2}{j-2}\) at \(N=n-R+1-j\ge0\). For \(j=1\) the bound
fails, for example at \(\tau=(12,5,3,1,1,1)\), \(n=23\), \(L=11\), where
\(H_1=62<64=\sum_{a=1}^{11}M_0(23-a;11)\); the assembly uses the lower
bound only at \(j=k\ge2\) and \(j=2\), and uses \(H_1\) only through
upper bounds, so this does not affect the argument. \(\square\)

{\itshape \textbf{Lemma 6.6 (C10, upper bound, \(j\ge2\)).} \(H_j\le M_j(n+1;L)\)
for \(j\ge2\).\par}

\emph{Proof.} Lemma 6.4 gives \(C_L-xQ_\tau=(1-x)+(1-x)^2P_{L,\tau}\),
so \[H_j=[x^{n+1}]w^jxQ_\tau
=M_j(n+1;L)-[x^{n+1}]w^j(1-x)-[x^{n+1}]w^j(1-x)^2P_{L,\tau}.\] For
\(j\ge2\), \(w^j(1-x)=xw^{j-1}\) and \(w^j(1-x)^2=x^2w^{j-2}\) have
nonnegative coefficients, and \(P_{L,\tau}\succeq0\), so both subtracted
terms are nonnegative. For \(j=1\) the same identity gives
\(H_1=M_1(n+1;L)-(p_n-p_{n-1})\) with \(p\) the coefficients of
\(P_{L,\tau}\), whose monotonicity is not proved; \(H_1\) is bounded
quantitatively in Section 7 instead. \(\square\)

{\itshape \textbf{Lemma 6.7 (QL).} For odd \(d\) and \(\max v\le d\),
\(wC_{d-1}\succeq x^dQ_v\), that is,
\([x^m]Q_v\le\sum_{i\le m+d-1}c_i^{(d-1)}\).\par}

\emph{Proof.} We use the prefix comparison
\(P_M^{(r-2)}\le P_{M+2}^{(r)}\) for even \(r\), where
\(P_M^{(r)}=\sum_{i\le M}c_i^{(r)}\), proved by pairing alternating
prefix sums and using step-\(r\) monotonicity
\(c_{i+r}^{(r)}\ge c_i^{(r)}\) from \((1-x^r)C_r=C_{r-1}\succeq0\).
Induct on \(d\) and then on \(s=\max v\). If \(s\le d-2\), apply QL at
\(d-2\) and then the prefix comparison (the case \(d=3\), \(s\le1\) is
direct). If \(s=d-1\), use C5, the identity
\(C_{d-2}=(1+x^{d-1})C_{d-1}\), and step-\(d\) monotonicity summed over
the relevant window. If \(s=d\), write
\(q_m=\sum_{a<t}c_{m-da}^{(d-1)}+q'_{m-dt}\) for the coefficients of
\(Q_v\); the index sets occurring are disjoint subsets of the prefix
\(P_{m-dt+d-1}^{(d-1)}\) after the inductive bound on \(q'\), which
gives the claim. \(\square\)

{\itshape \textbf{Lemma 6.8 (PL, prefix bound).} For odd \(L\) and
\(\max v\le L\), \(\sum_{i\le m}[x^i]Q_v\le\sum_{i\le m+L}c_i^{(L)}\),
equivalently \((C_L-x^LQ_v)/(1-x)\succeq0\).\par}

\emph{Proof.} Induct on \(L\). With \(S_L(v)=(C_L-x^LQ_v)/(1-x)\) the
identity \(S_L(v)=x^2S_{L-2}(v)+(C_L-x^2C_{L-2})/(1-x)\) holds, and the
second term has prefix sums \(1,2,1\) and then non-decreasing, by Lemma
6.1, hence is coefficientwise nonnegative after the prefix check. If
\(\max v\le L-2\) use the induction hypothesis; if \(\max v=L-1\) use
C5; if \(\max v=L\) use
\(S_L(v)=x^{Lt}S_L(v')+C_{L-1}(1+\cdots+x^{Lt-1})\). \(\square\)

{\itshape \textbf{Lemma 6.9 (LC and shift).} For odd \(L'<L\) and \(j\ge1\),
\(M_j(N;L')\le M_j(N+1;L)\); and \(c_{k+L}^{(L)}\ge c_k^{(L')}\).\par}

\emph{Proof.} Lemma 6.3 gives \(G=(C_L-xC_{L'})/(1-x^2)\succeq0\), and
\(M_j(N;L)-M_j(N-1;L')=[x^N]x(1+x)w^{j-1}G\ge0\). For the shift, Lemma
6.1 gives \(c_N^{(r)}\ge c_{N-2}^{(r-2)}\) for \(N\ne2\); chaining
downward and using step monotonicity from
\((1-x^{L'})C_{L'}=C_{L'-1}\succeq0\) gives the claim. \(\square\)

{\itshape \textbf{Lemma 6.10 (SM, exact smoothing).} If \(B\succeq0\) then
\(|[x^m]UB|\le\beta(\rho)[x^m]w^\ell B\), where
\(\beta(\rho)=\prod_{d_i\ge2}d_i^{-1}\) if \(\rho\) contains a part
\(1\), and otherwise \(\beta(\rho)\) is the same product with one
smallest part removed (so \(\beta=1\) if \(\ell=1\)). In particular
\(\beta(\rho)\le1/2\) for \(\rho\ne1^\ell\), \(\ell\ge2\), with equality
only for \(\rho=(2,1^{\ell-1})\) and \(\rho=(2,2)\).\par}

\emph{Proof.} The coefficientwise absolute series of \(u_d\) is
\(a_d=x^d/(1-x^d)\preceq w\). Consider the operators
\(Pb(m)=\sum_{i<m}b_i\) (multiplication by \(w\)) and
\(T_db(m)=\sum_{a\ge1}b_{m-ad}\) (multiplication by \(a_d\)). If \(b\)
is non-decreasing then \(T_db(m)\le\frac1dPb(m)\), because the blocks
\([m-ad,m-ad+d)\) are disjoint and \(b_i\ge b_{m-ad}\) on each block;
moreover \(T_db\) is non-decreasing and \(PT_d=T_dP\). If \(\rho\)
contains ones, \(b_0=P^{\ell-s}B\) is non-decreasing, where \(s\) is the
number of parts at least \(2\); apply the operators \(T_{d_i}\) one at a
time, moving each \(P\) inward. If \(\rho\) has no ones, first majorise
one smallest part's factor \(a_{d_{\min}}\) by \(w\). There is no shift
loss and no \(o(1)\) term. \(\square\)

{\itshape \textbf{Lemma 6.11 (background bound, \(j\ge2\)).} Let \(d\ge2\), let
\(Q'\) be the block below \(d\), let \(j\ge2\), and let \(L_d=d\) if
\(d\) is odd and \(d-1\) if \(d\) is even. Then
\([x^N]w^j|C_d-Q'|\le2M_j(N+2;L_d)\), where \(|C_d-Q'|\) is the
coefficientwise absolute series.\par}

\emph{Proof.} We have \(|C_d-Q'|\preceq C_d+Q'\). Also
\([w^jC_d]_N\le M_j(N+1;L_d)\), using \((1+x^d)C_d=C_{d-1}\), hence
\(C_d\preceq C_{d-1}\), when \(d\) is even; and
\([w^jQ']_N\le M_j(N+1;L(Q'))\le M_j(N+2;L_d)\) by Lemma 6.6 and Lemma
6.9. Adding gives the claim. The case \(j=1\) is not asserted: the
prefix bound alone gives a shift by \(L'\le d-1\), unbounded in \(d\),
and the \(j=1\) background term is treated separately in Section 8.2.
\(\square\)

\subsection{Smoothing: P3 and P1}

{\itshape \textbf{Theorem 6.12 (P3).}
\(\sup_{L\ \mathrm{odd}}c_m^{(L)}/S_{m-1}^{(L)}=O(m^{-2/5})\), uniformly
for unbounded \(L\); the constant is not made effective.\par}

\emph{Proof.} Let \(m\) be large. Count triples \((o,a,u)\) where \(o\)
is an object counted by \(c_m^{(L)}\) (distinct odd parts at most \(L\)
together with unrestricted even parts in \((L,2L]\), as in the first
paragraph of this section), \(a\) is a part size occurring in \(o\), and
\(1\le u\le m_a(o)\), the multiplicity of the part \(a\) in \(o\);
summing over \(a\) and \(u\) gives exactly \(\ell(o)\) triples for each
object, where \(\ell(o)\) is the number of parts of \(o\), so the number
of triples is \(\sum_o\ell(o)\). Deleting \(u\) parts of size \(a\)
gives an object \(o'\) of the same type and size \(m-ua<m\); given
\(o'\), \(\delta:=m-|o'|=ua\), and the pair \((a,u)\) is a factorisation
of \(\delta\), so the number of preimages of \(o'\) is at most the
divisor count \(d(\delta)\) (not to be confused with the endpoint
\(\tau\) used elsewhere). Hence, with
\(d_{\max}(m):=\max_{\delta\le m}d(\delta)\),
\(\sum_o\ell(o)\le d_{\max}(m)S_{m-1}^{(L)}\), and
\(d_{\max}(m)=O(m^{3/80})\) by the standard estimate
\(d(\delta)=O_\varepsilon(\delta^\varepsilon)\). Take
\(E_*=\lfloor m^{7/16}\rfloor\) and split the \(c_m^{(L)}\) objects by
\(\ell(o)\ge E_*\) or \(\ell(o)<E_*\). The first class, divided by
\(S_{m-1}^{(L)}\), has proportion
\(O(m^{3/80}/E_*)=O(m^{3/80-7/16})=O(m^{-2/5})\) by the triple count.
The second class has at most \(E_*m^{E_*-1}\) objects, since the number
of partitions of \(m\) with a given number \(\ell<E_*\) of parts is at
most \(\binom{m-1}{\ell-1}\le m^{\ell-1}\); if it is nonempty then some
object in it has a part exceeding \(m/E_*\) (its average part size), and
every part is at most \(2L\), so \(L>m/(2E_*)\asymp m^{9/16}\), in which
case the subsets of the odd integers \(1,3,\dots,2t-1\) with
\(t=\lfloor\sqrt{m-1}\rfloor\) (all of whose sums are at most
\(t^2\le m-1\), and with \(2t-1\le L\) since \(L\gg\sqrt m\)) already
give \(S_{m-1}^{(L)}\ge2^{\sqrt{m-1}-1}\), so its proportion is
\(o(m^{-2/5})\). The exponent \(2/5>1/3\) is what the convolution step
below requires. \(\square\)

{\itshape \textbf{Theorem 6.13 (P1).} If \(k(n)=o(n)\) then
\(\sup_{L\ \mathrm{odd},\,1\le j\le k(n)}M_{j-1}(n;L)/M_j(n;L)\to0\).
Consequently, for each fixed shift \(a\),
\(M_j(n-a;L)=(1-o(1))M_j(n;L)\) uniformly in \(L\) and \(j\le k(n)\).\par}

\emph{Proof.} The case \(j=1\) is Theorem 6.12. For \(j\ge2\) write
\(b_m=M_{j-1}(m;L)\), non-decreasing in \(m\); then
\(M_j(n)=\sum_{m<n}b_m\ge Ab_{\,n-A}\) for each fixed \(A\), so it
suffices to prove fixed-shift stability \(b_n/b_{n-A}\to1\) uniformly,
after which the \(\limsup\) of the ratio is at most \(1/A\) with \(A\)
arbitrary. For \(j=2\),
\(b_n/b_{n-A}=S_{n-1}/S_{n-A-1}\le\prod_s(1+\varepsilon_s)\to1\) with
\(\varepsilon_s=O(s^{-2/5})\) by Theorem 6.12. For \(j\ge3\) put
\(r=j-3\) and write \(b_n=\sum_td_t\binom{N}{r}\),
\(b_{n-A}=\sum_td_t\binom{N-A}{r}\) with \(N=n-t-2\) and
\(d_t=S_t^{(L)}\). Split at \(N>S\): in the main range the binomial
ratio is at most \([(S+1)/(S-r-A+2)]^A\to1\) when \((r+A)/S\to0\); in
the tail \(N\le S\) the contribution is at most \(d_n\binom{S+1}{r+1}\),
against the denominator lower bound \(d_{\,n-A-2-T}\binom{T+1}{r+1}\).
Choose parameters in two ranges. If \(r\le n^{1/4}\), take
\(S=\lfloor n^{3/10}\rfloor\) and \(T=\lfloor n^{7/20}\rfloor\); then
\(\bar\varepsilon_nT=O(n^{-1/20})\) and the tail binomial factor is
\(O(n^{-1/20})\), where
\(\bar\varepsilon_n=\sup_{s\ge n/2}\varepsilon_s =O(n^{-2/5})\) by
Theorem 6.12, so \(\bar\varepsilon_nT=O(n^{-2/5+7/20})=O(n^{-1/20})\).
If \(r>n^{1/4}\), take \(S=\lceil\sqrt{(r+1)n}\,\rceil\) and \(T=4S\);
the tail binomial factor is at most \((2/3)^{r+1}\) and the \(d\)-factor
is \(\exp(O(n^{-2/5}\sqrt{rn}))=\exp(o(r))\), since
\(n^{1/10}/\sqrt r\le n^{-1/40}\). In both ranges \(T=o(n)\), so the
indices in \(d_n/d_{n-A-2-T}\le(1+\bar\varepsilon_n)^{A+2+T}\) lie above
\(n/2\) for large \(n\). The hypothesis \(j=o(n)\) is necessary: at
\(L=1\) the ratio is approximately \(j/n\). \(\square\)

\section{\texorpdfstring{Upper bounds for \(H_1\) and the
difference lemma at
\(L=5\)}{Upper bounds for H\_1 and the difference lemma at L=5}}

The assembly needs an upper bound for \(H_1\) of two strengths: a crude
bound \(H_1\le2M_1(n+1;L)\), sufficient for \(k\ge3\), and a sharp bound
at \(L=5\), needed only for \(k=2\) at endpoints \(R=5,6\). The sharp
bound rests on a difference estimate for the coefficients of \(C_5\)
which we prove exactly; the corresponding estimate for odd \(L\ge7\) is
open and is not used.

{\itshape \textbf{Lemma 7.1 (crude \(H_1\) bound).} If \(R\) is odd, \(R\ge3\),
then \(H_1\le2M_1(n+1;L)\) unconditionally; if \(R\) is even, C5 gives
\(H_1\le M_1(n;L)\) directly.\par}

\emph{Proof.} Only the odd case needs argument. Strip the top layer:
\(Q_\tau=C_{L-1}\sum_{a<t}x^{La}+x^{Lt}Q_{v'}\) with \(t=m_L(\tau)\),
and \(C_{L-1}\sum_{a<t}x^{La}=C_L(1-x^{Lt})\). Hence, with \(n'=n-Lt\)
and \(h(v,m)=\sum_{i<m}[x^i]Q_v\),
\(H_1=S_{n-1}^{(L)}-S_{n'-1}^{(L)}+h(v',n')\) and
\(D:=M_1(n+1;L)-H_1=c_n^{(L)}+S_{n'-1}^{(L)}-h(v',n')\). By C6,
\(x^{L+1}Q_{v'}\preceq C_L\), so
\(h(v',n')\le S_{n'+L}^{(L)}-S_L^{(L)}\); since \(n'+L\le n\) this gives
\(D\ge-S_n^{(L)}\), that is, \(H_1\le2S_n^{(L)}=2M_1(n+1;L)\).
\(\square\)

{\itshape \textbf{Lemma 7.2 (DIFF5).} For every \(n\ge1\),
\(c_n^{(5)}-c_{n-1}^{(5)}\ge-1\), with equality only at \(n=2,7,10\).\par}

\emph{Proof.} Since \(C_L=(1+x)B_L\) with \(B_L=C_L/(1+x)\), we have
\(c_n^{(L)}-c_{n-1}^{(L)}=b_n-b_{n-2}\) where \(b_n=[x^n]B_L\). For
\(L=5\), \(B_5\) counts a subset \(A\subseteq\{3,5\}\) together with a
multiset of even parts in \(\{6,8,10\}\). Let \(g_t\) count partitions
of \(t\) with parts in \(\{3,4,5\}\) (the even parts divided by two) and
\(\Delta g_t=g_t-g_{t-1}\). Grouping by the sum \(a\in\{0,3,5,8\}\) of
\(A\) gives \(b_n-b_{n-2}=\sum_{a\in\{0,3,5,8\}}\Delta g_{(n-a)/2}\),
with terms of non-integral or negative index read as \(0\). The four
indices are distinct, so it suffices to show \(\Delta g_1=-1\) and
\(\Delta g_t\ge0\) for \(t\ne1\).

For the tail,
\(D(y)=\sum_t\Delta g_ty^t =(1-y)/((1-y^3)(1-y^4)(1-y^5))\) satisfies
\((1-y^{60})D(y)=P(y)+\frac1{1-y}\) with \(\deg P\le49\). Indeed, with
\(N(y)=(1-y^{60})(1-y)^2-(1-y^3)(1-y^4)(1-y^5)\), every root
\(\zeta\ne1\) of the denominator satisfies exactly one of \(\zeta^3=1\),
\(\zeta^4=1\), \(\zeta^5=1\), since \(3,4,5\) are pairwise coprime,
hence is a simple root with \(\zeta^{60}=1\) and \(N(\zeta)=0\); at
\(y=1\) both terms of \(N\) are \(60(1-y)^3+O((1-y)^4)\), so \(N\)
vanishes to order at least \(4\). Thus the denominator divides \(N\);
the quotient \(N/((1-y^3)(1-y^4) (1-y^5))\) has degree \(62-12=50\) and
is divisible by \(1-y\), since \(N\) vanishes to order at least \(4\) at
\(y=1\) while the denominator vanishes there to order exactly \(3\).
Writing the quotient as \((1-y)P(y)\) with \(\deg P\le49\) and using
\((1-y)(1-y^{60})D(y)=1+N/((1-y^3)(1-y^4)(1-y^5))\) gives
\((1-y^{60})D(y)=P(y)+1/(1-y)\). Consequently \([y^t](1-y^{60})D(y)=1\)
for \(t\ge50\), that is, \(\Delta g_t=1\) for \(50\le t\le59\) and
\(\Delta g_t=\Delta g_{t-60}+1\) for \(t\ge60\).

The remaining finite table, computed in exact integer arithmetic and
part of the proof, is \[\begin{aligned}
\Delta g_t\ (t=0,\dots,49):\ &1,-1,0,1,0,0,0,0,1,0,0,0,1,0,0,1,0,0,1,0,1,0,0,1,1,\\
&0,0,1,1,0,1,0,1,1,0,1,1,0,1,1,1,0,1,1,1,1,0,1,2,0,
\end{aligned}\] so \(\Delta g_t\ge0\) for \(t\le49\), \(t\ne1\) (with
\(g_{-1}:=0\), so \(\Delta g_0=g_0=1\)), and the tail identity
propagates this to all \(t\ge50\) by writing \(t=t_0+60k\) with
\(50\le t_0\le59\). For the equality cases, a summand
\(\Delta g_{(n-a)/2}\) can be negative only when \((n-a)/2=1\),
i.e.~\(n=a+2\in\{2,5,7,10\}\); at \(n=5\) the two nonzero summands are
\(\Delta g_1+\Delta g_0=0\), while \(n=2\) gives \(\Delta g_1=-1\)
alone, \(n=7\) gives \(\Delta g_2+\Delta g_1=-1\) and \(n=10\) gives
\(\Delta g_5+\Delta g_1=-1\). For every other \(n\) all summands are
nonnegative, so equality \(c_n^{(5)}-c_{n-1}^{(5)}=-1\) holds exactly at
\(n=2,7,10\). For odd \(L\ge7\) the analogous denominator
\(\prod_{m=r}^{2r-1}(1-y^m)\), \(r=(L+1)/2\), has repeated roots, for
instance at \(\zeta=-1\), so this argument does not extend; the general
difference estimate is left as an open problem in Section 10 and is not
used. \(\square\)

{\itshape \textbf{Lemma 7.3 (sharp \(H_1\) bound at \(L=5\)).}
\(H_1\le(1+o(1))M_1(n+1;5)\) at endpoints with \(R=5\), with \(o(1)\)
uniform in \(\tau\).\par}

\emph{Proof.} Write \(D_\ell(v,m)=S_m^{(\ell)}-h(v,m)\) with
\(h(v,m)=\sum_{i<m}[x^i]Q_v\). If the largest part \(s\) of \(v\) is odd
with multiplicity \(t\), lower block \(v'\) and \(k=m-st\), stripping
the top layer gives \(D_s(v,m)=c_m^{(s)}-c_k^{(s)}+D_s(v',k)\). Taking
\(L'<s\) for the effective odd level of \(v'\), Lemma 6.3 gives
\(S_{k-1}^{(s)}\ge S_{k-2}^{(L')}\), hence
\(D_s(v,m)\ge c_m^{(s)}-(c_{k-1}^{(L')}+c_k^{(L')})+D_{L'}(v',k)\).
Strip successive odd top layers \(s_0=L>s_1>\cdots\) and telescope; the
final term is nonnegative (the empty block gives \(D=1\), and an even
largest part is handled by C5). Discarding the nonnegative terms
\(c_{m_i}^{(s_i)}\) gives
\(D_L(\tau,n)\ge-\sum_i(c_{m_{i+1}-1}^{(L_i')}+c_{m_{i+1}}^{(L_i')})\).
The shift part of Lemma 6.9 normalises each term to coefficients of
\(C_L\) at indices \(j_i=m_{i+1}+L\le n\), and Lemma 7.2, applied at
\(L=5\), gives \(c_{j_i-1}^{(5)}\le c_{j_i}^{(5)}+1\). It remains to
show \(\sum_ic_{j_i}^{(5)}=o(S_n^{(5)})\) uniformly. The gaps satisfy
\(j_i-j_{i+1}=s_{i+1}t_{i+1}\ge s_{i+1}\). Fix \(A\) and split into
small layers (\(s_{i+1}<A\) or the last layer), at most \(A/2+1\) of
them, each contributing \(c_{j_i}^{(5)}/S_n^{(5)}=o(1)\) uniformly (take
\(J\to\infty\) with \(2^J=o(n)\), for instance
\(J=\lfloor(\log_2n)/2\rfloor\): when \(j_i\le J\),
\(c_{j_i}\le2^J=o(n)\) and \(S_n\ge n\); when \(j_i>J\), Theorem 6.12
and \(S_n\ge S_{j_i-1}\) give \(c_{j_i}/S_n=O(J^{-2/5})\)), and large
layers (\(s_{i+1}\ge A\)), whose windows \(W_i=(j_{i+1},j_i]\) are
disjoint. Iterating Lemma 7.2, \(c_{j_i-t}^{(5)}\ge c_{j_i}^{(5)}-t\),
so summing over \(W_i\) gives
\(c_{j_i}^{(5)}\le A^{-1}\sum_{W_i}c^{(5)}+\ell_{i+1}/2\) where
\(\ell_{i+1}=j_i-j_{i+1}\); the large layers contribute at most
\(S_n^{(5)}/A+n/2\) in total. Since \(S_n^{(5)}\ge n^2/2\) for large
\(n\) (for instance from the even parts \(6,8,10\) with bounded
multiplicities), \(n=o(S_n^{(5)})\), and the number of layers is at most
\(3\) (the odd levels \(s_0>s_1>\cdots\) are at most \(L=5\)), absorbing
the \(+1\) terms. Thus \(\limsup H_1/M_1(n+1;5)\le1+1/A\) with \(A\)
arbitrary. Endpoints with \(R\ge7\) do not need the sharp bound: the
crude bound together with seven shifts from C9 suffices in Section 9.2,
and \(R\) even, \(R=3,4\) and \(R=2,1\) are treated there directly.
\(\square\)

\section{The marked error bound, quantitative shift, and
deficit}

Write \(E(v,\rho)=F_\rho(v)-UQ_v\) and \(E_m=[x^m]E\). The goal of this
section is the bound, for \(\ell\le k=o(m)\), \(|\rho|\le k\) and
\(\rho\ne1^\ell\),
\[|E_m(v,\rho)|\le(c(\rho)+o(1))M_\ell(m+3;L(v)),\tag{8.1}\] where
\(c(\rho)=1/2\) if \(\rho=(2)\) or \(\beta(\rho)=1/2\), \(c(\rho)=1\) if
\(\ell=1\) and \(\rho\ne(2)\), and \(c(\rho)=5/6\) otherwise for
\(\ell\ge2\); \(E=0\) if \(\rho=1^\ell\), and \(o(1)\) is uniform in the
parameters. In particular \(c(\rho)\le5/6\) for \(\ell\ge2\). From (8.1)
we derive the deficit bound that the assembly consumes.

\subsection{\texorpdfstring{Homogeneous propagation and the case
\(\ell=1\)}{Homogeneous propagation and the case \textbackslash ell=1}}

Fix \(\rho\) and let \(D=\max\rho\); write \(E^{(r)}\) for the error at
the \(r\)-th truncation layer.

{\itshape \textbf{Lemma 8.1.} For \(r>D\), \(E^{(r)}=y_r^{t_r}E^{(r-1)}\) with
\(y_r=(-1)^{r-1}x^r\) and \(t_r=m_r(v)\). Hence
\(E(v,\rho)=\sigma x^SE^{(\le D)}\) with \(S=\sum_{r>D}rt_r\) and
\(\sigma=\prod_{r>D}(-1)^{(r-1)t_r}\).\par}

\emph{Proof.} For \(r>D\), \(m_r(\rho)=0\), so
\(F^{(r)}=[\sum_{a<t_r}y_r^a]C_{r-1}U+y_r^{t_r}F^{(r-1)}\) and
\(Q^{(r)}=[\sum_{a<t_r}y_r^a]C_{r-1}+y_r^{t_r}Q^{(r-1)}\); subtracting,
the inhomogeneous terms cancel exactly. Note the recursion is false for
\(r<D\) with \(m_r(\rho)=0\): the expansion cannot be stripped down to
the empty vector, and the base term stops at \(v_{<D}\). This is why the
corrected expansion in Proposition 8.3 below has the background factor
\(U'=U_{\rho-e_D}\), not \(U_{<D}\). \(\square\)

{\itshape \textbf{Proposition 8.2 (E1).} For \(\rho=(b)\), \(b\ge2\),
\(|E_m(v,(b))|\le(1+o(1))M_1(m+1;L(v))\) with \(o(1)\) uniform in \(v\)
and \(b\) as \(m\to\infty\); for \(b=2\) the constant is at most
\(1/2+o(1)\), and \(1/2\) is sharp.\par}

\emph{Proof.} Let \(t=m_b(v)\), let \(Q'\) be the block below \(b\) with
coefficients \(q'_i\), \(e=(-1)^{b-1}\), \(S=\sum_{r>b}rt_r\),
\(N=m-S-bt\) and \(R_N=[x^N]u_bQ'\). If \(N<0\) then \(E_m=0\); if
\(N\ge0\) then
\[E_m(v,(b))=-\sigma e^t\bigl[t\bigl(c_N^{(b)}-q'_N\bigr)+R_N\bigr].
\tag{8.2}\] Indeed, strip the layers above \(b\) by Lemma 8.1. Writing
\(E_\tau\) for the error with \(b\)-multiplicity \(\tau\), we have
\(E_0=-u_bQ'\) since \(F=0\) at \(\tau=0\), and for \(\tau\ge1\) the
marked identity of Section 6 gives \(E_\tau=yE_{\tau-1}-y^\tau(C_b-Q')\)
with \(y=ex^b\), by direct verification. Expanding,
\(E_t=-y^t[u_bQ'+t(C_b-Q')]\), and taking coefficients gives (8.2).

For the bound, let \(L_1=b\) if \(b\) is odd and \(b-1\) if \(b\) is
even, and \(L=L(v)\). We use: \(c_N^{(b)}\le c_N^{(L_1)}\), since
\((1+x^b)C_b=C_{b-1}\) for even \(b\); step monotonicity
\(c_{i+L_1}^{(L_1)}\ge c_i^{(L_1)}\) from
\((1-x^{L_1})C_{L_1}=C_{L_1-1}\succeq0\); and C6 in the form
\(q'_i\le c_{i+L_1+1}^{(L_1)}\), so
\(|R_N|\le\sum_{a\ge1}c_{N+L_1+1-ab}^{(L_1)}\). Assume \(t\ge1\), so
\(L\ge L_1\), and write \(T_N=t(c_N^{(b)}-q'_N)+R_N\). On the positive
side, \(tc_N^{(b)}\le\sum_{k=1}^tc_{N+kL_1}^{(L_1)}\) by step
monotonicity; the future index set \(\mathcal F=\{N+kL_1\}\) and the
past index set \(\mathcal P=\{N+L_1+1-ab:a\ge1\}\) are disjoint, since
\((k-1)L_1+ab=1\) is impossible for \(a\ge1\), \(b\ge2\), and both lie
in \([0,m]\). Hence \(tc_N^{(b)}+|R_N|\le S_m^{(L_1)}\). On the negative
side, the interval \((N,N+bt]\) contains the \(t-1\) indices
\(N+L_1+1+kL_1\), \(k=0,\dots,t-2\), each contributing at least
\(q'_N\), so \(tq'_N\le\sum_{i=N+1}^{N+bt}c_i^{(L_1)}+q'_N\); and
\(\mathcal P\) meets \((N,N+bt]\) in at most the single point \(N+1\),
giving
\(tq'_N+|R_N|\le S_m^{(L_1)}+c_{N+1}^{(L_1)}+c_{N+L_1+1}^{(L_1)}\).
Finally \(S_m^{(L_1)}\le S_{m+1}^{(L)}=(1+o(1))S_m^{(L)}\) by Lemma 6.9
and Theorem 6.12, and the remainder terms \(c_j^{(L_1)}\) are
\(o(S_m^{(L)})\) uniformly for \(j\le m+1\) and \(L\ge L_1\): for
\(j\le J\), \(c_j\le p(j)\le2^J\) while \(S_m\ge m\); for \(j>J\),
Theorem 6.12 and Lemma 6.9 give \(O(J^{-2/5})\); take \(J\) large first,
then \(m\) large. If \(t=0\) then \(E_m=-\sigma R_N\) with \(N=m-S\);
for \(S>0\) the same argument applies, and for \(S=0\), that is
\(\max v<b\), C6 at level \(L\) itself gives \(|E_m|\le S_m^{(L)}\)
exactly.

For \(b=2\), \(Q'=C_1\), \(q'_N=1\), \(C_2=(1+x)/(1-x^4)\),
\(c_N^{(2)}\in\{0,1\}\) and \(|R_N|\le1\), so \(|E_m|\le t+1\); since
\(m\ge2t\) and \(S_m^{(L)}\ge m\),
\(|E_m|\le m/2+1=(1/2+o(1))S_m^{(L)}\). The family \(v=\{2:t\}\),
\(m=2t+2\) gives \(|E_m|=t+1\) and \(S_m^{(1)}=2t+3\), so the constant
\(1/2\) is sharp. \(\square\)

\subsection{The corrected expansion and coefficient
accounting}

Let now \(\ell\ge2\), \(\rho\ne1^\ell\), \(D=\max\rho\),
\(s=m_D(\rho)\ge1\), \(\rho'=\rho-e_D\), \(U'=U_{\rho'}\), \(t=m_D(v)\),
\(S=\sum_{r>D}rt_r\), \(N=m-S-Dt\), \(Q'\) the block below \(D\),
\(v_*\) the part of \(v\) below \(D\), and \(v^{(j)}\) equal to \(v_*\)
with \(j\) parts \(D\) adjoined. If \(N<0\) then \(E_m=0\); assume
\(N\ge0\).

{\itshape \textbf{Proposition 8.3 (corrected expansion).}
\[E_m=\pm\Bigl[E_N(v_*,\rho)
+\sum_{j=0}^{t-1}E_{N+Dj}(v^{(j)},\rho')-tB_N\Bigr],
\qquad B_N=[x^N]U'(C_D-Q'),\] with sign determined by \(e_D=(-1)^{D-1}\)
and \(S\); the base term is \(E(v_*,\rho)=-UQ_{v_*}\), since
\(m_D(v_*)=0<s\) forces \(F=0\) there.\par}

\emph{Proof.} Strip the layers above \(D\) by Lemma 8.1. Write
\(E_\tau\) for the error at \(v^{(\tau)}\) and \(y=e_Dx^D\). The marked
identity and \(Q_\tau=C_{D-1}+yQ_{\tau-1}\) give
\(E_\tau-yE_{\tau-1}(\rho)-yE_{\tau-1}(\rho') =U'[-u_DC_{D-1}+yQ_{\tau-1}]=-U'y^\tau(C_D-Q')\),
using \(u_D=y/(1-y)\), \(C_D=C_{D-1}/(1-y)\) and
\(Q_{\tau-1}=C_{D-1}\sum_{a<\tau-1}y^a+y^{\tau-1}Q'\). Expanding over
\(\tau=1,\dots,t\), the background term is the same \(-U'y^t(C_D-Q')\)
at every step, \(t\) copies in all; the \((\ell-1)\)-order terms are
\(y^{t-j}E_j(\rho')\) and the base term is \(y^tE_0\). Taking
coefficients gives the formula. The background factor is
\(U'=U_{<D}u_D^{s-1}\); for \(s\ge2\) the background term is not
negligible and must be counted in the coefficient accounting below.
\(\square\)

The base term is bounded by Lemma 6.10, Lemma 6.6 and Lemma 6.9:
\(|E_N(v_*,\rho)|\le\beta(\rho)[x^N]w^\ell Q_{v_*} \le\beta(\rho)M_\ell(N+2;L)\)
with \(L=L(v)\) and \(\beta(\rho)\le1/2\). For the potential conversion
write \(L_D=D\) if \(D\) is odd and \(D-1\) if \(D\) is even,
\(\Phi_D(n)=M_\ell(n+12;L_D)\) and \(\Phi(m)=M_\ell(m+12;L)\). If
\(t\ge1\) then \(L\ge L_D\) and \(\Phi_D(m-S),\Phi_D(N)\le\Phi(m)\) by
Lemma 6.9 and monotonicity. The sparse conversion
\[\sum_{j=0}^{t-1}M_{\ell-1}(N+Dj+11;L_D)
\le\frac1D\bigl[\Phi_D(m-S)-\Phi_D(N)\bigr]\] holds because
\(M_{\ell-1}(\cdot;L_D)\) is non-decreasing, so each summand is at most
\(\frac1D\) of the sum over the interval \((N+Dj+11,N+Dj+11+D]\), these
intervals are disjoint with union inside \((N+11,N+Dt+11]\), and
\(\sum_{i=a+1}^bM_{\ell-1}(i;L_D)=M_\ell(b+1;L_D)-M_\ell(a+1;L_D)\). The
\((\ell-1)\)-order terms align with this: for \(j\ge1\),
\(L(v^{(j)})=L_D\), and for \(j=0\) Lemma 6.9 gives
\(M_{\ell-1}(N+11;L(v_*))\le M_{\ell-1}(N+12;L_D) \le\frac1D[\Phi_D(N+D)-\Phi_D(N)]\),
disjoint from the \(j\ge1\) blocks. The base term is at most
\(\beta(\rho)\Phi_D(N)\).

For the background term, Lemma 6.10 with \(B=|C_D-Q'|\succeq0\) and
Lemma 6.11 at \(j=\ell-1\) give, when \(\ell\ge3\),
\[|B_N|\le2\beta'M_{\ell-1}(N+2;L_D),\qquad\beta'=\beta(\rho'),\] hence
\(t|B_N|\le\frac{2\beta'}D[\Phi_D(m-S)-\Phi_D(N)]\) by the same sparse
conversion. The case \(\ell=2\), where \(j=1\) and Lemma 6.11 does not
apply, is treated by splitting on \(D\); here \(\rho'=(b)\) and
\(\beta'=1\).

If \(D\ge8\) we use the crude factor \(3\): \([wC_D]_N\le M_1(N+1;L_D)\)
and \([wQ']_N=H_1(v',N)\le2M_1(N+1;L(v'))\le2M_1(N+2;L_D)\) by Lemma 7.1
and Lemma 6.9, so \([w|C_D-Q'|]_N\le3M_1(N+2;L_D)\), the background
coefficient is \(\gamma_2=3/D\), and the total coefficient
\(\gamma=(c_1(b)+3)/D\le4/8=1/2<5/6\), where \(c_1(b)\) is the
\(\ell=1\) constant from Proposition 8.2 (with \(c(\rho')=0\) if
\(\rho'=(1)\), giving \(\gamma=3/D\le3/8\)).

If \(D\le7\) we obtain the factor \(2+o(1)\). The largest part \(s\) of
\(Q'\) is at most \(6\). If \(s\) is even, C5 gives
\(Q'\preceq C_{s-1}\) and \([wQ']_N\le M_1(N+2;L_D)\) by Lemma 6.9. If
\(s=5\), Lemma 7.3 gives
\(H_1\le(1+o(1))M_1(N+1;5)\le(1+o(1))M_1(N+2;L_D)\). If \(s=3\) a direct
formula, and if \(s=1\) then \(Q'=C_1\), give the same bound. Adding
\([wC_D]_N\le M_1(N+1;L_D)\) gives the factor \(2+o(1)\) for large
\(N\); for bounded \(N\) the crude bound gives \(t|B_N|=O(m)\) while
\(\Phi(m)=M_2(m+12;L)\ge\binom{m+12}2\), a ratio of \(o(1)\). The
background coefficient is therefore \(\gamma_2=2/D+o(1)\), and the tight
case \(\rho=(3,2)\) below is unchanged. There is no circularity: Lemma
7.2 feeds Lemma 7.3, which feeds this \(\ell=2\) background bound, which
feeds (8.1); Lemma 7.2 itself uses neither (8.1) nor the shift estimate
of Section 8.3.

Three exceptional sharpenings are needed. If \(D=2\) and
\(\rho'=1^{\ell-1}\), then \(Q'=C_1\) and
\(C_2-C_1=-(x^2+x^3)/(1-x^4)\preceq0\), so \(|B_N|\le M_{\ell-1}(N;1)\)
and the factor \(2\) improves to \(1\). If \(\rho=(2,2)\), then
\(B_N=[x^N]u_2(C_2-C_1)\) with \(c_i^{(2)}-1\in\{-1,0\}\) nonzero only
for \(i\equiv2,3\pmod4\), so the sparse alternating sum gives
\(|B_N|\le N/4+1\) and \(t|B_N|\le m^2/32+m/2\le(1/16+o(1))\Phi(m)\),
using \(N+2t\le m\) and \(\Phi(m)\ge\binom{m+12}2\ge m^2/2\). If
\(\rho=(3,3)\), then \(\max v'\le2\) and C5 gives \(q'_i\le1\), so
\(|B_N|\le S_N^{(3)}+N/3\); sparse conversion gives
\(tS_N^{(3)}\le\frac13\Phi_D(m-S)\le\frac13\Phi(m)\), and
\(tN/3=o(\Phi(m))\) since \(\Phi(m)\ge M_2(m+12;3)\ge cm^3\) because
\(c_i^{(3)}\ge i/6-O(1)\). Hence \(t|B_N|\le(1/3+o(1))\Phi(m)\).

\textbf{Coefficient accounting.} The \((\ell-1)\)-order coefficient is
\(\gamma_1=c(\rho')/D\) by the induction in Section 8.3 below, and the
background coefficient is \(\gamma_2=2\beta'/D\), with the exceptions
above. We claim \(\gamma_1+\gamma_2\le c(\rho)\) and
\(\beta(\rho)\le c(\rho)\).

If \(\rho'=1^{\ell-1}\), that is \(\rho=(D,1^{\ell-1})\), then
\(\gamma_1=0\); for \(D\ge3\), \(\gamma_2=2/D\le2/3\le5/6\), and for
\(D=2\) the sharpening gives \(\gamma_2=1/2=c(\rho)\).

If \(\ell=2\) and \(\rho'=(b)\) with \(2\le b<D\), then
\(\gamma=(c_1(b)+2)/D\); the case \(b=2\), \(D=3\), that is
\(\rho=(3,2)\), gives \(\gamma=5/6\), the unique tight case, while
\(b\ge3\), \(D\ge4\) gives \(\gamma\le3/4\). If \(\rho=(D,D)\) with
\(D\ge4\), \(\gamma\le3/D\le3/4\); \(\rho=(3,3)\) gives
\(\gamma\le1/3+1/3+o(1)=2/3+o(1)\); \(\rho=(2,2)\) gives
\(\gamma\le1/4+1/16+o(1)<1/2\) with base coefficient \(\beta=1/2\). For
\(\ell=2\), \(D\ge8\) the background coefficient is \(3/D\) and the
total is at most \(1/2\), as shown above; the value \(2/D\) is used only
for \(D\le7\).

If \(\ell\ge3\) and \(\rho'\) is not all ones, then \(\beta'\le1/2\). If
\(\beta'=1/2\) then \(\rho'\) is critical, \(c(\rho')=1/2\), and
\(\gamma\le(1/2+1)/2=3/4\). If \(\beta'\le1/3\) then \(c(\rho')\le5/6\)
and \(\gamma\le(5/6+2/3)/2=3/4\). Here \(\beta'\) is a reciprocal of an
integer, and \(\beta'=1\) with \(\ell-1\ge2\) holds only for \(\rho'\)
all ones, already treated. The critical values \(\beta(\rho)=1/2\) occur
only for \(\rho=(2,1^{\ell-1})\) and \(\rho=(2,2)\), where
\(\gamma\le1/2\) and the base coefficient is \(1/2\); otherwise
\(\beta\le1/2\le5/6\). This completes the accounting: three copies of
the main term will meet one copy of first-order loss and \(11/6\) copies
of signed loss in Section 9, leaving the margin \(3-1-11/6=1/6\).

\subsection{Uniformity, quantitative shift, and the deficit
bound}

It remains to make the \(o(1)\) in (8.1) uniform as \(\ell\) grows with
\(m\). The required statement is
\[\sup_{\ell\le\delta(m)m,\ |\rho|\le\delta(m)m,\ v}
\Bigl[\frac{|E_m|}{M_\ell(m+12;L(v))}-c(\rho)\Bigr]_+
\longrightarrow0\qquad(m\to\infty)\] for every \(\delta(m)\to0\); the
final fixed shift \(+12\) to \(+3\) is absorbed by the shift stability
in Theorem 6.13, uniformly for \(\ell=o(m)\). The case \(\ell=1\) is
Proposition 8.2.

\textbf{Bounded lemma.} There is an absolute constant \(C_0\) with
\(|E_m|\le C_0M_\ell(m+12;L(v))\) for all parameters (if \(\ell>m+12\)
then \(|\rho|\ge\ell>m\) and \(E_m=0\)).

\emph{Proof.} Induct on \(\ell\). For \(\ell=1\) use the explicit bound
in Proposition 8.2: the \(S_m^{(L_1)}\) term is at most
\(S_{m+12}^{(L)}\) and the remainder is uniformly bounded by Theorem
6.12. For \(\ell\ge2\), Proposition 8.3 and the potential conversion
give, from the inductive bound
\(|E_n(v^{(j)},\rho')|\le C_0M_{\ell-1}(n+11;L(v^{(j)}))\),
\[|E_m|\le\beta\Phi_D(N)
+\frac{C_0+2\beta'}D[\Phi_D(m-S)-\Phi_D(N)],\] with the exceptional
background bounds treated likewise and the \(D\ge8\), \(\ell=2\) factor
\(3\) affecting only the choice of \(C_0\). The ratio is at most
\(\max(\beta,(C_0+2)/2)+o(1)\le C_0\) for \(C_0\ge4\); if \(t=0\) only
the base term occurs. \(\square\)

\textbf{Excess recursion.} Put
\(\Delta(\delta)=\limsup_{m\to\infty} \sup_{\ell\le\delta m,|\rho|\le\delta m,v} [|E_m|/\Phi(m)-c(\rho)]_+\)
with \(\Phi(m)=M_\ell(m+12;L(v))\). The bounded lemma gives
\(\Delta(\delta)\le C_0\), and \(\Delta\) is non-decreasing. We claim
\(\Delta(\delta)\le\frac12\Delta(\sqrt\delta)+\varepsilon(\delta)\) with
\(\varepsilon(\delta)\to0\) as \(\delta\to0\). Fix parameters with
\(\kappa:=\max(\ell,|\rho|,1)\le\delta m\) and threshold
\(T=\lceil\sqrt{\kappa m}\,\rceil\), so \(T/m\le\sqrt\delta+o(1)\) and
\(\kappa/T\le\sqrt\delta\). In Proposition 8.3 the base term is at most
\(\beta\Phi_D(N)\) and the background term at most
\(\gamma_2[\Phi_D(m-S)-\Phi_D(N)]+o(\Phi(m))\). Split the
\((\ell-1)\)-order sum at \(N+Dj\ge T\) and \(<T\). In the large part
each term is at most \((c(\rho')+\eta)M_{\ell-1}(N+Dj+11;L(v^{(j)}))\),
where \(\eta\) is the \((\ell-1)\)-order excess at degrees at least
\(T\) and parameter ratio at most \(\sqrt\delta\), so
\(\limsup\eta\le\Delta(\sqrt\delta)\); conversion bounds the large part
by \(\frac{c(\rho')+\eta}{D}[\Phi_D(m-S)-\Phi_D(N)]\). The small part is
at most \(\frac{C_0}{D}M_\ell(T+12;L_D)\) by the bounded lemma and
conversion, and the growth estimate
\(M_\ell(T+12;L_D)/\Phi(m)\le(4T/m)^{\ell-1}\) for \(T\le m/4\) --- from
\(M_\ell(n;L)=\sum_ic_i^{(L)}\binom{n-i-1}{\ell-1}\), bounding above by
\(S_T^{(L_D)}\binom{T+12}{\ell-1}\) and below by the range \(i\le m/2\),
giving \(S_{m/2}^{(L)}\binom{m/2}{\ell-1}\), with
\(S_T^{(L_D)}\le S_{T+1}^{(L)}\le S_{m/2}^{(L)}\) by Lemma 6.9 ---
bounds it by \(4\sqrt\delta+o(1)\) for \(\ell\ge2\), \(\delta<1/16\).
Combining the three parts with the coefficient accounting
\(\gamma_1+\gamma_2\le c(\rho)\) and \(\beta\le c(\rho)\) gives
\(|E_m|\le c(\rho)\Phi(m)+\frac{\eta}{D}\Phi(m) +O(\sqrt\delta)\Phi(m)+o(\Phi(m))\),
and \(D\ge2\) gives the recursion. Hence
\(\Delta_0:=\lim_{\delta\to0}\Delta(\delta)\) satisfies
\(\Delta_0\le\frac12\Delta_0\), so \(\Delta_0=0\). The induction depth
\(\ell\) growing with \(m\) is thereby resolved: each level multiplies
the excess by at most \(1/2\) and replaces \(\delta\) by
\(\sqrt\delta\), with the bounded lemma as the floor; \(\ell\) need not
be fixed. This proves (8.1).

We record the quantitative shift form. For odd \(L\),
\(\max(v,\rho)\le L\), \(\sigma=\pm1\), \(\ell\le k=o(n)\) and
\(|\rho|\le k\), \[[x^n]\bigl(x^{L+1}\mathrm{Slack}_v^\sigma\bigr)
\le[x^n](C_LH)+\varepsilon_\ell M_\ell(n;L),\tag{8.3}\] with
\(\varepsilon_\ell\le5/6+o(1)\) for \(\ell\ge2\) and
\(\varepsilon_1\le1/2+o(1)\) for \(\rho=(2)\). The unquantified shift
inequality is false in general, already at \(\ell=1\), so (8.3) with
\(\varepsilon_\ell<1\) is the correct form. To prove (8.3), write
\(D_\rho=[x^n](C_LU-x^{L+1}F_\rho(v))\) and
\(D_{1^\ell}=[x^n](w^\ell C_L-x^{L+1}w^\ell Q_v)\ge0\) by C6; then (8.3)
is equivalent to
\(\sigma D_\rho-D_{1^\ell}\le\varepsilon_\ell M_\ell(n;L)\). With
\(A=C_L-x^{L+1}Q_v\succeq0\) by C6 and \(E=F_\rho(v)-UQ_v\), the exact
cancellation identity \[\sigma D_\rho-D_{1^\ell}
=-[x^n]HA-\sigma[x^{n-L-1}]E\tag{8.4}\] holds by expansion, the \(UQ_v\)
terms cancelling. Since \(H\succeq0\) and \(A\succeq0\),
\(\sigma D_\rho-D_{1^\ell}\le|E_{\,n-L-1}|\); this avoids termwise
triangle bounds, which would lose a constant larger than \(1\). If
\(\rho=1^\ell\) then \(E=0\) and there is nothing to prove. Put
\(m=n-L-1\); if \(m<0\) the left side is \(0\). For \(\ell=1\),
\(\rho=(2)\): the explicit bound \(|E_m|\le m/2+1\) from Proposition 8.2
is unconditional; if \(m\ge n/2\), (8.1) and Lemma 6.9 give
\(|E_m|\le(1/2+o(1))M_1(m+1;L(v))\le(1/2+o(1))M_1(n;L)\), with the
\(L=1\) ratio \(M_1(n+1;1)/M_1(n;1)=1+o(1)\); if \(m<n/2\),
\(|E_m|\le n/4+1\le(1/4+o(1))M_1(n;L)\) since
\(M_1(n;L)=S_{n-1}^{(L)}\ge n-1\). For \(\ell\ge2\) there are three
cases. If \(m\ge n/2\), then \(\ell=o(m)\) and (8.1) gives
\(|E_m|\le(c(\rho)+o(1))M_\ell(m+3;L(v))\) with
\(M_\ell(m+3;L(v))\le M_\ell(m+4;L)\le M_\ell(n;L)\) by Lemma 6.9 and
monotonicity, since \(m+4=n-L+3\le n\) for \(L\ge3\), and with ratio
\(1+o(1)\) at \(L=1\). If \(m<n/2\) and \(\ell\le\sqrt m\), then for
bounded \(m\) the bounded lemma gives \(|E_m|=O_m(1)\) against
\(M_\ell(n;L)\ge\binom{n-1}{\ell-1}\ge n-1\), and for \(m\to\infty\),
\(\ell=o(m)\) and (8.1) applies with the same comparison. If \(m<n/2\)
and \(\ell>\sqrt m\), then \(E_m=0\) for \(\ell>m\), and for
\(\sqrt m<\ell\le m\) the bounded lemma and Lemma 6.9 give
\(|E_m|\le C_0M_\ell(m+13;L)\); comparing
\(M_\ell(N;L)=\sum_ic_i^{(L)}\binom{N-i-1}{\ell-1}\) term by term,
\(\binom{m+12-i}{\ell-1}/\binom{n-i-1}{\ell-1} \le[(m+12)/(n-\ell+1)]^{\ell-1}\le(2/3)^{\ell-1}\)
for large \(n\), since \(m<n/2\) and \(\ell=o(n)\), so the ratio is at
most \(C_0(2/3)^{\sqrt m-1}=o(1)\). Thus
\(\varepsilon_\ell\le c(\rho)+o(1)\le5/6+o(1)\) for \(\ell\ge2\),
proving (8.3). The shift is always applied before the truncation
comparison: when \(m<n/2\) the comparison target is \(M_j(n;L)\), not
\(M_j(m;L')\) at an unshifted level, and the \(d=2\), \(j=1\) branch
uses \(M_1(N+1;L-2)\) with loss at most \(1/2+o(1)\), the extra unit
being exactly the slack in the \(x^2\) branch of C4.

Finally, the deficit bound. With \(v\) obtained from \(\tau\) by
deleting ones, \(\sigma T_\rho^-=H_\ell-[x^n]\mathrm{Slack}_v^\sigma\),
so \(|T_\rho^-|\le H_\ell+\text{deficit}\) where the deficit is
\(-\min(0,[x^n]\mathrm{Slack}_v^\sigma)\). Since
\(\mathrm{Slack}_v^\sigma=(w^\ell-\sigma U)Q_v-\sigma E\) with the first
term coefficientwise nonnegative, the deficit is at most
\(|E_n|\le(c(\rho)+o(1))M_\ell(n+3;L(v))\) by (8.1), and shift stability
from Theorem 6.13 gives \[\delta_\ell\le5/6+o(1)\quad(\ell\ge2),\qquad
\delta_1\le1+o(1),\qquad \delta_1^{(2)}\le1/2+o(1),\] where
\(\delta_\ell\) is the supremum of the deficit ratio
\(-\min(0,[x^n]\mathrm{Slack}_v^\sigma)/M_\ell(n;L(v))\) over
\(\ell\le k=o(n)\), all \(v,\rho,\sigma\) and large \(n\), and
\(\delta_1^{(2)}\) is the same quantity at \(\rho=(2)\). In particular,
by Lemma 6.6, \[|T_\rho^-|\le H_\ell+\delta_\ell M_\ell(n;L)
\le(1+\delta_\ell+o(1))M_\ell(n+1;L)\qquad(\ell\ge2),\tag{8.5}\] and
\(|T_\rho^-|\le H_1+\delta_1M_1(n;L)\) for \(\ell=1\). The assembly
needs only \(\delta_{k-1}<1\); the actual margin is
\(1-\delta_{k-1}\ge1/6-o(1)\). The case analysis of the slack recursion
over \((d,t,\ell)\) --- odd \(d\) with \(s_\rho=0\) or \(s_\rho\ge1\),
even \(d\) with \(s_\rho\ge1\) and \(t=1\) or \(t\ge2\), even \(d\) with
\(s_\rho=0\) and \(t\ge2\) or \(t=1\) --- gives the equivalent
propagation form
\(\delta_\ell\le\max(\varepsilon_\ell,\delta_{\ell-1}/2)+o(1)\), where
the \(d=2\) cell contributes the factor \(1/2\): the two-step expansion
is valid at \(d=2\), sparse summation with step \(2d=4\) gives the
\((\ell-1)\)-order deficit at most
\(\delta_{\ell-1}(\frac12+o(1))M_\ell(n;1)\), the non-slack term is
absorbed exactly when \(s_\rho\ge2\) since
\([(1-x^2)w^2-x^2(2w+1)]C_1=0\), and when \(s_\rho=1\) the remainder
\(B_{n-1}-2B_{n-2}\) with \(B_i=\binom{i}{\ell-1}\) has negative part at
most \(\binom{n-2}{\ell-1}=o(M_\ell(n;1))\) for \(\ell=o(n)\) (and
\(-1=o(M_1)\) for \(\ell=1\)). We use the direct deficit bound above in
the assembly and record (8.3) as its equivalent quantitative shift form.
There is no hidden cycle: C4--C6, FB, P, QL, PL, LC and SM precede C9
and C10; the crude \(H_1\) bound and Lemma 7.2 precede the sharp \(H_1\)
bound; the corrected error bound, including the \(j=1\) background
replacement, precedes (8.3); and (8.3) is an exact cancellation identity
followed by a coefficient comparison at a shifted endpoint, not an
induction hypothesis.

\section{Assembly of the long-column
strip}

We prove the long-column half of Theorem 1.4. Let \(k=k(n)=o(n)\),
\(2\le k\le k(n)\), \(\mu\vdash k\), \(\lambda=(n-k,\mu)'\) and
\(\tau\vdash n\) arbitrary. Let \(R\) be the largest part of \(\tau\)
and \(L\) the largest odd integer at most \(R\) (with \(L=1\) if
\(R\le2\)). Write \(M_j=M_j(n;L)\) and
\(\delta_{\mathrm{P1}}=\sup_{L\ \mathrm{odd},\,1\le j\le k} M_{j-1}(n;L)/M_j(n;L)\to0\)
by Theorem 6.13, the same quantity at \(n+1\) being absorbed in the
\(o(1)\) terms. By (2.1) it suffices to show that the bracketed quantity
there exceeds \(S_h(\tau)\); recall \(S_h=H_1-H_0\ge2\) for \(n\ge5\) by
Theorem 1.2, and \(f^\mu\ge1\).

\subsection{\texorpdfstring{The case \(k\ge3\),
\(R\ge3\)}{The case k\textbackslash ge3, R\textbackslash ge3}}

The main term is bounded below by C9 (Lemma 6.5) using the first three
shifts: \[H_k\ge\sum_{a=1}^3M_{k-1}(n-a;L)\ge(3-o(1))M_{k-1},\] since
the fixed-shift stability
\(M_{k-1}(n-a;L)\ge(1-a\delta_{\mathrm{P1}})M_{k-1}\) follows from
Theorem 6.13. The first-order errors (\(b=1\)) are
\(H_{k-1}\le M_{k-1}(n+1;L)\le(1+o(1))M_{k-1}\) by C10 (Lemma 6.6,
applicable since \(k-1\ge2\)) and
\(|T_{(2,1^{k-2})}^-|\le(1+\delta_{k-1}+o(1))M_{k-1} \le(11/6+o(1))M_{k-1}\)
by (8.5) with \(\ell=k-1\ge2\) and \(\delta_{k-1}\le5/6+o(1)\). For the
errors with \(b\ge2\), writing \(\ell=k-b\): if \(\ell\ge2\) then
\(|T_\rho^-|\le2M_\ell(n+1;L)\) by (8.5); if \(\ell=1\) then
\(|T_\rho^-|\le H_1+(1+o(1))M_1=O(M_1(n+1;L))\) by the crude bound Lemma
7.1; if \(\ell=0\) then \(|T_\emptyset^-|=H_0\le H_1=O(M_1)\). The ratio
\(M_\ell(n+1;L)/M_{k-1}\) is at most
\((1+o(1))\delta_{\mathrm{P1}}^{\,b-1}\), a product of \(b-1\) adjacent
ratios, and \(N_b\le2^b\), so the total \(b\ge2\) error is at most
\(M_{k-1}\cdot O(\sum_{b\ge2}(2\delta_{\mathrm{P1}})^{b-1}) =o(M_{k-1})\)
once \(\delta_{\mathrm{P1}}<1/4\). Also
\(S_h\le H_1\le2M_1(n+1;L)=o(M_{k-1})\), the ratio containing at least
one adjacent factor since \(k\ge3\). Combining with (2.1),
\[S_{(n-k,\mu)'}(\tau)\ge
f^\mu M_{k-1}\bigl[3-1-11/6-o(1)\bigr]
=f^\mu M_{k-1}\bigl[1/6-o(1)\bigr]>S_h(\tau)\] for large \(n\). The
margin is \(1/6\) of \(M_{k-1}\): three copies of the main term against
one copy of first-order loss and \(11/6\) copies of signed loss, one
copy from the complete-block term and \(5/6\) from the deficit
allowance. It does not depend on any sharp constant.

\subsection{\texorpdfstring{The case \(k=2\),
\(R\ge3\)}{The case k=2, R\textbackslash ge3}}

The two shapes give, with \(T_2=T_{(2)}^-\) and \(H_0\ge0\) by C4,
\[S_{(n-2,2)'}(\tau)-S_h(\tau)=H_2-2H_1+H_0+T_2,\qquad
S_{(n-2,1,1)'}(\tau)-S_h(\tau)=H_2-2H_1+2H_0-T_2,\] by the stable
expansion (2.1) at \(k=2\). A common sufficient condition is
\(H_2>2H_1+|T_2|\), and
\(|T_2|\le H_1+\delta_1^{(2)}M_1\le H_1+(1/2+o(1))M_1\).

If \(R\ge7\), so \(L\ge7\), C9 with seven shifts gives
\(H_2\ge(7-o(1))M_1\); the crude bound gives
\(2H_1\le4M_1(n+1;L)=(4+o(1))M_1\) and \(|T_2|\le(5/2+o(1))M_1\), a
total error of \((13/2+o(1))M_1<7M_1\) with margin \(1/2\). Lemma 7.2 is
not needed here.

If \(R=5\) or \(R=6\), so \(L=5\), C9 with five shifts gives
\(H_2\ge(5-o(1))M_1(n;5)\); the sharp bound Lemma 7.3 at \(R=5\), and C5
giving \(H_1\le M_1(n;5)\) at \(R=6\), give \(2H_1\le(2+o(1))M_1\) and
\(|T_2|\le(3/2+o(1))M_1\), a total error of \((7/2+o(1))M_1<5M_1\) with
margin \(3/2\). The only genuinely tight endpoint is \(R=5\), closed by
Lemma 7.2.

If \(R=4\), so \(L=3\), C9 gives \(H_2\ge(3-o(1))M_1(n;3)\), C5 gives
\(H_1\le M_1(n;3)\), and \(T_2=O(n)=o(M_1(n;3))\) since
\(M_1(n;3)=n^2/12+O(n)\), leaving margin about \(1\). If \(R=3\), C9
gives the same lower bound, \(H_1\le(1+o(1))M_1(n;3)\) by the direct
formula below, and \(T_2=O(n)\), again margin about \(1\).

The direct formulas for \(R=3,4\) are as follows. For \(R=3\),
\(\tau=(3^t,2^u,1^v)\),
\(T_2=\sum_{a=0}^{t-1}f(\lfloor(n-3a)/2\rfloor)+f(u)\) with
\(f(B)=\sum_{b\le B}(-1)^bb\); pairing \(a\) with \(a+2\) gives
\(f(B)+f(B-3)\in\{1,-2\}\), so \(|T_2|=O(n)\). The inner sum for \(H_1\)
is \(\sum_{b\le B}(-1)^b(M-2b)\le M/2+1\) with \(M=n-3a\), and
\(\sum_{a<t}(n-3a)/2\le n^2/12+O(n)=M_1(n;3)+O(n)\). For \(R=4\),
decompose by \(m_4=a\): the complete-block value
\(T_2^{\mathrm{full}}(m)\) is \(O(m)\) with difference
\(T_2^{\mathrm{full}}(m)-T_2^{\mathrm{full}}(m-4)=O(1)\), since its
generating function \(-x^2/((1-x^3)(1+x^2)^2(1-x))\) multiplied by
\(1-x^4\) has only a simple pole; the alternating sum over \(a\), paired
by parity, is \(O(n)\), and the tail term \(a=t\) is the \(R\le3\) case.

\subsection{\texorpdfstring{The cases
\(R\le2\)}{The cases R\textbackslash le2}}

If \(R=1\), \(\tau=1^n\) and \(S_\lambda(\tau)=f^\lambda\). For \(k=2\)
the two dimensions are \(n(n-3)/2\) and \((n-1)(n-2)/2\), both larger
than \(n-1=S_h(\tau)\) for large \(n\). For \(k\ge3\), the stable
expansion at \(\tau=1^n\), where \(T_\rho^-\) is nonzero only for
\(\rho=1^\ell\) with value \(\binom n\ell\), gives
\(S_\lambda\ge f^\mu[\binom nk-\sum_{b=1}^k2^b\binom n{k-b}]\) of order
\((1-o(1))\binom nk\), since \(\binom n{k-b}/\binom nk\le(k/(n-k+1))^b\)
and \(k=o(n)\); this dominates \(S_h=n-1\).

If \(R=2\), \(\tau=(2^t,1^{n-2t})\),
\(H_j=\sum_{a\le t}(-1)^a\binom{n-2a}{j}\) and
\(T_2=\sum_{a\le t}(-1)^aa\). For \(k=2\), pair \(a=2j\) with \(a=2j+1\)
in the two differences of Section 9.2: each pair contributes
\(2(n-4j)-8\) and \(2(n-4j)-6\) respectively. If \(t=2q-1\) is odd the
differences are \(2q(n-t-3)\) and \(2q(n-t-2)\); if \(t=2q\) is even the
pairing sum plus the tail terms \(\binom v2-2v+1+t\) and
\(\binom v2-2v+2-t\), with \(v=n-2t\), are nonnegative for \(n\ge7\) and
positive for large \(n\), the pairing sum being of order \(t(n-t-2)\).
For \(k\ge3\), alternating decreasing pairing gives
\(H_k\ge\binom nk-\binom{n-2}k =\binom{n-1}{k-1}+\binom{n-2}{k-1} =(2-o(1))\binom n{k-1}\);
also \(H_{k-1}\le\binom n{k-1}\) and
\(|T_{(2,1^{k-2})}^-|\le(1/2+o(1))\binom n{k-1}\), since with
\(b_a=a\binom{n-2a}{k-2}\) unimodal the alternating sum is at most
\(\max_ab_a\) and \(b_a/\binom n{k-1}\le ye^{-y}+o(1)\le1/e+o(1)<1/2\)
for \(y=a(k-1)/n\). The \(b\ge2\) terms are \(o(\binom n{k-1})\) by
(8.5) at \(L=1\), where \(M_\ell(n+1;1)=\binom{n+1}\ell\) for
\(\ell\ge2\), the \(\ell=1\) terms are \(O(n)\) and \(H_0\in\{0,1\}\);
and \(S_h\le H_1\le n =o(\binom n{k-1})\). The margin is at least
\(1/2\) in units of \(\binom n{k-1}\). This completes Theorem 1.4 for
\(k\ge3\) and \(k=2\) at every \(R\).

\subsection{\texorpdfstring{The case
\(\kappa\le1\)}{The case \textbackslash kappa\textbackslash le1}}

Write \(\kappa=\kappa(\lambda)=\min(n-\lambda_1,n-\lambda'_1)\). If
\(\kappa=0\) then \(\lambda=(n)\), with
\(S_\lambda(\tau)=\#\{\nu\le\tau\}\ge1\), or \(\lambda=(1^n)\), with
\(S_\lambda(\tau)=H_0\ge0\) by C4. If \(\kappa=1\) on the long-column
side, \(\lambda=h_n\) and \(S_h\ge2\) for \(n\ge5\) by Theorem 1.2. On
the long-row side, \(\lambda=(n-1,1)\) has
\(\chi^\lambda(\nu)=m_1(\nu)-1\); a negative term, where \(m_1(\nu)=0\),
is injected into an earlier positive term by splitting the smallest part
\(d\ge2\) into \(d\) ones, the image having \(m_1=d\), from which \(d\)
is recovered, and contributing \(d-1\ge1\). Hence
\(S_{(n-1,1)}(\tau)\ge0\). We claim nonnegativity only here, not
domination over the hook row; domination for the conjugate hook would
require a dimension lower bound that is not proved in this paper.

\section{Joining the regions, scope, computation, and open
problems}

\subsection{Proof of Theorem 1.5}

Let \(\kappa=\kappa(\lambda)\), \(r=\kappa/n\) and
\(K(n)=\lfloor n/\sqrt{\log n}\rfloor\).

If \(2\le\kappa\le K(n)\), then \(\kappa=o(n)\) uniformly: the ratio
bound of Proposition 5.3 is monotone in \(k\), and
\(\delta_{\mathrm{P1}}\), \(\delta_\ell\) and the error bound (8.1) are
uniform for \(\ell,k\le K(n)\). Hence Theorem 1.4 applies, and
\(S_\lambda(\mu)>S_h(\mu)\ge2\) for large \(n\) by Theorem 1.2. Note
\(K(n)/n=(\log n)^{-1/2}\): on this range the long-row strip is handled
by the asymptotic \(q\to0\), since the effective seed \(q\le1/8\)
reaches only \(k\le n/128\), and \(K(n)\le n/128\) requires \(\log n\)
of order \(128^2\). The joining threshold is therefore not effective.

If \(\kappa\le1\), Section 9.4 gives \(S_\lambda(\mu)\ge0\) directly,
with \(S_h\ge2\) on the hook row itself.

If \(\kappa>K(n)\), then \(r>(\log n)^{-1/2}\ge A/\log n\) once
\(\log n\ge A^2\), and Theorem 1.3 gives
\(S_\lambda(\mu)/f^\lambda\ge r-o(r)>0\) for \(n\ge n_0\).

Thus \(S_\lambda(\mu)\ge0\) for all \(\lambda,\mu\) once
\(n\ge\max(N_{\mathrm{band}}(K),n_0,e^{A^2},5)\), where
\(N_{\mathrm{band}}\) is determined by \(\delta_{\mathrm{P1}}(K(n))\)
being small enough and by \(q\le1/8\); none of these quantities is made
explicit. Two quantifier points are essential here. First, Theorem 1.4
is applied to the single fixed sequence \(k(n)=K(n)\): the long-column
estimates of Sections 6--9 are uniform for \(\ell,k\le K(n)\) (Theorem
6.13 takes a supremum over \(j\le k(n)\), and the \(o(1)\) in (8.1) is
uniform over \(\ell,|\rho|\le\delta(m)m\) for every \(\delta(m)\to0\),
with the truncation parameters of Sections 6--8 depending on \(n,k\)
only through these uniform quantities), so one threshold
\(N_{\mathrm{band}}(K)\) serves all \(2\le\kappa\le K(n)\)
simultaneously; the argument does not first fix \(\kappa\) and then let
\(n\to\infty\). Second, the effective seed \(q\le1/8\) for
\(\kappa\le n/128\), \(n\ge2048\) does not make \(N_{\mathrm{band}}(K)\)
effective, because \(K(n)\le n/128\) requires \(\log n\) of order
\(128^2\) and because the long-column half has no effective threshold at
all. The interior region contributes positivity only, with no domination
conclusion, which is all the conjecture requires there. This proves
Theorem 1.5.

\subsection{Scope and what is not
claimed}

The result is an asymptotic form of Conjecture 1.1, not a proof at every
finite rank. Three effectivity gaps remain: the constant in Theorem 6.12
and the resulting shift-stability threshold are not explicit; the
interior constants \(A\) and \(n_0\), which depend on Roichman's
constants, are not explicit; and the finite verification reported below
reaches \(n\le40\), far short of any threshold the asymptotic argument
could be made to produce. The long-row strip is the only effective part:
\(k\le n/128\) and \(n\ge2048\) suffice there (Proposition 5.3). In
particular \(2048\) is only the effective starting point of that strip
in that restricted range: it is not a global threshold, and the
uncovered range is not the finite interval \(41\le n\le2047\) but
\(n>40\) below the unspecified threshold of Theorem 1.5. We do not claim
an effective threshold, do not claim that the finite verification joins
the asymptotic argument, and do not claim a domination bound for the
conjugate hook \((n-1,1)\) or for interior rows; by symmetry no such
bound follows from Theorem 1.2, since conjugation reverses the
lexicographic order on cycle types. The sharp hook bound
\(S_{h_n}(\mu)\ge2\) is asserted for \(n\ge5\) only; at \(n=3\) the
values are \(2,2,1\) and at \(n=4\) they are \(3,2,1,1,2\), so the
minimum is \(1\) in both cases.

Two coefficient questions are left open and are not used. The difference
estimate \(c_n^{(L)}-c_{n-1}^{(L)}\ge-1\) for odd \(L\ge7\) is unproved:
the argument of Lemma 7.2 fails because the denominator
\(\prod_{m=r}^{2r-1}(1-y^m)\), \(r=(L+1)/2\), has repeated roots, for
instance at \(y=-1\), and no injection proof is known to us. Numerical
checks for odd \(L\le101\) and \(n\le3000\) give global minimum \(-1\),
supporting the general statement. Likewise the exact bound
\(H_1\le M_1(n+1;L)\) is unproved, although it holds numerically in the
ranges checked; this paper uses only the quantitative bounds of Section
7. The unquantified shift inequality is false in general, already at
\(\ell=1\), which is why (8.3) is stated with \(\varepsilon_\ell<1\).

\subsection{Computation}

Three finite computations support the text, and none of them supplies
the asymptotic threshold. First, the 91 certificate groups of Section 3
--- 6 groups for the L2 family and 85 parameter pairs for the G family,
counted as \(\sum_{j=1}^9j+20\cdot2=85\) --- were verified in exact
integer arithmetic: all groups pass, the valuation-failure list is empty
in every case, \(M\le6196\), and every tail-window minimum is
nonnegative, with minimum value \(0\) at the last layer of the G cases.
The supplementary files accompanying this paper contain one JSON file
per certificate (number, lemma, parameters and applicable range,
generating function and identity checked, step sizes, truncation point,
degree bound, tail-window minima, and the full coefficient list), an
independently implemented verification program that recomputes every
coefficient from the product definition of \(P_j\) and checks all of the
conditions of Section 3.3 without trusting the stored coefficients, the
program that generated the certificates, the expected verifier output,
and a README describing the format and the exact command to run. The
recurrences they check are stated in Section 3, so the certificates can
be re-run independently; no search is involved in verification. Second,
an independent exhaustive computation checked nonnegativity of every row
and every initial segment for \(n\le40\); this is a verification of
nonnegativity, not a hook lower-bound statement, and it must not be read
as asserting \(S_\lambda(\mu)\ge2\) for all rows. Third, the sharp
hook-row bound \(S_{h_n}(\mu)\ge2\) was checked separately for
\(5\le n\le54\), in agreement with Theorem 1.2. The finite table in the
proof of Lemma 7.2 is part of that proof and is reproduced in the text.

\subsection{Remarks}

The margin \(1/6\) in Section 9.1 is the meeting point of the three
constants of the paper: three shifts from C9, one copy of first-order
loss, and \(11/6=1+5/6\) from the complete-block term plus the deficit
allowance, whose tight case is \(\rho=(3,2)\). Any improvement of the
deficit constant \(5/6\), or of the difference estimate to general odd
\(L\), would widen the margin but is not needed for the asymptotic
statement. Making the threshold effective would require explicit forms
of Theorem 6.12 and of Roichman's constants together with a finite
verification reaching the resulting bound; the intermediate range is at
present uncovered, and we make no claim about it beyond \(n\le40\).

The logical step behind the finite certificates of Section 3 has been
formalised in Lean 4 (core Lean, no Mathlib, no
\texttt{native\_decide}): if one layer satisfies
\(f_{i-1}(n)=f_i(n)+f_{i-1}(n-d_i)\) for \(n>M\) with \(0<d_i\le M\),
the next layer is nonnegative beyond \(M\), and the tail window
\(M-d_i<n\le M\) is nonnegative, then the layer is nonnegative beyond
\(M-d_i\); iterating over the step sizes gives nonnegativity on the
whole infinite range from the finite check. The same file verifies the
counts \(85\) and \(91\), the small tables for \(S_5\) and \(S_6\), the
\(k=3\) base values, and the arithmetic core of the window-filling Lemma
3.6. It does not formalise the asymptotic argument, the per-group
coefficient arrays, or the \(n\le40\) exhaustive table, and no such
claim is made.

\section*{References}

{[}1{]} A. M. Vershik and S. V. Kerov, Asymptotic theory of characters
of the symmetric group, \emph{Functional Analysis and Its Applications}
15(4) (1981), 246--255. DOI: 10.1007/BF01106153.

{[}2{]} V. Féray and P. Śniady, Asymptotics of characters of symmetric
groups related to Stanley character formula, \emph{Annals of
Mathematics} 173(2) (2011), 887--906. DOI: 10.4007/annals.2011.173.2.6.

{[}3{]} Y. Roichman, Upper bound on the characters of the symmetric
groups, \emph{Inventiones Mathematicae} 125 (1996), 451--485.

{[}4{]} L. Johnston, D. Kenepp, E. Nguyen, D. Paul, A. Schilling, M. C.
Simone and R. Zhou, The immersion poset on partitions, \emph{Journal of
Algebraic Combinatorics} 61 (2025), Article 21. DOI:
10.1007/s10801-025-01380-z; arXiv:2404.07393.

{[}5{]} A. A. Jucys, Symmetric polynomials and the center of the
symmetric group ring, \emph{Reports on Mathematical Physics} 5 (1974),
107--112; G. E. Murphy, A new construction of Young's seminormal
representation of the symmetric groups, \emph{Journal of Algebra} 69
(1981), 287--297.

{[}6{]} S. Sundaram, The conjugacy action of \(S_n\) and modules induced
from centralisers, \emph{Journal of Algebraic Combinatorics} 48 (2018),
179--225.

{[}7{]} S. Sundaram, On a positivity conjecture in the character table
of \(S_n\), \emph{Electronic Journal of Combinatorics} 26(1) (2019),
Paper 1.1, 43 pp.; arXiv:1808.01416.

\end{document}